\documentclass[12pt]{amsart}
\usepackage[T1]{fontenc}
\usepackage[utf8]{inputenc}
\usepackage{txfonts}
\usepackage{amsmath,amssymb,amsfonts,amscd,mathtools}
\usepackage{eucal,mathrsfs,graphicx,xspace}
\usepackage{tikz,array,booktabs,float}
\usepackage{xcolor,microtype}
\usepackage[sort,nocompress]{cite}
\usepackage{iftex}
\ifXeTeX
 \IfFileExists{xeCJK.sty}{\usepackage{xeCJK}}{}
\fi
\usepackage[colorlinks=true,linkcolor=red,citecolor=red,urlcolor=red,
 linktoc=all,final,hyperindex,pagebackref]{hyperref}

\renewcommand*{\backrefalt}[4]{%
  \ifcase#1\relax
  \else\space{\color{blue}\footnotesize #2}%
  \fi
}
\hypersetup{pdftitle={Leaf-restriction Hopf algebras on reduced forests and nested cumulants},
 pdfauthor={Xing Gao and Yong Yu}}

\numberwithin{equation}{section}
\makeatletter
\@namedef{subjclassname@2020}{\textup{2020} Mathematics Subject Classification}
\makeatother
\AtBeginDocument{%
}
\renewcommand{\labelenumi}{\textup{(\theenumi)}}
\renewcommand{\theenumi}{\roman{enumi}}

\usetikzlibrary{trees,positioning,calc}

\usepackage{etoolbox}
\makeatletter
\apptocmd{\@adjustvertspacing}{%
 \abovedisplayskip=2pt plus 1.5pt minus 1pt
 \belowdisplayskip=2pt plus 1.5pt minus 1pt
 \abovedisplayshortskip=0pt plus 1pt
 \belowdisplayshortskip=2pt plus 1pt minus .5pt
 \jot=1.5pt
}{}{}
\def\thm@space@setup{%
 \thm@preskip=3.5pt plus 1pt minus 1pt
 \thm@postskip=3.5pt plus 1pt minus 1pt
}
\patchcmd{\proof}{\topsep6\p@\@plus6\p@}{\topsep3.5\p@\@plus1\p@}{}{}
\patchcmd{\@maketitle}{\global\topskip42\p@}{\global\topskip28\p@}{}{}
\patchcmd{\@setauthors}{\@topsep30\p@}{\@topsep22\p@}{}{}
\patchcmd{\@maketitle}{\dimen@34\p@}{\dimen@24\p@}{}{}
\patchcmd{\@starttoc}{\linespacing\@plus\linespacing}{.5\linespacing\@plus.5\linespacing}{}{}
\patchcmd{\section}{.7\linespacing\@plus\linespacing}{.5\linespacing\@plus.5\linespacing}{}{}
\patchcmd{\section}{.5\linespacing}{.4\linespacing}{}{}
\patchcmd{\subsection}{.5\linespacing\@plus.7\linespacing}{.4\linespacing\@plus.4\linespacing}{}{}
\patchcmd{\@setaddresses}{\footnotesize}{\footnotesize\bigskipamount=3pt plus 1pt}{}{}
\patchcmd{\@starttoc}{\addvspace{32\p@\@plus14\p@}}{\addvspace{8\p@\@plus3\p@}}{}{}
\makeatother
\newtheorem{theorem}{Theorem}[section]
\newtheorem{prop}[theorem]{Proposition}
\newtheorem{corollary}[theorem]{Corollary}
\newtheorem{lemma}[theorem]{Lemma}
\theoremstyle{definition}
\newtheorem{defn}[theorem]{Definition}
\newtheorem{exam}[theorem]{Example}
\newtheorem{remark}[theorem]{Remark}
\newcommand{\mA}{\mathbb A}
\newcommand{\mB}{\mathbb B}
\newcommand{\mC}{\mathbb C}
\newcommand{\mD}{\mathbb D}
\newcommand{\mM}{\mathbb M}

\newcommand{\one}{\mathord{\mathpalette\forestunit\relax}}
\newcommand{\forestunit}[2]{%
 \begingroup
 \setbox0=\hbox{$#1 1$}%
 \resizebox{!}{\ht0}{%
  \begin{tikzpicture}[x=.001pt,y=.001pt,baseline=0pt]
   \path[use as bounding box] (0,0) rectangle (1425,1520);
   \fill[even odd rule]
    (281,0)--(281,121)--(561,121)--(561,1329)--(250,1145)
    --(250,1294)--(625,1520)--(940,1520)--(940,121)
    --(1221,121)--(1221,0)--cycle
    (682,1399)--(682,121)--(819,121)--(819,1399)--cycle;
  \end{tikzpicture}}%
 \endgroup}

\newcommand{\kk}{\mathbf{k}}
\newcommand{\HH}{\mathcal H}
\newcommand{\TT}{\mathcal T}
\newcommand{\FF}{\mathcal F}
\newcommand{\id}{\operatorname{id}}
\newcommand{\bd}{\overline{\Delta}}
\newcommand{\mlabel}[1]{\label{#1}}
\let\mcite\cite

\tikzset{
 rfvertex/.style={circle,fill=black,inner sep=1.55pt,outer sep=0pt},
 rfleaf/.style={circle,draw=black,fill=white,inner sep=1.55pt,outer sep=0pt},
 rfblock/.style={rectangle,draw=black,fill=white,minimum size=5pt,inner sep=0pt,outer sep=0pt},
 every label/.style={font=\scriptsize,inner sep=1pt,outer sep=0pt},
 rflabel/.style={font=\scriptsize,inner sep=0pt,outer sep=0pt},
 label distance=2.2pt}
\newcommand{\rftree}[2][.7]{%
 \begin{tikzpicture}[baseline={([yshift=-.4ex]current bounding box.center)},
 scale=#1,line width=.45pt]
 \csname rfdraw#2\endcsname
 \end{tikzpicture}%
}
\expandafter\def\csname rfdrawcor1\endcsname{%
 \coordinate (v0) at (0.000,0.000);
 \coordinate (v1) at (0.000,0.820);
 \draw (v0)--(v1);
 \node[rfvertex] at (v0) {};
 \node[rfleaf] at (v1) {};
}

\expandafter\def\csname rfdrawcor2\endcsname{%
 \coordinate (v0) at (0.000,0.000);
 \coordinate (v1) at (-0.235,0.820);
 \coordinate (v2) at (0.235,0.820);
 \draw (v0)--(v1) (v0)--(v2);
 \node[rfvertex] at (v0) {};
 \node[rfleaf] at (v1) {};
 \node[rfleaf] at (v2) {};
}

\expandafter\def\csname rfdrawcor3\endcsname{%
 \coordinate (v0) at (0.000,0.000);
 \coordinate (v1) at (-0.470,0.820);
 \coordinate (v2) at (0.000,0.820);
 \coordinate (v3) at (0.470,0.820);
 \draw (v0)--(v1) (v0)--(v2) (v0)--(v3);
 \node[rfvertex] at (v0) {};
 \node[rfleaf] at (v1) {};
 \node[rfleaf] at (v2) {};
 \node[rfleaf] at (v3) {};
}

\expandafter\def\csname rfdrawcor4\endcsname{%
 \coordinate (v0) at (0.000,0.000);
 \coordinate (v1) at (-0.705,0.820);
 \coordinate (v2) at (-0.235,0.820);
 \coordinate (v3) at (0.235,0.820);
 \coordinate (v4) at (0.705,0.820);
 \draw (v0)--(v1) (v0)--(v2) (v0)--(v3) (v0)--(v4);
 \node[rfvertex] at (v0) {};
 \node[rfleaf] at (v1) {};
 \node[rfleaf] at (v2) {};
 \node[rfleaf] at (v3) {};
 \node[rfleaf] at (v4) {};
}

\expandafter\def\csname rfdrawcor5\endcsname{%
 \coordinate (v0) at (-0.000,0.000);
 \coordinate (v1) at (-0.940,0.820);
 \coordinate (v2) at (-0.470,0.820);
 \coordinate (v3) at (0.000,0.820);
 \coordinate (v4) at (0.470,0.820);
 \coordinate (v5) at (0.940,0.820);
 \draw (v0)--(v1) (v0)--(v2) (v0)--(v3) (v0)--(v4) (v0)--(v5);
 \node[rfvertex] at (v0) {};
 \node[rfleaf] at (v1) {};
 \node[rfleaf] at (v2) {};
 \node[rfleaf] at (v3) {};
 \node[rfleaf] at (v4) {};
 \node[rfleaf] at (v5) {};
}

\expandafter\def\csname rfdrawcor6\endcsname{%
 \coordinate (v0) at (0.000,0.000);
 \coordinate (v1) at (-1.175,0.820);
 \coordinate (v2) at (-0.705,0.820);
 \coordinate (v3) at (-0.235,0.820);
 \coordinate (v4) at (0.235,0.820);
 \coordinate (v5) at (0.705,0.820);
 \coordinate (v6) at (1.175,0.820);
 \draw (v0)--(v1) (v0)--(v2) (v0)--(v3) (v0)--(v4) (v0)--(v5) (v0)--(v6);
 \node[rfvertex] at (v0) {};
 \node[rfleaf] at (v1) {};
 \node[rfleaf] at (v2) {};
 \node[rfleaf] at (v3) {};
 \node[rfleaf] at (v4) {};
 \node[rfleaf] at (v5) {};
 \node[rfleaf] at (v6) {};
}

\expandafter\def\csname rfdrawcor7\endcsname{%
 \coordinate (v0) at (0.000,0.000);
 \coordinate (v1) at (-1.410,0.820);
 \coordinate (v2) at (-0.940,0.820);
 \coordinate (v3) at (-0.470,0.820);
 \coordinate (v4) at (0.000,0.820);
 \coordinate (v5) at (0.470,0.820);
 \coordinate (v6) at (0.940,0.820);
 \coordinate (v7) at (1.410,0.820);
 \draw (v0)--(v1) (v0)--(v2) (v0)--(v3) (v0)--(v4) (v0)--(v5) (v0)--(v6) (v0)--(v7);
 \node[rfvertex] at (v0) {};
 \node[rfleaf] at (v1) {};
 \node[rfleaf] at (v2) {};
 \node[rfleaf] at (v3) {};
 \node[rfleaf] at (v4) {};
 \node[rfleaf] at (v5) {};
 \node[rfleaf] at (v6) {};
 \node[rfleaf] at (v7) {};
}

\expandafter\def\csname rfdrawcor8\endcsname{%
 \coordinate (v0) at (0.000,0.000);
 \coordinate (v1) at (-1.645,0.820);
 \coordinate (v2) at (-1.175,0.820);
 \coordinate (v3) at (-0.705,0.820);
 \coordinate (v4) at (-0.235,0.820);
 \coordinate (v5) at (0.235,0.820);
 \coordinate (v6) at (0.705,0.820);
 \coordinate (v7) at (1.175,0.820);
 \coordinate (v8) at (1.645,0.820);
 \draw (v0)--(v1) (v0)--(v2) (v0)--(v3) (v0)--(v4) (v0)--(v5) (v0)--(v6) (v0)--(v7) (v0)--(v8);
 \node[rfvertex] at (v0) {};
 \node[rfleaf] at (v1) {};
 \node[rfleaf] at (v2) {};
 \node[rfleaf] at (v3) {};
 \node[rfleaf] at (v4) {};
 \node[rfleaf] at (v5) {};
 \node[rfleaf] at (v6) {};
 \node[rfleaf] at (v7) {};
 \node[rfleaf] at (v8) {};
}

\expandafter\def\csname rfdrawu\endcsname{%
 \coordinate (v0) at (-0.117,0.000);
 \coordinate (v1) at (-0.470,1.640);
 \coordinate (v2) at (0.235,0.820);
 \coordinate (v3) at (0.000,1.640);
 \coordinate (v4) at (0.470,1.640);
 \draw (v0)--(v1) (v2)--(v3) (v2)--(v4) (v0)--(v2);
 \node[rfvertex] at (v0) {};
 \node[rfleaf] at (v1) {};
 \node[rfvertex] at (v2) {};
 \node[rfleaf] at (v3) {};
 \node[rfleaf] at (v4) {};
}

\expandafter\def\csname rfdrawt\endcsname{%
 \coordinate (v0) at (-0.157,0.000);
 \coordinate (v1) at (-0.705,1.640);
 \coordinate (v2) at (-0.235,1.640);
 \coordinate (v3) at (0.470,0.820);
 \coordinate (v4) at (0.235,1.640);
 \coordinate (v5) at (0.705,1.640);
 \draw (v0)--(v1) (v0)--(v2) (v3)--(v4) (v3)--(v5) (v0)--(v3);
 \node[rfvertex] at (v0) {};
 \node[rfleaf] at (v1) {};
 \node[rfleaf] at (v2) {};
 \node[rfvertex] at (v3) {};
 \node[rfleaf] at (v4) {};
 \node[rfleaf] at (v5) {};
}

\expandafter\def\csname rfdrawbinary4\endcsname{%
 \coordinate (v0) at (-0.000,0.000);
 \coordinate (v1) at (-0.470,0.820);
 \coordinate (v2) at (-0.705,1.640);
 \coordinate (v3) at (-0.235,1.640);
 \coordinate (v4) at (0.470,0.820);
 \coordinate (v5) at (0.235,1.640);
 \coordinate (v6) at (0.705,1.640);
 \draw (v1)--(v2) (v1)--(v3) (v0)--(v1) (v4)--(v5) (v4)--(v6) (v0)--(v4);
 \node[rfvertex] at (v0) {};
 \node[rfvertex] at (v1) {};
 \node[rfleaf] at (v2) {};
 \node[rfleaf] at (v3) {};
 \node[rfvertex] at (v4) {};
 \node[rfleaf] at (v5) {};
 \node[rfleaf] at (v6) {};
}

\expandafter\def\csname rfdrawchain4\endcsname{%
 \coordinate (v0) at (-0.294,0.000);
 \coordinate (v1) at (-0.705,2.460);
 \coordinate (v2) at (0.117,0.820);
 \coordinate (v3) at (-0.235,2.460);
 \coordinate (v4) at (0.470,1.640);
 \coordinate (v5) at (0.235,2.460);
 \coordinate (v6) at (0.705,2.460);
 \draw (v0)--(v1) (v2)--(v3) (v4)--(v5) (v4)--(v6) (v2)--(v4) (v0)--(v2);
 \node[rfvertex] at (v0) {};
 \node[rfleaf] at (v1) {};
 \node[rfvertex] at (v2) {};
 \node[rfleaf] at (v3) {};
 \node[rfvertex] at (v4) {};
 \node[rfleaf] at (v5) {};
 \node[rfleaf] at (v6) {};
}

\expandafter\def\csname rfdrawunary\endcsname{%
 \coordinate (v0) at (0.000,0.000);
 \coordinate (v1) at (0.000,0.820);
 \coordinate (v2) at (-0.235,1.640);
 \coordinate (v3) at (0.235,1.640);
 \draw (v1)--(v2) (v1)--(v3) (v0)--(v1);
 \node[rfvertex] at (v0) {};
 \node[rfvertex] at (v1) {};
 \node[rfleaf] at (v2) {};
 \node[rfleaf] at (v3) {};
}

\expandafter\def\csname rfdrawbadpath\endcsname{%
 \coordinate (v0) at (0.000,0.000);
 \coordinate (v1) at (-0.235,1.640);
 \coordinate (v2) at (0.235,0.820);
 \coordinate (v3) at (0.235,1.640);
 \draw (v0)--(v1) (v2)--(v3) (v0)--(v2);
 \node[rfvertex] at (v0) {};
 \node[rfleaf] at (v1) {};
 \node[rfvertex] at (v2) {};
 \node[rfleaf] at (v3) {};
}

\expandafter\def\csname rfdrawbadroot\endcsname{%
 \coordinate (v0) at (0.000,0.000);
 \coordinate (v1) at (0.000,0.820);
 \coordinate (v2) at (0.000,1.640);
 \draw (v1)--(v2) (v0)--(v1);
 \node[rfvertex] at (v0) {};
 \node[rfvertex] at (v1) {};
 \node[rfleaf] at (v2) {};
}

\expandafter\def\csname rfdrawcapacity\endcsname{%
 \coordinate (v0) at (-0.627,0.000);
 \coordinate (v1) at (-2.350,0.820);
 \coordinate (v2) at (-2.585,1.640);
 \coordinate (v3) at (-2.115,1.640);
 \coordinate (v4) at (-0.940,0.820);
 \coordinate (v5) at (-1.645,1.640);
 \coordinate (v6) at (-1.175,1.640);
 \coordinate (v7) at (-0.705,1.640);
 \coordinate (v8) at (-0.235,1.640);
 \coordinate (v9) at (1.410,0.820);
 \coordinate (v10) at (0.235,1.640);
 \coordinate (v11) at (0.705,1.640);
 \coordinate (v12) at (1.175,1.640);
 \coordinate (v13) at (1.645,1.640);
 \coordinate (v14) at (2.115,1.640);
 \coordinate (v15) at (2.585,1.640);
 \draw (v1)--(v2) (v1)--(v3) (v0)--(v1) (v4)--(v5) (v4)--(v6) (v4)--(v7) (v4)--(v8) (v0)--(v4) (v9)--(v10) (v9)--(v11) (v9)--(v12) (v9)--(v13) (v9)--(v14) (v9)--(v15) (v0)--(v9);
 \node[rfvertex] at (v0) {};
 \node[rfvertex] at (v1) {};
 \node[rfleaf] at (v2) {};
 \node[rfleaf] at (v3) {};
 \node[rfvertex] at (v4) {};
 \node[rfleaf] at (v5) {};
 \node[rfleaf] at (v6) {};
 \node[rfleaf] at (v7) {};
 \node[rfleaf] at (v8) {};
 \node[rfvertex] at (v9) {};
 \node[rfleaf] at (v10) {};
 \node[rfleaf] at (v11) {};
 \node[rfleaf] at (v12) {};
 \node[rfleaf] at (v13) {};
 \node[rfleaf] at (v14) {};
 \node[rfleaf] at (v15) {};
}

\expandafter\def\csname rfdrawbottleneck\endcsname{%
 \coordinate (v0) at (-0.705,0.000);
 \coordinate (v1) at (-1.880,0.820);
 \coordinate (v2) at (-2.115,1.640);
 \coordinate (v3) at (-1.645,1.640);
 \coordinate (v4) at (0.470,0.820);
 \coordinate (v5) at (-1.175,1.640);
 \coordinate (v6) at (-0.705,1.640);
 \coordinate (v7) at (-0.235,1.640);
 \coordinate (v8) at (0.235,1.640);
 \coordinate (v9) at (0.705,1.640);
 \coordinate (v10) at (1.175,1.640);
 \coordinate (v11) at (1.645,1.640);
 \coordinate (v12) at (2.115,1.640);
 \draw (v1)--(v2) (v1)--(v3) (v0)--(v1) (v4)--(v5) (v4)--(v6) (v4)--(v7) (v4)--(v8) (v4)--(v9) (v4)--(v10) (v4)--(v11) (v4)--(v12) (v0)--(v4);
 \node[rfvertex] at (v0) {};
 \node[rfvertex] at (v1) {};
 \node[rfleaf] at (v2) {};
 \node[rfleaf] at (v3) {};
 \node[rfvertex] at (v4) {};
 \node[rfleaf] at (v5) {};
 \node[rfleaf] at (v6) {};
 \node[rfleaf] at (v7) {};
 \node[rfleaf] at (v8) {};
 \node[rfleaf] at (v9) {};
 \node[rfleaf] at (v10) {};
 \node[rfleaf] at (v11) {};
 \node[rfleaf] at (v12) {};
}

\expandafter\def\csname rfdrawsource6\endcsname{%
 \coordinate (v0) at (-0.470,0.000);
 \coordinate (v1) at (-1.175,1.640);
 \coordinate (v2) at (-0.705,1.640);
 \coordinate (v3) at (0.470,0.820);
 \coordinate (v4) at (-0.235,1.640);
 \coordinate (v5) at (0.235,1.640);
 \coordinate (v6) at (0.705,1.640);
 \coordinate (v7) at (1.175,1.640);
 \draw (v0)--(v1) (v0)--(v2) (v3)--(v4) (v3)--(v5) (v3)--(v6) (v3)--(v7) (v0)--(v3);
 \node[rfvertex] at (v0) {};
 \node[rfleaf] at (v1) {};
 \node[rfleaf] at (v2) {};
 \node[rfvertex] at (v3) {};
 \node[rfleaf] at (v4) {};
 \node[rfleaf] at (v5) {};
 \node[rfleaf] at (v6) {};
 \node[rfleaf] at (v7) {};
}

\expandafter\def\csname rfdrawvalid3\endcsname{%
 \coordinate (v0) at (-0.117,0.000);
 \coordinate (v1) at (-0.470,1.640);
 \coordinate (v2) at (0.235,0.820);
 \coordinate (v3) at (0.000,1.640);
 \coordinate (v4) at (0.470,1.640);
 \draw (v0)--(v1) (v2)--(v3) (v2)--(v4) (v0)--(v2);
 \node[rfvertex] at (v0) {};
 \node[rfleaf] at (v1) {};
 \node[rfvertex] at (v2) {};
 \node[rfleaf] at (v3) {};
 \node[rfleaf] at (v4) {};
}

\expandafter\def\csname rfdrawnontriv5\endcsname{%
 \coordinate (v0) at (-0.176,0.000);
 \coordinate (v1) at (-0.940,1.640);
 \coordinate (v2) at (-0.470,1.640);
 \coordinate (v3) at (0.000,1.640);
 \coordinate (v4) at (0.705,0.820);
 \coordinate (v5) at (0.470,1.640);
 \coordinate (v6) at (0.940,1.640);
 \draw (v0)--(v1) (v0)--(v2) (v0)--(v3) (v4)--(v5) (v4)--(v6) (v0)--(v4);
 \node[rfvertex] at (v0) {};
 \node[rfleaf] at (v1) {};
 \node[rfleaf] at (v2) {};
 \node[rfleaf] at (v3) {};
 \node[rfvertex] at (v4) {};
 \node[rfleaf] at (v5) {};
 \node[rfleaf] at (v6) {};
}

\expandafter\def\csname rfdrawmixed4\endcsname{%
 \coordinate (v0) at (0.000,0.000);
 \coordinate (v1) at (-0.705,0.820);
 \coordinate (v2) at (-0.235,0.820);
 \coordinate (v3) at (0.235,0.820);
 \coordinate (v4) at (0.705,0.820);
 \draw (v0)--(v1) (v0)--(v2) (v0)--(v3) (v0)--(v4);
 \node[rfvertex] at (v0) {};
 \node[rfleaf,label=above:{$a^1$}] at (v1) {};
 \node[rfleaf,label=above:{$a^1$}] at (v2) {};
 \node[rfleaf,label=above:{$b^2$}] at (v3) {};
 \node[rfleaf,label=above:{$b^2$}] at (v4) {};
}

\expandafter\def\csname rfdrawmono2\endcsname{%
 \coordinate (v0) at (0.000,0.000);
 \coordinate (v1) at (-0.235,0.820);
 \coordinate (v2) at (0.235,0.820);
 \draw (v0)--(v1) (v0)--(v2);
 \node[rfvertex] at (v0) {};
 \node[rfleaf,label=above:{$a^1$}] at (v1) {};
 \node[rfleaf,label=above:{$a^1$}] at (v2) {};
}

\expandafter\def\csname rfdrawmixed2\endcsname{%
 \coordinate (v0) at (0.000,0.000);
 \coordinate (v1) at (-0.235,0.820);
 \coordinate (v2) at (0.235,0.820);
 \draw (v0)--(v1) (v0)--(v2);
 \node[rfvertex] at (v0) {};
 \node[rfleaf,label=above:{$a^1$}] at (v1) {};
 \node[rfleaf,label=above:{$b^2$}] at (v2) {};
}

\expandafter\def\csname rfdrawmixedchain\endcsname{%
 \coordinate (v0) at (-0.117,0.000);
 \coordinate (v1) at (-0.470,1.640);
 \coordinate (v2) at (0.235,0.820);
 \coordinate (v3) at (0.000,1.640);
 \coordinate (v4) at (0.470,1.640);
 \draw (v0)--(v1) (v2)--(v3) (v2)--(v4) (v0)--(v2);
 \node[rfvertex,label=below:{$r$}] at (v0) {};
 \node[rfleaf,label=above:{$a^1$}] at (v1) {};
 \node[rfvertex,label=right:{$v$}] at (v2) {};
 \node[rfleaf,label=above:{$a^1$}] at (v3) {};
 \node[rfleaf,label=above:{$b^2$}] at (v4) {};
}

\expandafter\def\csname rfdrawnonmixchain\endcsname{%
 \coordinate (v0) at (-0.117,0.000);
 \coordinate (v1) at (-0.470,1.640);
 \coordinate (v2) at (0.235,0.820);
 \coordinate (v3) at (0.000,1.640);
 \coordinate (v4) at (0.470,1.640);
 \draw (v0)--(v1) (v2)--(v3) (v2)--(v4) (v0)--(v2);
 \node[rfvertex,label=below:{$r$}] at (v0) {};
 \node[rfleaf,label=above:{$b^2$}] at (v1) {};
 \node[rfvertex,label=right:{$v$}] at (v2) {};
 \node[rfleaf,label=above:{$a^1$}] at (v3) {};
 \node[rfleaf,label=above:{$a^1$}] at (v4) {};
}

\expandafter\def\csname rfdrawtlabels\endcsname{%
 \coordinate (v0) at (-0.157,0.000);
 \coordinate (v1) at (-0.705,1.640);
 \coordinate (v2) at (-0.235,1.640);
 \coordinate (v3) at (0.470,0.820);
 \coordinate (v4) at (0.235,1.640);
 \coordinate (v5) at (0.705,1.640);
 \draw (v0)--(v1) (v0)--(v2) (v3)--(v4) (v3)--(v5) (v0)--(v3);
 \node[rfvertex] at (v0) {};
 \node[rfleaf,label=above:{$\ell_1$}] at (v1) {};
 \node[rfleaf,label=above:{$\ell_2$}] at (v2) {};
 \node[rfvertex] at (v3) {};
 \node[rfleaf,label=above:{$\ell_3$}] at (v4) {};
 \node[rfleaf,label=above:{$\ell_4$}] at (v5) {};
}

\expandafter\def\csname rfdrawtleft\endcsname{%
 \coordinate (v0) at (0.000,0.000);
 \coordinate (v1) at (-0.235,1.640);
 \coordinate (v2) at (0.235,0.820);
 \coordinate (v3) at (0.235,1.640);
 \draw (v0)--(v1) (v2)--(v3) (v0)--(v2);
 \node[rfvertex] at (v0) {};
 \node[rfleaf,label=above:{$\ell_1$}] at (v1) {};
 \node[rfvertex] at (v2) {};
 \node[rfleaf,label=above:{$\ell_3$}] at (v3) {};
}

\expandafter\def\csname rfdrawtright\endcsname{%
 \coordinate (v0) at (0.000,0.000);
 \coordinate (v1) at (-0.235,1.640);
 \coordinate (v2) at (0.235,0.820);
 \coordinate (v3) at (0.235,1.640);
 \draw (v0)--(v1) (v2)--(v3) (v0)--(v2);
 \node[rfvertex] at (v0) {};
 \node[rfleaf,label=above:{$\ell_2$}] at (v1) {};
 \node[rfvertex] at (v2) {};
 \node[rfleaf,label=above:{$\ell_4$}] at (v3) {};
}

\expandafter\def\csname rfdrawsource6labels\endcsname{%
 \begin{scope}[xscale=1.15]
 \coordinate (v0) at (-0.470,0.000);
 \coordinate (v1) at (-1.175,1.640);
 \coordinate (v2) at (-0.705,1.640);
 \coordinate (v3) at (0.470,0.820);
 \coordinate (v4) at (-0.235,1.640);
 \coordinate (v5) at (0.235,1.640);
 \coordinate (v6) at (0.705,1.640);
 \coordinate (v7) at (1.175,1.640);
 \draw (v0)--(v1) (v0)--(v2) (v3)--(v4) (v3)--(v5) (v3)--(v6) (v3)--(v7) (v0)--(v3);
 \node[rfvertex] at (v0) {};
 \node[rfleaf,label=above:{$\ell_1$}] at (v1) {};
 \node[rfleaf,label=above:{$\ell_2$}] at (v2) {};
 \node[rfvertex] at (v3) {};
 \node[rfleaf,label=above:{$\ell_3$}] at (v4) {};
 \node[rfleaf,label=above:{$\ell_4$}] at (v5) {};
 \node[rfleaf,label=above:{$\ell_5$}] at (v6) {};
 \node[rfleaf,label=above:{$\ell_6$}] at (v7) {};
 \end{scope}
}

\expandafter\def\csname rfdrawleft3\endcsname{%
 \coordinate (v0) at (-0.117,0.000);
 \coordinate (v1) at (-0.470,1.640);
 \coordinate (v2) at (0.235,0.820);
 \coordinate (v3) at (0.000,1.640);
 \coordinate (v4) at (0.470,1.640);
 \draw (v0)--(v1) (v2)--(v3) (v2)--(v4) (v0)--(v2);
 \node[rfvertex] at (v0) {};
 \node[rfleaf,label=above:{$\ell_1$}] at (v1) {};
 \node[rfvertex] at (v2) {};
 \node[rfleaf,label=above:{$\ell_3$}] at (v3) {};
 \node[rfleaf,label=above:{$\ell_4$}] at (v4) {};
}

\expandafter\def\csname rfdrawright3\endcsname{%
 \coordinate (v0) at (-0.117,0.000);
 \coordinate (v1) at (-0.470,1.640);
 \coordinate (v2) at (0.235,0.820);
 \coordinate (v3) at (0.000,1.640);
 \coordinate (v4) at (0.470,1.640);
 \draw (v0)--(v1) (v2)--(v3) (v2)--(v4) (v0)--(v2);
 \node[rfvertex] at (v0) {};
 \node[rfleaf,label=above:{$\ell_2$}] at (v1) {};
 \node[rfvertex] at (v2) {};
 \node[rfleaf,label=above:{$\ell_5$}] at (v3) {};
 \node[rfleaf,label=above:{$\ell_6$}] at (v4) {};
}

\expandafter\def\csname rfdrawfourbinary\endcsname{%
 \coordinate (v0) at (-0.000,0.000);
 \coordinate (v1) at (-1.410,0.820);
 \coordinate (v2) at (-1.645,1.640);
 \coordinate (v3) at (-1.175,1.640);
 \coordinate (v4) at (-0.470,0.820);
 \coordinate (v5) at (-0.705,1.640);
 \coordinate (v6) at (-0.235,1.640);
 \coordinate (v7) at (0.470,0.820);
 \coordinate (v8) at (0.235,1.640);
 \coordinate (v9) at (0.705,1.640);
 \coordinate (v10) at (1.410,0.820);
 \coordinate (v11) at (1.175,1.640);
 \coordinate (v12) at (1.645,1.640);
 \draw (v1)--(v2) (v1)--(v3) (v0)--(v1) (v4)--(v5) (v4)--(v6) (v0)--(v4) (v7)--(v8) (v7)--(v9) (v0)--(v7) (v10)--(v11) (v10)--(v12) (v0)--(v10);
 \node[rfvertex] at (v0) {};
 \node[rfvertex] at (v1) {};
 \node[rfleaf] at (v2) {};
 \node[rfleaf] at (v3) {};
 \node[rfvertex] at (v4) {};
 \node[rfleaf] at (v5) {};
 \node[rfleaf] at (v6) {};
 \node[rfvertex] at (v7) {};
 \node[rfleaf] at (v8) {};
 \node[rfleaf] at (v9) {};
 \node[rfvertex] at (v10) {};
 \node[rfleaf] at (v11) {};
 \node[rfleaf] at (v12) {};
}

\expandafter\def\csname rfdrawmixed31\endcsname{%
 \coordinate (v0) at (0,0);
 \coordinate (v1) at (-.705,.82);
 \coordinate (v2) at (-.235,.82);
 \coordinate (v3) at (.235,.82);
 \coordinate (v4) at (.705,.82);
 \draw (v0)--(v1) (v0)--(v2) (v0)--(v3) (v0)--(v4);
 \node[rfvertex] at (v0) {};
 \node[rfleaf,label=above:{$a^1$}] at (v1) {};
 \node[rfleaf,label=above:{$a^1$}] at (v2) {};
 \node[rfleaf,label=above:{$a^1$}] at (v3) {};
 \node[rfleaf,label=above:{$b^2$}] at (v4) {};
}

\expandafter\def\csname rfdrawmono2b\endcsname{%
 \coordinate (v0) at (0.000,0.000);
 \coordinate (v1) at (-0.235,0.820);
 \coordinate (v2) at (0.235,0.820);
 \draw (v0)--(v1) (v0)--(v2);
 \node[rfvertex] at (v0) {};
 \node[rfleaf,label=above:{$b^2$}] at (v1) {};
 \node[rfleaf,label=above:{$b^2$}] at (v2) {};
}

\expandafter\def\csname rfdrawreducedright\endcsname{%
 \draw (0,0)--(-.3,.82) (0,0)--(.3,.82);
 \node[rfvertex] at (0,0) {};
 \node[rfleaf,label=above:{$\ell_2$}] at (-.3,.82) {};
 \node[rfleaf,label=above:{$\ell_4$}] at (.3,.82) {};
}

\newcommand{\admpic}[1]{%
 \begin{tikzpicture}[
  baseline={([yshift=-.5ex]current bounding box.center)},
  x=.6cm,y=.45cm,line width=.55pt,
  av/.style={circle,fill,inner sep=1.7pt},
  al/.style={rfleaf},
  every node/.style={font=\small},label distance=2.2pt]
  #1
 \end{tikzpicture}%
}
\newcommand{\admcorolla}[2]{\admpic{%
 \draw (-.7,1.2)--(0,0)--(.7,1.2);
 \node[av,label=below:$r$] at (0,0) {};
 \node[al,label=above:{$#1$}] at (-.7,1.2) {};
 \node[al,label=above:{$#2$}] at (.7,1.2) {};
}}
\newcommand{\admchain}[3]{\admpic{%
 \draw (-.9,1.1)--(0,0)--(.75,1.1);
 \draw (.05,2.3)--(.75,1.1)--(1.45,2.3);
 \node[av,label=below:$r$] at (0,0) {};
 \node[av,label=right:$v$] at (.75,1.1) {};
 \node[al,label=above:{$#1$}] at (-.9,1.1) {};
 \node[al,label=above:{$#2$}] at (.05,2.3) {};
 \node[al,label=above:{$#3$}] at (1.45,2.3) {};
}}
\newcommand{\admbranch}[4]{\admpic{%
 \draw (0,0)--(-1,1.1)
       (0,0)--(0,1.1)
       (0,0)--(1.2,1.1);
 \draw (.5,2.3)--(1.2,1.1)--(1.9,2.3);
 \node[av,label=below:$r$] at (0,0) {};
 \node[av,label=right:$v$] at (1.2,1.1) {};
 \node[al,label=above:{$#1$}] at (-1,1.1) {};
 \node[al,label=above:{$#2$}] at (0,1.1) {};
 \node[al,label=above:{$#3$}] at (.5,2.3) {};
 \node[al,label=above:{$#4$}] at (1.9,2.3) {};
}}

\expandafter\def\csname rfdrawcor4labels\endcsname{%
 \csname rfdrawcor4\endcsname
 \foreach \i in {1,...,4}{%
  \node[rflabel,above=5pt]
   at (v\i) {$\ell_{\i}$};
 }
}

\expandafter\def\csname rfdrawunionleft\endcsname{%
 \coordinate (v) at (0,0);
 \coordinate (w) at (0,.9);
 \draw (v)--(w) (v)--(-.9,.9)
       (w)--(-.45,1.8) (w)--(.1,1.8);
 \node[rfvertex,label=below:{$v$}] at (v) {};
 \node[rfvertex,label=right:{$w$}] at (w) {};
 \node[rfleaf,label=above:{$\ell_5$}] at (-.9,.9) {};
 \node[rfleaf,label=above:{$\ell_1$}] at (-.45,1.8) {};
 \node[rfleaf,label=above:{$\ell_2$}] at (.1,1.8) {};
}
\expandafter\def\csname rfdrawunionright\endcsname{%
 \coordinate (v) at (0,0);
 \coordinate (w) at (0,.9);
 \draw (v)--(w) (v)--(.9,.9)
       (w)--(-.1,1.8) (w)--(.45,1.8);
 \node[rfvertex,label=below:{$v$}] at (v) {};
 \node[rfvertex,label=left:{$w$}] at (w) {};
 \node[rfleaf,label=above:{$\ell_6$}] at (.9,.9) {};
 \node[rfleaf,label=above:{$\ell_3$}] at (-.1,1.8) {};
 \node[rfleaf,label=above:{$\ell_4$}] at (.45,1.8) {};
}
\expandafter\def\csname rfdrawunionwhole\endcsname{%
 \coordinate (v) at (0,0);
 \coordinate (w) at (0,.9);
 \draw (v)--(w) (v)--(-1,.9) (v)--(1,.9);
 \foreach \x/\lab in {-.7/1,-.23/2,.23/3,.7/4}{%
  \draw (w)--(\x,1.8);
  \node[rfleaf,label=above:{$\ell_{\lab}$}] at (\x,1.8) {};
 }
 \node[rfvertex,label=below:{$v$}] at (v) {};
 \node[rfvertex,label=right:{$w$}] at (w) {};
 \node[rfleaf,label=above:{$\ell_5$}] at (-1,.9) {};
 \node[rfleaf,label=above:{$\ell_6$}] at (1,.9) {};
}

\newcommand{\rfboundsource}{%
\begin{tikzpicture}[scale=.75,line width=.45pt,
 baseline={([yshift=-.4ex]current bounding box.center)}]
 \csname rfdrawsource6\endcsname
 \node[rflabel,below left=3pt] at (v0) {$r$};
 \node[rflabel,right=4.5pt] at (v3) {$v$};
\end{tikzpicture}%
}

\newcommand{\rfboundcorolla}{%
\begin{tikzpicture}[scale=.75,line width=.45pt,
 baseline={([yshift=-.4ex]current bounding box.center)}]
 \csname rfdrawcor2\endcsname
 \node[rflabel,below left=3pt] at (v0) {$r$};
\end{tikzpicture}%
}

\newcommand{\rfcapacitylabels}{%
\begin{tikzpicture}[line width=.45pt]
 \csname rfdrawcapacity\endcsname
 \foreach \j [count=\i from 1] in
   {2,3,5,6,7,8,10,11,12,13,14,15}{%
  \node[rflabel,above=5pt]
   at (v\j) {$\ell_{\i}$};}
 \node[below=5pt,inner sep=0pt,outer sep=0pt] at (v0) {$\tau$};
\end{tikzpicture}%
}

\newcommand{\rfbottlenecklabels}{%
\begin{tikzpicture}[line width=.45pt]
 \csname rfdrawbottleneck\endcsname
 \foreach \j [count=\i from 1] in
   {2,3,5,6,7,8,9,10,11,12}{%
  \node[rflabel,above=5pt]
   at (v\j) {$\ell_{\i}$};}
 \node[below=5pt,inner sep=0pt,outer sep=0pt] at (v0) {$\tau'$};
\end{tikzpicture}%
}

\newcommand{\rfprimitivebinary}{%
\begin{tikzpicture}[
  x=.8cm,y=.8cm,line width=.45pt,
  baseline={([yshift=-.5ex]current bounding box.center)}]
  \draw (-.65,.85)--(0,0)--(.65,.85);
  \node[rfvertex] at (0,0) {};
  \node[above,inner sep=2pt] at (-.65,.85) {$U_1$};
  \node[above,inner sep=2pt] at (.65,.85) {$U_2$};
 \end{tikzpicture}%
}

\newcommand{\rfprimitiveternary}{%
\begin{tikzpicture}[
  x=.8cm,y=.8cm,line width=.45pt,
  baseline={([yshift=-.5ex]current bounding box.center)}]
  \draw (-.85,.85)--(0,0)--(.85,.85)
        (0,0)--(0,.85);
  \node[rfvertex] at (0,0) {};
  \node[above,inner sep=2pt] at (-.85,.85) {$U_1$};
  \node[above,inner sep=2pt] at (0,.85) {$U_2$};
  \node[above,inner sep=2pt] at (.85,.85) {$U_3$};
 \end{tikzpicture}%
}

\expandafter\def\csname rfdrawtwocor4\endcsname{%
 \node[rfvertex] (r) at (0,0) {};
 \foreach \j/\c in {1/-1.1,2/1.1}{%
  \node[rfvertex] (v\j) at (\c,.85) {};
  \draw (r)--(v\j);
  \foreach \k/\dx in {1/-.66,2/-.22,3/.22,4/.66}{%
   \node[rfleaf] (l\j\k) at ({\c+\dx},1.7) {};
   \draw (v\j)--(l\j\k);
  }
 }
}

\newcommand{\rfrestrictsix}[2]{%
 \ifnum\numexpr#1+#2\relax=0
  \one
 \else
  \begin{tikzpicture}[scale=.58,line width=.45pt,
   baseline={([yshift=-.4ex]current bounding box.center)}]
   \node[rfvertex,label=below:{$r$}] (r) at (0,0) {};
   \ifnum#2>0
    \ifnum#1>0\def\rfchildx{.45}\else\def\rfchildx{0}\fi
    \node[rfvertex,label=right:{$v$}] (v) at (\rfchildx,.82) {};
    \draw (r)--(v);
    \foreach \k in {1,...,#2}{%
     \node[rfleaf] (b\k) at ({\rfchildx+.4*(\k-(#2+1)/2)},1.64) {};
     \draw (v)--(b\k);
    }
    \ifnum#1>0
     \foreach \k in {1,...,#1}{%
      \node[rfleaf] (a\k) at ({-.45-.4*(#1-\k)},1.64) {};
      \draw (r)--(a\k);
     }
    \fi
   \else
    \foreach \k in {1,...,#1}{%
     \node[rfleaf] (a\k) at ({.4*(\k-(#1+1)/2)},.82) {};
     \draw (r)--(a\k);
    }
   \fi
  \end{tikzpicture}%
 \fi
}

\newcommand{\rfcumulantcor}[1]{%
 \begin{tikzpicture}[scale=.85,line width=.45pt,
  baseline={([yshift=-.4ex]current bounding box.center)}]
  \csname rfdrawcor#1\endcsname
  \foreach \j in {1,...,#1}{%
   \node[rflabel,above=5pt] at (v\j) {$a_{\j}$};}
 \end{tikzpicture}%
}
\newcommand{\rfcumulantnested}{%
 \begin{tikzpicture}[scale=.85,line width=.45pt,
  baseline={([yshift=-.4ex]current bounding box.center)}]
  \csname rfdrawu\endcsname
  \node[rflabel,above=5pt] at (v1) {$a_1$};
  \node[rflabel,above=5pt] at (v3) {$a_2$};
  \node[rflabel,above=5pt] at (v4) {$a_3$};
 \end{tikzpicture}%
}

\newcommand{\rfcumulantbinary}{%
 \begin{tikzpicture}[scale=.85,line width=.45pt,
  baseline={([yshift=-.4ex]current bounding box.center)}]
  \csname rfdrawbinary4\endcsname
  \node[rflabel,above=5pt] at (v2) {$a_1$};
  \node[rflabel,above=5pt] at (v3) {$a_2$};
  \node[rflabel,above=5pt] at (v5) {$a_3$};
  \node[rflabel,above=5pt] at (v6) {$a_4$};
 \end{tikzpicture}%
}

\providecommand{\NN}{\mathbf{N}}  

\title[Reduced forests and nested cumulants]{Leaf-restriction Hopf algebras on reduced forests\\
and nested cumulants}

\author[Xing Gao]{Xing Gao } 
\address{School of Mathematics and Statistics, Lanzhou University,
Lanzhou, 730000, China; Gansu Provincial Research Center for Basic Disciplines of Mathematics and Statistics, Lanzhou, 730070, China}
\email{gaoxing@lzu.edu.cn}
\author{Yong Yu}
\address{School of Mathematics and Statistics, Lanzhou University,
Lanzhou, 730000, China}
\email{yuyong\_lzu@yeah.net}
\date{}

\begin{document}
\begin{abstract}
We construct  leaf-restriction Hopf algebras on reduced forests subject to local admissibility bounds, without contracting edges, and characterize coassociativity by an explicit compatibility condition. Admissible leaf partitions yield a cancellation-free antipode formula
and a basis of the space of primitive elements that freely generates
the Hopf algebra as a commutative algebra.  The maximum admissible block number $\mathcal N_\lambda(\tau)$
determines the reduced-coproduct depth of $\tau$ and satisfies
a recursion for reduced and mixing trees.  As an application, we recover nested cumulants by evaluating the
primitive elements associated with the blocks of admissible leaf partitions. Under approximate factorization, we bound the filtered degree of each such value in terms of the leaf degrees
and the maximum admissible block number.
\end{abstract}
\maketitle
\setcounter{footnote}{0}
\renewcommand{\thefootnote}{\arabic{footnote}}
\setcounter{tocdepth}{2}
\tableofcontents
\setcounter{section}{0}
\allowdisplaybreaks
\flushbottom
\interfootnotelinepenalty=10000

\section{Introduction}

\subsection{Background and motivation.}
\mlabel{subsec:intro-background}

Cumulants express the part of a joint moment that remains after subtracting contributions from products of lower-order cumulants. The classical moment--cumulant relations are governed by set partitions and M\"obius inversion~\mcite{McCullagh1987,Speed1983}, while free cumulants admit analogous relations indexed by noncrossing partitions~\mcite{Speicher1994,Speicher1997,NS2006}. Partition formulas also describe cumulants of products~\mcite{LeonovShiryaev1959} and the behavior of cumulants under conditioning~\mcite{Brillinger1969}.
In the latter formula, the conditional cumulants associated with the
blocks of a partition serve as arguments of an outer joint cumulant.

An algebraic setting for such identities is provided by a vector space equipped with two commutative unital multiplications. The associated cumulants measure the difference between the two products through a moment--cumulant relation. Burchardt represents their iterated compositions by nonplanar reduced trees: external leaves carry the inputs, and each internal vertex applies a cumulant to the values of its children~\mcite{Burchardt2020}. Reducedness excludes unary vertices, consistently with the identity $\kappa_1=\id$. When the input labels are divided into classes, mixing forests describe the interaction between the two multiplications~\mcite{Burchardt2020}. This raises a structural question: 
\begin{quote}
Can the restrictions of these trees to subsets of their inputs be organized into a Hopf algebra that also retains the information needed for nested evaluation?
\end{quote}
Our first motivation is to answer this question without contracting edges. Contracting a unary vertex created by restriction would remove one of the original sites of cumulant composition. Instead, we retain the original paths and admit only restrictions satisfying the required local constraints. Reducedness and mixing share a common local form. For each internal vertex $v$, let $I(v)$ be the set
of its internal children and $\mM(v)$ the multiset of
labels on its external-leaf children. The two basic
bounds at $v$ are
\[
 \lambda_{\rm red}(\mM(v))
 :=\max\{0,2-|\mM(v)|\},
 \quad
 \lambda_{\rm mix}(\mM(v))
 :=\max\{0,2-n(\mM(v))\}.
\]
Both reducedness and the mixing condition can then
be expressed as
\[
 |I(v)|\geq\lambda(\mM(v)).
\]
A general bound $\lambda\geq\lambda_{\rm red}$ therefore provides a common framework for reduced and mixing forests and for further local constraints. However, selecting admissible restrictions only guarantees that the coproduct takes values in the intended tensor product; it does not by itself guarantee coassociativity. Restrictions to leaf sets $L_1,L_2$ with $L_1\cap L_2=\varnothing$ may share internal children, so taking their union need not add the numbers of internal children. Determining the exact compatibility condition on $\lambda$ is consequently an essential part of the construction.

The leaf-restriction coproduct differs from familiar rooted-tree coproducts. The Connes--Kreimer coproduct is defined by admissible cuts~\mcite{ConnesKreimer1998}, while extraction--contraction coproducts replace extracted subforests by vertices~\mcite{CalaqueEbrahimiManchon2011}. Here both nonempty restrictions of a tree retain its original root and may share internal vertices and edges. This preserves the locations at which the local bounds are tested. General perspectives on combinatorial Hopf algebras can be found in~\mcite{AguiarBergeronSottile2006,AguiarMahajan2010,Schmitt1994}.

Our second motivation is to recover nested cumulants from the
evaluations of the primitive elements associated with trees. Convolution logarithms and the structure of connected commutative and cocommutative Hopf algebras are classical~\mcite{MilnorMoore1965,Patras1993,Patras1994,Reutenauer1993}. Lie idempotents also play a role in the Hopf-algebraic approach to renormalization~\mcite{EbrahimiGraciaBondiaPatras2007}. Hopf-algebraic treatments of cumulants and deformations of products also provide important precedents~\mcite{EbrahimiPatras2015,EbrahimiPatras2018,EbrahimiPatras2019,EbrahimiPatrasTapiaZambotti2020}. In our setting, the primitive projection replaces a tree by a signed sum of forests indexed by admissible leaf partitions. Under approximate factorization, the components of such a forest can have a smaller total degree loss than the original nested cumulant. Thus passing to primitive generators does not automatically improve the filtered degree bound after evaluation. We determine which combinatorial invariant controls this bound and characterize when equality holds.

\subsection{Nested cumulants.}\mlabel{subsec:nestcum}

Brillinger's law of total cumulance explains why one cumulant may naturally become an argument of another. After conditioning on a fixed sigma-algebra, the joint cumulant within each block of a set partition is itself a random variable. Taking the unconditional joint cumulant of these block values accounts for their joint variation as the conditioning information varies. Summing the resulting contributions over all set partitions recovers the joint cumulant of the original arguments~\mcite{Brillinger1969}. Lehner established a free analogue for two successive conditional expectations, in which nested cumulants indexed by noncrossing partitions determine the free cumulants of the composite expectation~\mcite{Lehner2013}.

In scalar moment--cumulant formulas, the cumulants associated with the blocks of a partition enter through their product. The classical formula sums over all set partitions~\mcite{Speed1983}, the free formula over noncrossing partitions~\mcite{Speicher1994,Speicher1997,NS2006}, and the Boolean formula over interval partitions. In the monotone formula, the nesting order of the blocks determines the weight of their product~\mcite{EbrahimiPatras2018}. The nested cumulants studied here arise from two commutative products on the same vector space. The second cumulant measures the difference between the two products on a pair of inputs. Its value belongs to the same algebra and can therefore enter a further cumulant. Burchardt showed that such compositions occur when elements are multiplied within groups using one product and the resulting values are combined using the other~\mcite{Burchardt2020}. His expansion is indexed by mixing reduced forests. Within each tree, the leaves carry the arguments, and each internal vertex applies a cumulant to the values supplied by its children. We use this representation to recover the nested cumulant of a tree from the values of primitive generators associated with its admissible leaf restrictions.

\subsection{Main results and applications.}\mlabel{subsec:intro-results} 
Let $\HH:=\kk[\TT_\lambda]$ be the algebra of
$\lambda$-admissible forests (Definition~\ref{def:rho}).
A leaf partition is admissible if each block restriction
is $\lambda$-admissible; let $\mathcal N_\lambda(\tau)$
be the maximum block number over all admissible partitions
of $L(\tau)$.

\begin{enumerate}

\item \textbf{Hopf algebra structure.}
The admissible leaf-restriction coproduct is coassociative
if and only if, for every reduced forest $\mathcal F$,
\[
 \lambda(\mA\sqcup\mB)
 \leq\max\{\lambda(\mA),\lambda(\mB)\},
 \quad
 \forall\,\mA,\mB\in X_{\mathcal F}
 \text{ with }\mA\sqcup\mB\in X_{\mathcal F}.
\]
Under this condition, $\HH$ is a connected graded
commutative and cocommutative Hopf algebra whose coproduct
admits a root-grafting recursion
(Lemma~\ref{lem:coassociativity},
Theorem~\ref{thm:bounds}, and
Proposition~\ref{prop:root-recursion}).
The remaining statements assume this condition.

\item \textbf{Admissible block numbers.}
The invariant $\mathcal N_\lambda(\tau)$ determines the depth of the iterated reduced coproduct; in particular, $\tau$ is a primitive element exactly when $\mathcal N_\lambda(\tau)=1$. For reduced and mixing trees, we give a recursive formula and characterize primitive reduced trees (Remark~\ref{rem:exact-depth}, Theorem~\ref{thm:depth}, and Corollary~\ref{cor:primitive-trees}).

\item \textbf{Antipode and primitive elements.}
Admissible leaf partitions yield a cancellation-free formula for the
antipode of $\HH$ (Proposition~\ref{prop:antipode}).
The elements $p_\tau:=\log_{\id}^{*}(\tau)$, indexed by
$\tau\in\TT_\lambda$, form a $\kk$-basis of $P(\HH)$ and freely
generate $\HH$ as a commutative $\kk$-algebra.
Proposition~\ref{prop:comm-projection} and
Corollary~\ref{cor:inverse-projection} give the mutually inverse
expansions
\[
 p_\tau
 =\sum_{\mathcal L}(-1)^{|\mathcal L|-1}(|\mathcal L|-1)!
   \prod_{J\in\mathcal L}\tau|_J,
 \quad
 \tau
 =\sum_{\mathcal L}\prod_{J\in\mathcal L}p_{\tau|_J},
\]
where both sums run over the admissible unordered partitions
$\mathcal L$ of $L(\tau)$.

\end{enumerate}

We list two applications of the above main results. Firstly, we use the primitive elements $p_\tau$ to recover nested cumulants.
Let $\mathcal A$ carry two commutative products $\cdot$ and $\star$
with a common unit. Assign values in $\mathcal A$ to the leaf labels,
and write $a_\ell$ for the value at leaf $\ell$. The assignment $\tau\mapsto\kappa_\tau(a_\ell:\ell\in L(\tau))$
extends uniquely to a unital algebra homomorphism
$\Phi_\kappa:\HH\longrightarrow(\mathcal A,\star)$.
Applying $\Phi_\kappa$ to the tree expansion above gives
\[
 \kappa_\tau(a_\ell:\ell\in L(\tau))
 =\sum_{\mathcal L}
   \mathop{\star}_{J\in\mathcal L}\Phi_\kappa(p_{\tau|_J})
\]
over the same admissible partitions (Theorem~\ref{thm:nested-projection}).

Secondly, under approximate factorization
(Definition~\ref{def:filtered-factorization}), the value of each
primitive element $p_\tau$ satisfies
\[
 \deg\Phi_\kappa(p_\tau)
 \leq \sum_{\ell\in L(\tau)}\deg a_\ell
      -2\bigl(|L(\tau)|-\mathcal N_\lambda(\tau)\bigr)
\]
(Proposition~\ref{prop:projected-degree}). When all leaf inputs are
nonzero, only partitions with $\mathcal N_\lambda(\tau)$ blocks can
contribute in the degree on the right. Each block restriction in
such a partition is primitive, and equality holds precisely when
the contributions in that degree have nonzero sum
(Corollary~\ref{cor:primitive-leading-degree}).

\subsection{Outline of the paper.}
Section~\ref{sec:leaf-hopf} introduces locally constrained reduced
forests and the leaf-restriction coproduct, proves the coassociativity
criterion (Lemma~\ref{lem:coassociativity}), establishes the Hopf
algebra structure (Theorem~\ref{thm:bounds}), and derives the root
recursion (Proposition~\ref{prop:root-recursion}).
Section~\ref{sec:partitions} expresses iterated reduced coproducts
through admissible partitions (Proposition~\ref{prop:iterates}),
computes the maximum admissible block number for reduced and mixing
trees (Theorem~\ref{thm:depth}), and gives explicit formulas for the
antipode and primitive generators (Propositions~\ref{prop:antipode}
and~\ref{prop:comm-projection}), together with an inversion formula
(Corollary~\ref{cor:inverse-projection}).
Section~\ref{sec:cumulants} recovers nested cumulant values from
primitive elements (Theorem~\ref{thm:nested-projection}) and
establishes a filtered degree bound for their evaluations
(Proposition~\ref{prop:projected-degree}) with a criterion for
equality (Corollary~\ref{cor:primitive-leading-degree}).

\medskip\noindent\textbf{Conventions.}
Throughout, $\kk$ is a field of characteristic zero. Unless otherwise specified, vector spaces, algebras, coalgebras, tensor products and linear maps are over $\kk$. We write $\NN:=\{0,1,2,\ldots\}$ and $[m]:=\{1,\ldots,m\}$.  Fix a nonempty alphabet $\Omega$ with a finite decomposition
$\Omega=\bigsqcup_{j=1}^{d}\Omega_j$ into nonempty label
classes. We use ordinary font to denote sets, and blackboard bold font to denote multisets.
For finite multisets $\mA,\mB$ over $\Omega$, let $m_a(\mA)$
denote the multiplicity of $a$ in $\mA$. Denote $\mB\subseteq \mA$ if $m_a(\mB)\leq m_a(\mA)$ for every $a\in\Omega$, \
and
$|\mA|:=\sum_{a\in\Omega}m_a(\mA).$

\section{Leaf-restriction Hopf algebras}\mlabel{sec:leaf-hopf}
In this section, we construct a Hopf algebra on reduced forests~\mcite{Burchardt2020} and derive a root recursion for the coproduct.

\subsection{Reduced forests and local bounds}
In this subsection, we describe reduced and mixing forests through local bounds on the number of internal children. Let us first recall some basic concepts~\mcite{Burchardt2020}.

\begin{enumerate}
\item {\bf A rooted tree} is a finite connected acyclic graph with a distinguished vertex, its root.
{\bf A rooted forest} is a finite disjoint union of rooted trees. The empty forest is denoted by $\one$. 
The orientation of a rooted tree is from the root toward the leaves.

\item  In a rooted tree with $\Omega$-labeled leaves, the \textbf{children} of a vertex $v$ are its neighbors that lie farther from the root than $v$ does. A vertex with children is called an \textbf{internal vertex} (a node in~\mcite{Burchardt2020}). A vertex with no children is called an \textbf{external leaf}. Internal vertices are undecorated and are drawn as solid dots $\bullet$. Each external leaf carries a label from $\Omega$ as its decoration and is drawn as an open circle $\circ$ with the label beside it. An internal vertex whose children are all external leaves is called an \textbf{internal leaf}. A child of $v$ that is an internal vertex is called an \textbf{internal child} of $v$.

\item A rooted tree with exactly one internal vertex is called
a \textbf{corolla}.

\item For a rooted forest $\mathcal F$, write
\begin{itemize}
\setlength{\itemsep}{0pt}
\setlength{\parsep}{0pt}
 \item $V(\mathcal F)$: the set of internal vertices;
 \item $L(\mathcal F)$: the set of external-leaf vertices;
 \item $I(v)$: the set of internal children of $v$ with $v\in V(\mathcal F)$;
 \item $\mM(v)$ : the multiset of labels on the external-leaf
children of $v$ with $v\in V(\mathcal F)$.
\end{itemize}
Thus each $v\in V(\mathcal F)$ has $|I(v)|+|\mM(v)|$ children. When $\mathcal F$ has no isolated vertices, each external leaf has a unique parent, so the multiset of all external-leaf labels is $\bigsqcup_{v\in V(\mathcal F)}\mM(v)$ and $|L(\mathcal F)|=\sum_{v\in V(\mathcal F)}|\mM(v)|$.
\end{enumerate}

Throughout, we consider rooted forests $\mathcal F$
without isolated vertices.
For a reduced forest $\mathcal F$, define
\[
 X_{\mathcal F}:=
 \{\mD\mid \mD\subseteq \mM(v)
 \text{ for some }v\in V(\mathcal F)\}
 \sqcup\{\varnothing\}.
\]

\begin{exam}
Let $\Omega=\{a,b\}=\Omega_1\sqcup\Omega_2$, where
$\Omega_1=\{a\}$ and $\Omega_2=\{b\}$. 
Consider the following two rooted trees:
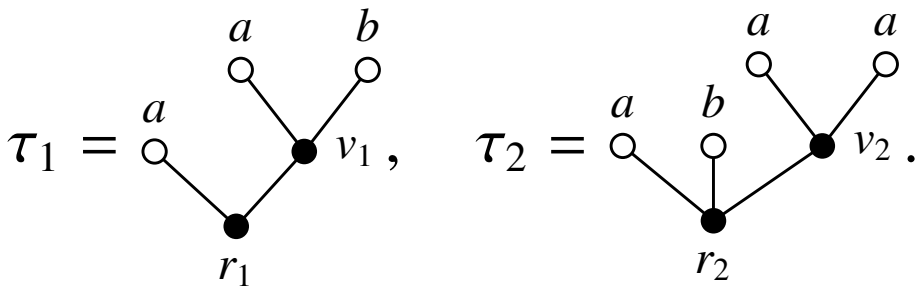
\[
 \tau_1=\admpic{
   \draw (-.9,1.1)--(0,0)--(.75,1.1)
         (.05,2.3)--(.75,1.1)--(1.45,2.3);
   \node[av,label=below:{$r_1$}] at (0,0) {};
   \node[av,label=right:{$v_1$}] at (.75,1.1) {};
   \node[al,label=above:{$a$}] at (-.9,1.1) {};
   \node[al,label=above:{$a$}] at (.05,2.3) {};
   \node[al,label=above:{$b$}] at (1.45,2.3) {};
 },\quad
 \tau_2=\admpic{
   \draw (-1,1.1)--(0,0)--(1.2,1.1)
         (0,0)--(0,1.1)
         (.5,2.3)--(1.2,1.1)--(1.9,2.3);
   \node[av,label=below:{$r_2$}] at (0,0) {};
   \node[av,label=right:{$v_2$}] at (1.2,1.1) {};
   \node[al,label=above:{$a$}] at (-1,1.1) {};
   \node[al,label=above:{$b$}] at (0,1.1) {};
   \node[al,label=above:{$a$}] at (.5,2.3) {};
   \node[al,label=above:{$a$}] at (1.9,2.3) {};
 }.
\]
Reading off the children of the internal vertices, we obtain
\begin{align*}
 I(r_1)&=\{v_1\},\quad I(v_1)=\varnothing,\quad
 \mM(r_1)=\{a\},\quad \mM(v_1)=\{a,b\},\\
 I(r_2)&=\{v_2\},\quad I(v_2)=\varnothing,\quad
 \mM(r_2)=\{a,b\},\quad \mM(v_2)=\{a,a\}.
\end{align*}
Then 
\[
\begin{aligned}
X_{\tau_1}
 =\{\varnothing,\{a\},\{b\},\{a,b\}\}, \quad 
X_{\tau_2}
 =\{\varnothing,\{a\},\{b\},\{a,a\},\{a,b\}\}.
\end{aligned}
\]
\end{exam}

\begin{defn}\mlabel{def:reduced}~\mcite{Burchardt2020}
A rooted forest $\mathcal F$ with $\Omega$-labeled external leaves
is called a \textbf{reduced forest} if it has no isolated vertices
and $|I(v)|+|\mM(v)|\geq2$ for every $v\in V(\mathcal F)$.
In particular, the empty forest $\one$ is reduced.
\end{defn}

\begin{exam}\mlabel{ex:basic-trees}
Let $\Omega=\{a\}$. Throughout the paper, we omit the leaf labels
in drawings when the alphabet has only one element.
Of the six trees below, the fourth and fifth are reduced, and
the fourth is a corolla.
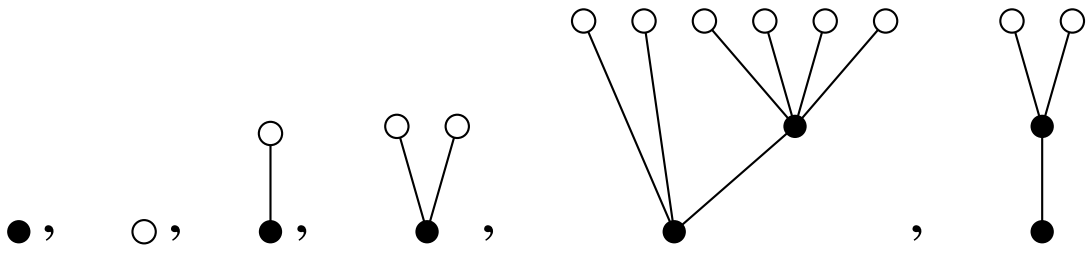
\[
\begin{tikzpicture}[baseline={(0,0)}]
 \node[rfvertex] at (0,0) {};
\end{tikzpicture}
\,,\quad
\begin{tikzpicture}[baseline={(0,0)}]
 \node[rfleaf] at (0,0) {};
\end{tikzpicture}
\,,\quad
\begin{tikzpicture}[baseline={(0,0)}]
 \draw (0,0)--(0,.65);
 \node[rfvertex] at (0,0) {};
 \node[rfleaf] at (0,.65) {};
\end{tikzpicture}
\,,\quad
\begin{tikzpicture}[scale=.85,baseline={(v0)}]
 \csname rfdrawcor2\endcsname
\end{tikzpicture}
\,,\quad
\begin{tikzpicture}[scale=.85,baseline={(v0)}]
 \csname rfdrawsource6\endcsname
\end{tikzpicture}
\,,\quad
\begin{tikzpicture}[scale=.85,baseline={(v0)}]
 \csname rfdrawunary\endcsname
\end{tikzpicture}
\]
\end{exam}

To define mixing, we count the label classes represented in $\mM(v)$ at each internal leaf $v$.

\begin{defn}\mlabel{def:mixing}~\mcite{Burchardt2020}
Let $n:X_{\mathcal F}\longrightarrow\NN$ count
the number of distinct classes $\Omega_j$ represented
in a multiset.
A reduced forest $\mathcal F$ is called a \textbf{mixing reduced forest}
if $n(\mM(v))\geq2$ for every internal leaf $v$ of $\mathcal F$.
\end{defn}

\begin{remark}\mlabel{re:twodefn}
\begin{enumerate}
\item The condition $|I(v)|+|\mM(v)|\geq2$ in Definition~\ref{def:reduced} can be rewritten as
\begin{equation}\mlabel{eq:lower-red}
|I(v)|\geq\lambda_{\rm red}(\mM(v)), \text{ where }\, \lambda_{\rm red}:X_{\mathcal F} \longrightarrow\NN,\quad
\mD\longmapsto\max\{0,2-|\mD|\}.
\end{equation}
Here $\lambda_{\rm red}(\mM(v))$ is the minimum number of internal children required at $v$ for reducedness.

\item The condition $n(\mM(v))\geq2$ in Definition~\ref{def:mixing} can also be reformulated as
\begin{equation}\mlabel{eq:mixing-bound}
|I(v)|\geq\lambda_{\rm mix}(\mM(v)), \,\text{ where }\,   \lambda_{\rm mix}:X_{\mathcal F}\longrightarrow\NN, \quad
\mD\longmapsto\max\{0,2-n(\mD)\}.
\end{equation}
Here $\lambda_{\rm mix}(\mM(v))$ is the lower bound on the number of internal children required by reducedness and the mixing condition at $v$.   
\end{enumerate}
\end{remark}

\begin{exam}\mlabel{ex:mixing}
Let $\Omega=\{a^1,b^2\}$ and take the decomposition
$\Omega=\Omega_1\sqcup\Omega_2$ with
$\Omega_1=\{a^1\}$ and $\Omega_2=\{b^2\}$.
By the criteria in Remark~\ref{re:twodefn}, 
 we expose some examples of  Definitions~\ref{def:reduced} and~~\ref{def:mixing} as follows. 
\par\nopagebreak[4]\makeatletter\@nobreaktrue\makeatother
\begin{table}[H]
\centering
\setlength{\tabcolsep}{5pt}
\renewcommand{\arraystretch}{1.1}
\begin{tabular}{@{}lccc@{}}
\toprule
Tree
 & \admcorolla{a^{1}}{a^{1}}
 & \admchain{a^{1}}{a^{1}}{b^{2}}
 & \admbranch{a^{1}}{b^{2}}{a^{1}}{a^{1}}\\
\midrule
Reduced? & Yes & Yes & Yes\\
$|I(r)|\geq\lambda_{\rm red}(\mM(r))$
 & $0\geq0$ & $1\geq1$ & $1\geq0$\\
$|I(v)|\geq\lambda_{\rm red}(\mM(v))$
 & --- & $0\geq0$ & $0\geq0$\\
\midrule
Mixing? & No & Yes & No\\
$|I(r)|\geq\lambda_{\rm mix}(\mM(r))$
 & $0<1$ & $1\geq1$ & $1\geq0$\\
$|I(v)|\geq\lambda_{\rm mix}(\mM(v))$
 & --- & $0\geq0$ & $0<1$\\
\bottomrule
\end{tabular}
\end{table}
\end{exam}

We now generalize the two local bounds in
\eqref{eq:lower-red} and \eqref{eq:mixing-bound}.
Let
\begin{equation}\mlabel{eq:multiset-space}
 \mathbb M(\Omega):=
 \{\mA\mid \mA\text{ is a finite multiset over }\Omega\}.
\end{equation}
Consider a map $\lambda$ defined by
\begin{equation}\label{eq:lambda}
\lambda:\mathbb M(\Omega)\longrightarrow\mathbb N, \quad \mA\longmapsto \lambda(\mA)
\end{equation}
satisfying $\lambda(\mA)\geq\lambda_{\rm red}(\mA)$ for any $\mA\in\mathbb M(\Omega)$.
We use $\lambda$ to define admissible reduced forests.

\begin{defn}\mlabel{def:rho}
Let $\lambda$ be given in~(\ref{eq:lambda}) and $\mathcal F$ a reduced forest. The forest
$\mathcal F$ is called \textbf{$\lambda$-admissible}
if
\begin{equation}\mlabel{eq:admissible}
 |I(v)|\geq\lambda(\mM(v)),
 \quad\forall\,v\in V(\mathcal F).
\end{equation}
Notice that the empty reduced forest $\one$ is
$\lambda$-admissible.
\end{defn}

The following example illustrates the above concept.

\begin{exam}\mlabel{ex:rho-admissible}
Let $\Omega=\{a\}$ and $\lambda(\mD):=\max\{0,3-|\mD|\}$.
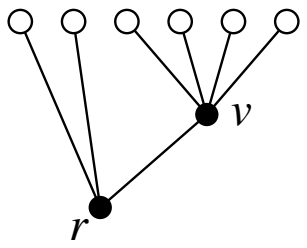
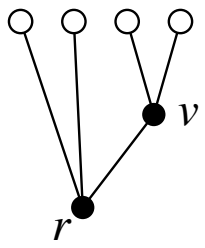
\begin{center}
\begin{tabular}{@{}lcc@{}}
\toprule
Tree
& \rfboundsource
& \begin{tikzpicture}[
 scale=.75,line width=.45pt,
 baseline={([yshift=-.4ex]current bounding box.center)}]
 \csname rfdrawt\endcsname
 \node[rflabel,below left=3pt] at (v0) {$r$};
 \node[rflabel,right=4.5pt] at (v3) {$v$};
\end{tikzpicture}\\
\midrule
$|I(r)|\geq\lambda(\mM(r))$ & $1\geq1$ & $1\geq1$\\
$|I(v)|\geq\lambda(\mM(v))$ & $0\geq0$ & $0<1$\\
$\lambda$-admissible? & Yes & No\\
\bottomrule
\end{tabular}
\end{center}
\end{exam}

Denote by $\TT_\lambda$ and $\FF_\lambda$ the set of $\lambda$-admissible reduced trees and $\lambda$-admissible reduced forests, respectively. Let
\[
(\HH, \cdot, \one):= \kk[ \TT_\lambda ]  =\kk\FF_\lambda =\bigoplus_{n\geq0}\HH_n,
\,\text{ where }\,
 \HH_n:=\kk\{\mathcal F\in\FF_\lambda \mid |L(\mathcal F)|=n\}.
\]
Let $\mA\in\mathbb M(\Omega)$ in \eqref{eq:multiset-space}, and define the
\textbf{root grafting operator} as the
$\kk$-linear map:
$\kk$-linear map:
\begin{equation}\mlabel{eq:root-grafting}
 B_{\mA}^+:\HH\longrightarrow\HH,\quad
 \tau_1\cdots\tau_k\longmapsto
 \begin{cases}
 \one,&\mA=\varnothing\text{ and }k=0,\\
  B_{\mA}^+(\tau_1\cdots\tau_k),&k\geq\lambda(\mA),\\
 0,&\text{otherwise},
 \end{cases}
\end{equation}
where we form $B_{\mA}^+(\tau_1\cdots\tau_k)$ by joining
a new root $r$ to the roots of $\tau_1,\ldots,\tau_k$
and attaching $|\mA|$ new external leaves directly to $r$,
one for each occurrence of a label in $\mA$ and carrying
that label. Thus, $\mA$ is prescribed in the construction,
and the resulting tree $\tau:=B_\mA^+(\tau_1\cdots\tau_k)$
satisfies $\mM(r)=\mA$. In particular, $\mA\in X_\tau$. 
By Definition~\ref{def:rho}, the admissibility condition
at the new root is
\[
 k=|I(r)|\geq\lambda(\mM(r))=\lambda(\mA).
\]

\begin{exam}
Let $\Omega=\{a,b,c\}=\Omega_1\sqcup\Omega_2\sqcup\Omega_3$,
where $\Omega_1=\{a\}$, $\Omega_2=\{b\}$ and
$\Omega_3=\{c\}$, and let $\lambda=\lambda_{\rm red}$.
By \eqref{eq:root-grafting}, we have
\[
 B_{\varnothing}^+(\one)=\one,\quad
 B_{\{a,a\}}^+(\one)=\admcorolla{a}{a},\quad
 B_{\{a\}}^+(\one)=0.
\]

\newcommand{\examplebranch}[1]{%
  \pgfmathtruncatemacro{\tipcount}{#1+1}
  \draw (0,0)--(-.8,1.15) (0,0)--(.35,1.15);
  \node[av,label={[font=\scriptsize]right:{$r_{#1}$}}]
       at (0,0) {};
  \node[al,label={[font=\scriptsize]above:{$a$}}]
       at (-.8,1.15) {};
  \foreach \j in {1,...,\tipcount}{
    \coordinate (tip) at
      ({.35+.68*(\j-(\tipcount+1)/2)},2.4);
    \draw (.35,1.15)--(tip);
    \node[al,label={[font=\scriptsize]above:{$a$}}]
         at (tip) {};
  }
  \node[av,label={[font=\scriptsize]right:{$v_{#1}$}}]
       at (.35,1.15) {};
}

\newcommand{\examplebranchmix}{%
  \draw (0,0)--(-.8,1.15) (0,0)--(.35,1.15);
  \node[av,label={[font=\scriptsize]right:{$r_3$}}]
       at (0,0) {};
  \node[al,label={[font=\scriptsize]above:{$a$}}]
       at (-.8,1.15) {};
  \node[av,label={[font=\scriptsize]right:{$v_3$}}]
       at (.35,1.15) {};
  \draw (.35,1.15)--(-.45,2.4)
        (.35,1.15)--(.35,2.4)
        (.35,1.15)--(1.15,2.4);
  \node[al,label={[font=\scriptsize]above:{$a$}}]
       at (-.45,2.4) {};
  \node[al,label={[font=\scriptsize]above:{$b$}}]
       at (.35,2.4) {};
  \node[al,label={[font=\scriptsize]above:{$c$}}]
       at (1.15,2.4) {};
}

\newcommand{\examplegraft}[1]{%
  \admpic{%
    \begin{scope}[x=.70cm,y=.56cm]
      \coordinate (graftroot) at (0,0);
      \foreach \x/\idx in {#1}{
        \pgfmathsetmacro{\branchx}{\x/3}
        \coordinate (childroot) at (\branchx,1.85);
        \draw[line width=.8pt] (graftroot)--(childroot);
        \begin{scope}[shift={(childroot)}]
          \ifnum\idx=3\relax
            \examplebranchmix
          \else
            \examplebranch{\idx}
          \fi
        \end{scope}
      }
      \foreach \leafx/\lab in {-4.5/a,-1.5/b,1.5/c}{
        \coordinate (newleaf) at (\leafx,1.85);
        \draw[line width=.8pt] (graftroot)--(newleaf);
        \node[al,label={[font=\scriptsize]above:{$\lab$}}]
             at (newleaf) {};
      }
      \node[av,label={[font=\scriptsize]below:{$r$}}]
           at (graftroot) {};
    \end{scope}
  }%
}

To better illustrate the second case of \eqref{eq:root-grafting},
let
\[
 \mathcal F:=\tau_1\tau_2\tau_3
 =\admpic{\examplebranch{1}}\quad
  \admpic{\examplebranch{2}}\quad
  \admpic{\examplebranchmix}
\]
be a forest, and choose
\[
 \mA:=\{a,b,c\}=\mM(v_3)\in\mathbb M(\Omega).
\]
Then
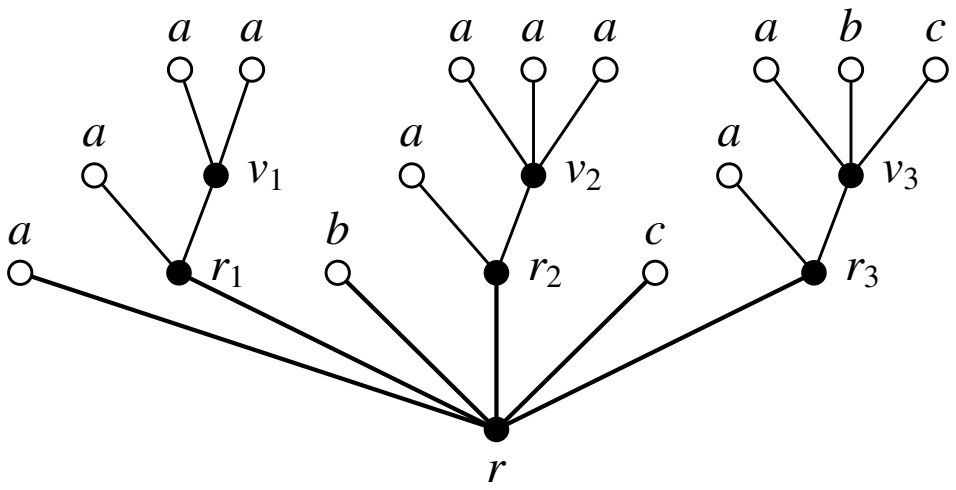
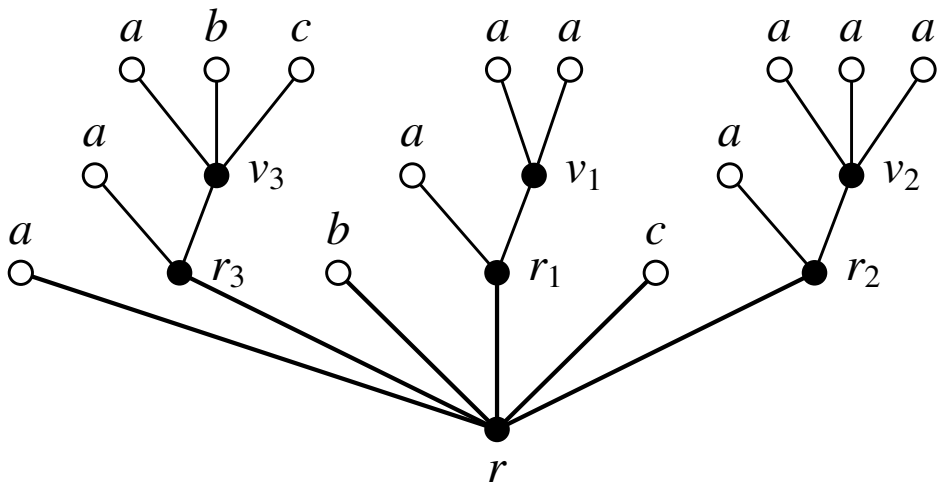
\[
 B_{\mA}^+(\mathcal F)
 =\examplegraft{-9/1,0/2,9/3}
 =\examplegraft{-9/3,0/1,9/2}.
\]
In both drawings, the new root $r$ satisfies
$I(r)=\{r_1,r_2,r_3\}$ and $\mM(r)=\mA$.
Hence,
$|I(r)|=3\geq\lambda_{\rm red}(\mA)=0.$

\end{exam}

\begin{remark}
\begin{enumerate}
\item By direct calculation and the coincidence of \eqref{eq:root-recursion} and \eqref{eq:coproduct} below,
it can be concluded that the first and third cases in \eqref{eq:root-grafting}.

\item The grafting operator $B^+_{\mA}$ in~(\ref{eq:root-grafting}) is quite different with the grafting operator $B_a^{+ }$ in the Connes--Kreimer Hopf algebra. For the later, the $B_a^{+ }$ attaches the component roots to a new
root labeled by $a$~\mcite[Section~2.2]{BrunedCurryEbrahimiFard2020}.
For example, 
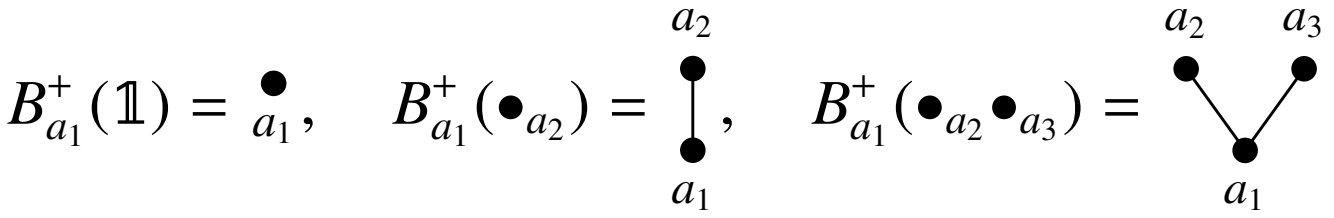
\[
 B_{a_1}^{+ }(\one)
 =\admpic{\node[av,label=below:{$a_1$}] at (0,0) {};},\quad
 B_{a_1}^{+ }(\bullet_{a_2})
 =\admpic{
   \draw (0,0) node[av,label=below:{$a_1$}] {}
      -- (0,1.2) node[av,label=above:{$a_2$}] {};
 },\quad
 B_{a_1}^{+ }(\bullet_{a_2}\bullet_{a_3})
 =\admpic{
   \draw (-.65,1.2) node[av,label=above:{$a_2$}] {}
      -- (0,0) node[av,label=below:{$a_1$}] {}
      -- (.65,1.2) node[av,label=above:{$a_3$}] {};
 }
\]
where $a_1,a_2,a_3\in\Omega$. For a direct comparison with the preceding example, let $\widehat{\tau}_i$ be the Connes--Kreimer tree obtained by decorating every vertex of $\tau_i$ by $a$, for $i\in[3]$. We use the same names $r_1,r_2,r_3$ for their roots. Then
\[
 B_{a_1}^{+}\bigl(\widehat{\tau}_1\widehat{\tau}_2\widehat{\tau}_3\bigr)
 =
 \admpic{
   \foreach \x/\i/\n in {-3/1/2,0/2/3,3/3/4}{
     \draw[line width=.95pt] (0,0)--(\x,1.65);
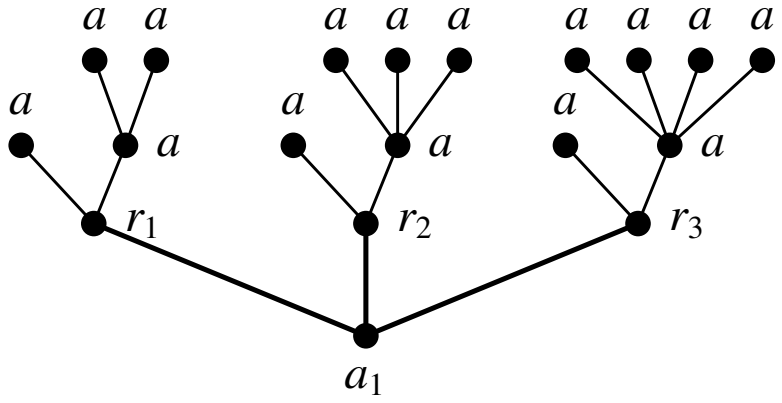
     \begin{scope}[shift={(\x,1.65)}]
       \draw (0,0)--(-.8,1.15) (0,0)--(.35,1.15);
       \node[av,label={[font=\scriptsize]right:{$r_{\i}$}}] at (0,0) {};
       \node[av,label={[font=\scriptsize]above:{$a$}}] at (-.8,1.15) {};
       \foreach \j in {1,...,\n}{
         \coordinate (tip) at ({.35+.68*(\j-(\n+1)/2)},2.4);
         \draw (.35,1.15)--(tip);
         \node[av,label={[font=\scriptsize]above:{$a$}}] at (tip) {};
       }
       \node[av,label={[font=\scriptsize]right:{$a$}}] at (.35,1.15) {};
     \end{scope}
   }
   \node[av,label=below:{$a_1$}] at (0,0) {};
 }.
\]
The three bold edges join the new root, decorated by $a_1$, to the component roots $r_1,r_2,r_3$. In the preceding example, $B_{\mA}^+$ makes these same three attachments and adds five external leaves at the new root, one for each occurrence of a label in $\mA$.
\end{enumerate}
\end{remark}
 
\subsection{Leaf restrictions and the coproduct}
In this subsection, we define leaf restrictions and use them to construct the coproduct.

\begin{defn}\mlabel{def:restriction}
Let $\mathcal F$ be a rooted forest and $L_1\subseteq L(\mathcal F)$. Define the \textbf{leaf-restriction} of $\mathcal F$ to $L_1$ by
\[
 \mathcal F|_{L_1}:=
 \bigcup_{\ell\in L_1}
 \bigl(\text{path from the component root to }\ell\bigr),
 \quad \mathcal F|_{\varnothing}:=\one.
\]
\end{defn}
Notice that
\begin{equation}\mlabel{eq:restriction-transitive}
 L(\mathcal F|_{L_1})=L_1,\quad
 (\mathcal F|_{L_1})|_{L_2}=\mathcal F|_{L_2},
 \quad\forall\,L_2\subseteq L_1\subseteq L(\mathcal F).
\end{equation}

The following example shows that restrictions to disjoint leaf sets
may share internal children.

\begin{exam}\mlabel{ex:union-child}
Let $\tau$ be the leftmost tree below, and let
\[
 L_1:=\{\ell_1,\ell_2,\ell_5\},\quad
 L_2:=\{\ell_3,\ell_4,\ell_6\}.
\]
Then  
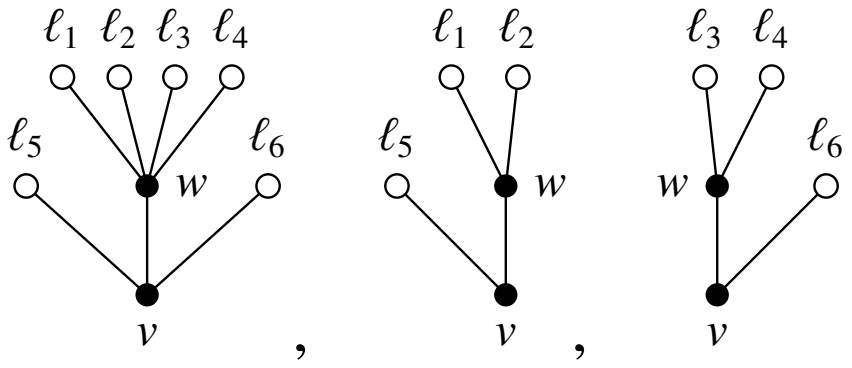
\begin{figure}[H]
\centering
\begin{tabular}{@{}c@{\quad}c@{\quad}c@{}}
\raisebox{\depth}{$\rftree[.8]{unionwhole}$}, &
\raisebox{\depth}{$\rftree[.8]{unionleft}$}, &
\raisebox{\depth}{$\rftree[.8]{unionright}$}\\[5pt]
$\tau=\tau|_{L_1\cup L_2}$ &
$\tau|_{L_1}$ &
$\tau|_{L_2}$
\end{tabular}
\end{figure}
\end{exam}

We now define the coproduct by admissible leaf restrictions.

\begin{defn}\mlabel{def:coproduct}
Let $\lambda$ be given in~(\ref{eq:lambda}).
We define the coproduct to be a linear map:
\begin{equation}\mlabel{eq:coproduct}
 \Delta_\lambda:\HH\longrightarrow\HH\otimes\HH,\quad
 \mathcal F\longmapsto
 \sum_{\substack{L(\mathcal F)=L_1\sqcup L_2\\
     \mathcal F|_{L_1},\,\mathcal F|_{L_2}\in\FF_\lambda}}
 \mathcal F|_{L_1}\otimes\mathcal F|_{L_2}.
\end{equation}
\end{defn}
Leaves with the same label remain distinct. Each admissible
ordered split is counted once, and equal tensor terms are added.

\begin{exam}\mlabel{ex:direct-leaf-coproduct}
Let $\Omega=\{a\}$ and $\lambda=\lambda_{\rm red}$.
 We obtain
\par\nopagebreak[4]\makeatletter\@nobreaktrue\makeatother
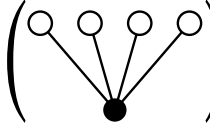




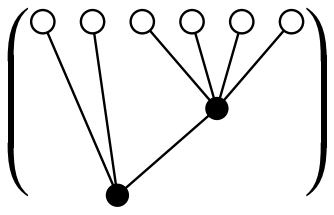
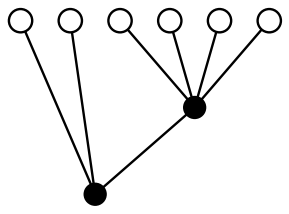
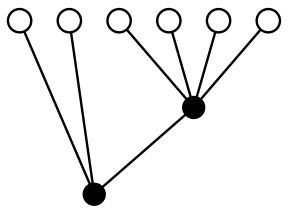
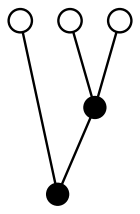
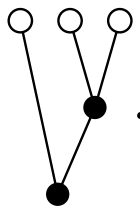
\begin{align*}
 \Delta_\lambda\left(\rftree[.7]{cor4}\right)
 &\overset{\eqref{eq:coproduct}}{=}
 \rftree[.7]{cor4}\otimes\one
 +\one\otimes\rftree[.7]{cor4}
 +6\,\rftree[.7]{cor2}\otimes\rftree[.7]{cor2},\\*[5pt]
 \Delta_\lambda\left(\rftree[.7]{source6}\right)
 &\overset{\eqref{eq:coproduct}}{=}
 \rftree[.7]{source6}\otimes\one
 +\one\otimes\rftree[.7]{source6}
 +12\,\rftree[.7]{u}\otimes\rftree[.7]{u}.
\end{align*}
\end{exam}

The \textbf{counit} is the $\kk$-linear map  
\begin{equation}\mlabel{eq:counit}
 \varepsilon:\HH\longrightarrow\kk,\quad
 \mathcal F\longmapsto
 \begin{cases}
  1,&\mathcal F=\one,\\
  0,&\mathcal F\neq\one.
 \end{cases}
\end{equation}
By \eqref{eq:restriction-transitive} and \eqref{eq:counit}, $\varepsilon(\mathcal F|_{L_i})=0$ whenever $L_i\neq\varnothing$. 
The terms in \eqref{eq:coproduct} with $L_1=\varnothing$ or $L_2=\varnothing$ give
\begin{equation}\mlabel{eq:counit-identities}
 (\varepsilon\otimes\id)\circ\Delta_\lambda
 =\id
 =(\id\otimes\varepsilon)\circ\Delta_\lambda.
\end{equation}

\begin{lemma}\mlabel{lem:coproduct-algebra}
The coproduct $\Delta_\lambda$ and the counit $\varepsilon$
are unital algebra homomorphisms, and
$\Delta_\lambda$ is cocommutative.
\end{lemma}

\begin{proof}
Let $\tau_1,\ldots,\tau_m\in\TT_\lambda$, with $m\geq1$,
and choose representatives with
$(V(\tau_i)\cup L(\tau_i))\cap(V(\tau_j)\cup L(\tau_j))=\varnothing$
for all $1\leq i<j\leq m$.
Definition~\ref{def:restriction} gives
\[
 (\tau_1\cdots\tau_m)|_{\bigsqcup_{i=1}^mL_i}
 =\prod_{i=1}^m\tau_i|_{L_i},
 \quad\forall\,L_i\subseteq L(\tau_i),\ 1\leq i\leq m.
\]
Splitting the leaf sets componentwise gives
\begin{align*}
 \Delta_\lambda(\tau_1\cdots\tau_m)
 &\overset{\eqref{eq:coproduct}}{=}
 \sum_{\substack{L(\tau_i)=L_i\sqcup K_i\\
                  \tau_i|_{L_i},\,\tau_i|_{K_i}\in\FF_\lambda,\
                  \forall\,1\leq i\leq m}}
 \Bigl(\prod_{i=1}^m\tau_i|_{L_i}\Bigr)
 \otimes\Bigl(\prod_{i=1}^m\tau_i|_{K_i}\Bigr)\\
 &=\prod_{i=1}^m
 \Biggl(
 \sum_{\substack{L(\tau_i)=L_i\sqcup K_i\\
                  \tau_i|_{L_i},\,\tau_i|_{K_i}\in\FF_\lambda}}
 \tau_i|_{L_i}\otimes\tau_i|_{K_i}\Biggr)\\
 &\overset{\eqref{eq:coproduct}}{=}
 \prod_{i=1}^m\Delta_\lambda(\tau_i).
\end{align*}
Definition~\ref{def:coproduct} and \eqref{eq:counit} give
\[
 \Delta_\lambda(\one)=\one\otimes\one,\quad
 \varepsilon(\one)=1,\quad
 \varepsilon(\tau_1\cdots\tau_m)
 =0=\prod_{i=1}^m\varepsilon(\tau_i).
\]
Interchanging $L_1$ and $L_2$ in \eqref{eq:coproduct}
proves cocommutativity:
\[
 \Delta_\lambda(\mathcal F)
 =\sum_{\substack{L(\mathcal F)=L_1\sqcup L_2\\
                  \mathcal F|_{L_1},\,\mathcal F|_{L_2}\in\FF_\lambda}}
 \mathcal F|_{L_2}\otimes\mathcal F|_{L_1},
 \quad\forall\,\mathcal F\in\FF_\lambda.
 \qedhere
\]
\end{proof}

\subsection{Coassociativity and the leaf-restriction Hopf algebra}
In this subsection, we characterize coassociativity of $\Delta_\lambda$ and establish the corresponding Hopf algebra structures.

As Example~\ref{ex:union-child} shows, $\tau|_{L_1}$ and $\tau|_{L_2}$ may share internal children even when $L_1\cap L_2=\varnothing$. To ensure
\[
 \mathcal F|_{L_1},\,\mathcal F|_{L_2}\in\FF_\lambda
 \quad\Longrightarrow\quad
 \mathcal F|_{L_1\cup L_2}\in\FF_\lambda
\]
for $\mathcal F\in\FF_\lambda$ and $L_1,L_2\subseteq L(\mathcal F)$ with $L_1\cap L_2=\varnothing$, we impose
\begin{equation}\mlabel{eq:bound-condition}
 \lambda(\mA\sqcup \mB)
 \leq\max\{\lambda(\mA),\lambda(\mB)\},
 \quad
 \forall\,\mA,\mB\in X_{\mathcal F}
 \text{ with }\mA\sqcup \mB\in X_{\mathcal F}.
\end{equation}
The bounds in \eqref{eq:lower-red}, \eqref{eq:mixing-bound} and Example~\ref{ex:rho-admissible} satisfy \eqref{eq:bound-condition}.
We next consider unions of admissible leaf restrictions.

\par\nopagebreak[4]\makeatletter\@nobreaktrue\makeatother
\begin{lemma}\mlabel{lem:union}
Assume \eqref{eq:bound-condition}, and let $\mathcal F\in\FF_\lambda$. If $L_1,L_2\subseteq L(\mathcal F)$ satisfy $L_1\cap L_2=\varnothing$ and $\mathcal F|_{L_i}\in\FF_\lambda$ for each $i\in\{1,2\}$, then $\mathcal F|_{L_1\cup L_2}\in\FF_\lambda$.
\end{lemma}

\begin{proof}
Set $$\mathcal F_i:=\mathcal F|_{L_i}\,\text{ for }\, i=1, 2,   \quad \mathcal G:=\mathcal F|_{L_1\cup L_2}.$$ 
By Definition~\ref{def:rho}, it suffices to verify \eqref{eq:admissible} for each $$v\in V(\mathcal G)=V(\mathcal F_1)\cup V(\mathcal F_2).$$
If $v\in V(\mathcal F_i)\setminus V(\mathcal F_{3-i})$ for some $i\in\{1,2\}$, then
\[
 I_{\mathcal G}(v)=I_{\mathcal F_i}(v),\quad
 \mM_{\mathcal G}(v)=\mM_{\mathcal F_i}(v),
\]
so the bound follows from the admissibility of $\mathcal F_i$.
If $v\in V(\mathcal F_1)\cap V(\mathcal F_2)$, set $$\mA:=\mM_{\mathcal F_1}(v), \quad \, \mB:=\mM_{\mathcal F_2}(v).$$ Definition~\ref{def:restriction} and $L_1\cap L_2=\varnothing$ give
\[
 I_{\mathcal G}(v)=I_{\mathcal F_1}(v)\cup I_{\mathcal F_2}(v),\quad
 \mM_{\mathcal G}(v)=\mA \sqcup \mB.
\]
Consequently,
\begin{align*}
 |I_{\mathcal G}(v)|
 \geq\max\{|I_{\mathcal F_1}(v)|,|I_{\mathcal F_2}(v)|\} 
 \overset{\eqref{eq:admissible}}{\geq}
 \max\{\lambda(\mA),\lambda(\mB)\} 
 \overset{\eqref{eq:bound-condition}}{\geq}
 \lambda(\mA\sqcup \mB)
 =\lambda(\mM_{\mathcal G}(v)),
\end{align*}
as required. 
\end{proof}

We now give a criterion for the coassociativity of $\Delta_\lambda$.

\begin{lemma}\mlabel{lem:coassociativity}
The coproduct $\Delta_\lambda$ in \eqref{eq:coproduct}
is coassociative if and only if \eqref{eq:bound-condition} holds. 
\end{lemma}

\begin{proof}
If $\HH = \kk \one$, then the coassociativity and \eqref{eq:bound-condition} are valid automatically.
So we can suppose  $\HH \neq \kk \one$.

$(\Leftarrow)$ Assume \eqref{eq:bound-condition}, and let
$\mathcal F\in\FF_\lambda$.
By \eqref{eq:restriction-transitive}, both iterates are sums over
$L(\mathcal F)=L_1\sqcup L_2\sqcup L_3$, allowing empty leaf sets.
The intermediate restrictions are
$\mathcal F|_{L_1\cup L_2}$ and
$\mathcal F|_{L_2\cup L_3}$, respectively.
Lemma~\ref{lem:union} makes both admissible whenever
$\mathcal F|_{L_j}\in\FF_\lambda$ for every $j\in\{1,2,3\}$.
Hence
\begin{align*}
 (\Delta_\lambda\otimes\id)\Delta_\lambda(\mathcal F)
 \overset{\eqref{eq:coproduct}}{=}
 \sum_{\substack{L(\mathcal F)=L_1\sqcup L_2\sqcup L_3, \\
                  \mathcal F|_{L_j}\in\FF_\lambda,\
                  \forall\,1\leq j\leq3}}
 \mathcal F|_{L_1}\otimes\mathcal F|_{L_2}\otimes\mathcal F|_{L_3} 
 \overset{\eqref{eq:coproduct}}{=}
 (\id\otimes\Delta_\lambda)\Delta_\lambda(\mathcal F).
\end{align*}
Each tuple $(L_1,L_2,L_3)$ in the sum is counted once in each
iterate, even when distinct tuples give the same tensor.

$(\Rightarrow)$ Assume that $\Delta_\lambda$ is coassociative.
If \eqref{eq:bound-condition} fails, there exist
$\mA,\mB\in X_{\mathcal F}$ such that
\begin{equation}\mlabel{eq:failure}
 m:=\max\{\lambda(\mA),\lambda(\mB)\}
 <\lambda(\mA\sqcup \mB).
\end{equation}
The strict inequality in \eqref{eq:failure} forces both multisets
to be nonempty. We construct a $\lambda$-admissible tree for which
the two iterated coproducts give different coefficients for the
same tensor.

Choose an internal leaf $v$ of a $\lambda$-admissible tree and set
$\mA_0:=\mM(v)$. Then
\[
 0=|I(v)|
 \overset{\eqref{eq:admissible}}{\geq}
 \lambda(\mA_0)\geq0,
 \quad |\mA_0|\geq2.
\]
Let $r:=\lambda(\varnothing)\geq2$, and define
\[
 \hat{\tau}:=B_{\mA_0}^+(\one),\quad
 \tau_0:=B_\varnothing^+(\hat{\tau}^r),\quad
 \tau_1:=B_\varnothing^+(\hat{\tau}^{2r}).
\]
Choose an integer
$s\geq\max\{r,\lambda(\mA\sqcup \mB)-m\}$,
and set
\begin{alignat*}{2}
 \tau:=B_{\mA\sqcup \mB}^+
       (\tau_1^m\hat{\tau}^s),
 \quad\,
 \tau_\mC:=B_\varnothing^+(\hat{\tau}^s),
 \quad\,
 \tau_{\mA}:=B_{\mA}^+(\tau_0^m),
 \quad\,
 \tau_{\mB}&:=B_{\mB}^+(\tau_0^m).
\end{alignat*}
By \eqref{eq:root-grafting}, the required root bounds follow from
\begin{gather*}
 \lambda(\mA_0)=0,\quad\,
 \lambda(\varnothing)=r\leq\min\{2r,s\},\quad\,
 \max\{\lambda(\mA),\lambda(\mB)\}=m,\quad\,
 \lambda(\mA\sqcup \mB)\leq m+s.
\end{gather*}
All other internal vertices belong to the previously constructed
subtrees. When $m=0$, the assumption
$\lambda\geq\lambda_{\rm red}$ gives
\[
 \lambda(\mA)=\lambda(\mB)=0
 \quad\Longrightarrow\quad
 |\mA|,|\mB|\geq2.
\]
Hence
\[
 \hat{\tau},\tau_0,\tau_1,\tau,\tau_{\mC},
 \tau_{\mA},\tau_{\mB}\in\TT_\lambda.
\]

We compare the coefficients of
$\tau_{\mA}\otimes\tau_{\mB}\otimes\tau_\mC$
in the two iterated coproducts of $\tau$ in the following two steps.

\noindent\textbf{Step 1. A nonzero coefficient.}
Define $L_1,L_2,L_3$ by assigning the root-attached leaves with
label multisets $\mA,\mB$ to $L_1,L_2$,
respectively, and all leaves of each indicated group as follows:
\[
 \tau=
 B_{\mA\sqcup \mB}^{+}\Bigl(
 \Bigl(
 B_{\varnothing}^{+}\bigl(
 \underbrace{\hat{\tau}^{r}}_{\text{leaves in }L_1}
 \underbrace{\hat{\tau}^{r}}_{\text{leaves in }L_2}
 \bigr)
 \Bigr)^{m}
 \underbrace{\hat{\tau}^{s}}_{\text{leaves in }L_3}
 \Bigr).
\]
This gives $L(\tau)=L_1\sqcup L_2\sqcup L_3$ and
\[
 \tau|_{L_1}=\tau_{\mA},\quad
 \tau|_{L_2}=\tau_{\mB},\quad
 \tau|_{L_3}=\tau_\mC.
\]
Let $w$ be the root of $\tau$.
The intermediate restrictions satisfy
\begin{align*}
 |I_{\tau|_{L_1\cup L_2}}(w)|
 &=m\overset{\eqref{eq:failure}}{<}
 \lambda(\mA\sqcup \mB)
 =\lambda(\mM_{\tau|_{L_1\cup L_2}}(w)),\\*
 \tau|_{L_2\cup L_3}
 &=B_{\mB}^+(\tau_0^m\hat{\tau}^s)
 \in\TT_\lambda,
 \quad m+s\geq\lambda(\mB).
\end{align*}
Thus $\tau|_{L_1\cup L_2}\notin\TT_\lambda$.
Applying \eqref{eq:coproduct} successively to
\[
 L(\tau)=L_1\sqcup(L_2\sqcup L_3),\quad
 L(\tau|_{L_2\cup L_3})=L_2\sqcup L_3
\]
gives the term
$\tau_{\mA}\otimes\tau_{\mB}\otimes\tau_\mC$
in $(\id\otimes\Delta_\lambda)\Delta_\lambda(\tau)$.
All tensor coefficients are nonnegative integers.
Since $\operatorname{char}\kk=0$,
\begin{equation}\mlabel{eq:coeff-positive}
 [\tau_{\mA}\otimes\tau_{\mB}\otimes\tau_\mC]
 (\id\otimes\Delta_\lambda)\Delta_\lambda(\tau)\neq0,
\end{equation}
where square brackets extract tensor coefficients.

\par\noindent\textbf{Step 2. A zero coefficient.}
Let $K_1,K_2,K_3\subseteq L(\tau)$ satisfy
$L(\tau)=K_1\sqcup K_2\sqcup K_3$ and
\[
 \tau|_{K_1}\cong\tau_{\mA},\quad
 \tau|_{K_2}\cong\tau_{\mB},\quad
 \tau|_{K_3}\cong\tau_\mC.
\]
Let $w_1,\ldots,w_m$ be the roots of the copies of $\tau_1$
in $\tau$. The internal root children of the first two
restrictions carry copies of $\tau_0$.
Since $\tau_0$ has $r\geq2$ internal children at its root,
no nonempty restriction of the corolla $\hat{\tau}$ is
isomorphic to $\tau_0$. Therefore
\[
 I_{\tau|_{K_i}}(w)\subseteq\{w_j\mid1\leq j\leq m\},\quad
 |I_{\tau|_{K_i}}(w)|=m,
 \quad\forall\,i\in\{1,2\},
\]
and hence
\[
 I_{\tau|_{K_1}}(w)
 =I_{\tau|_{K_2}}(w)
 =\{w_j\mid1\leq j\leq m\}.
\]
The sets are empty when $m=0$.
Since $K_1\cap K_2=\varnothing$,
\[
 \mM_{\tau|_{K_1\cup K_2}}(w)
 =\mM_{\tau|_{K_1}}(w)\sqcup \mM_{\tau|_{K_2}}(w)
 =\mA\sqcup \mB.
\]
Consequently,
\begin{align*}
 |I_{\tau|_{K_1\cup K_2}}(w)|
 =|I_{\tau|_{K_1}}(w)\cup I_{\tau|_{K_2}}(w)|=m
 \overset{\eqref{eq:failure}}{<}
 \lambda(\mA\sqcup \mB)
 =\lambda(\mM_{\tau|_{K_1\cup K_2}}(w)).
\end{align*}
Thus $\tau|_{K_1\cup K_2}\notin\FF_\lambda$ for every such
choice of $K_1,K_2,K_3$, so
\begin{equation}\mlabel{eq:coeff-zero}
 [\tau_{\mA}\otimes\tau_{\mB}\otimes\tau_\mC]
 (\Delta_\lambda\otimes\id)\Delta_\lambda(\tau)
 \overset{\eqref{eq:coproduct}}{=}0.
\end{equation}
Equations~\eqref{eq:coeff-positive} and~\eqref{eq:coeff-zero}
contradict coassociativity.
\end{proof}

The following example illustrates the failure of coassociativity
when \eqref{eq:bound-condition} does not hold.
\par\nopagebreak[4]\makeatletter\@nobreaktrue\makeatother
\begin{exam}\mlabel{ex:coassociativity-failure}
Let $\Omega=\{a\}$ and $\lambda=\lambda_{\rm red}$ except that $\lambda(\{a,a,a\})=2$. Taking $\mA=\{a\}$, $\mB=\mA_0=\{a,a\}$ and $r=s=2$ in Lemma~\ref{lem:coassociativity} gives $m=1$ and the following trees.
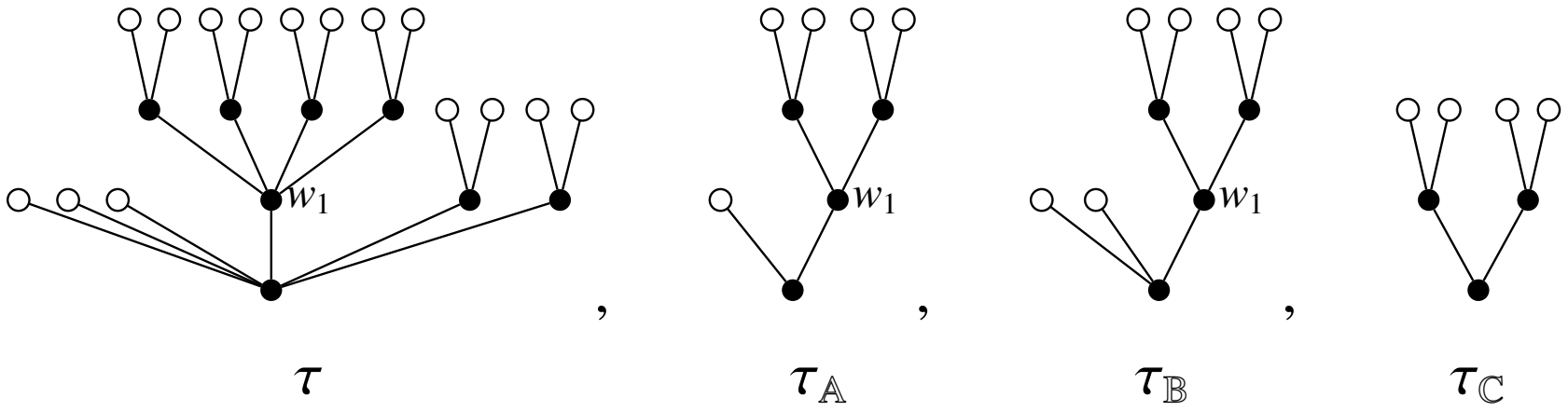
\begin{center}
\setlength{\tabcolsep}{10pt}
\begin{tabular}{@{}cccc@{}}
\begin{tikzpicture}[x=.64cm,y=.64cm,line width=.45pt,
 baseline={([yshift=-.4ex]current bounding box.south)}]
 \node[rfvertex] (r) at (0,0) {};
 \node[rfvertex] (w) at (0,1) {};
 \node[rflabel,right=3pt] at (w) {$w_1$};
 \draw (r)--(w);
 \foreach \j/\x in {1/-2.8,2/-2.25,3/-1.7}{
  \node[rfleaf] (a\j) at (\x,1) {};
  \draw (r)--(a\j);
 }
 \foreach \j/\x in {1/-1.35,2/-.45,3/.45,4/1.35}{
  \node[rfvertex] (c\j) at (\x,2) {};
  \draw (w)--(c\j);
  \foreach \d in {-.22,.22}{
   \node[rfleaf] (l) at (\x+\d,3) {};
   \draw (c\j)--(l);
  }
 }
 \foreach \j/\x in {1/2.2,2/3.2}{
  \node[rfvertex] (d\j) at (\x,1) {};
  \draw (r)--(d\j);
  \foreach \d in {-.25,.25}{
   \node[rfleaf] (l) at (\x+\d,2) {};
   \draw (d\j)--(l);
  }
 }
\end{tikzpicture},
&
\begin{tikzpicture}[x=.64cm,y=.64cm,line width=.45pt,
 baseline={([yshift=-.4ex]current bounding box.south)}]
 \node[rfvertex] (r) at (0,0) {};
 \node[rfleaf] (a) at (-.8,1) {};
 \node[rfvertex] (w) at (.5,1) {};
 \node[rflabel,right=3pt] at (w) {$w_1$};
 \draw (r)--(a) (r)--(w);
 \foreach \j/\x in {1/0,2/1}{
  \node[rfvertex] (c\j) at (\x,2) {};
  \draw (w)--(c\j);
  \foreach \d in {-.23,.23}{
   \node[rfleaf] (l) at (\x+\d,3) {};
   \draw (c\j)--(l);
  }
 }
\end{tikzpicture},
&
\begin{tikzpicture}[x=.64cm,y=.64cm,line width=.45pt,
 baseline={([yshift=-.4ex]current bounding box.south)}]
 \node[rfvertex] (r) at (0,0) {};
 \node[rfleaf] (a1) at (-1.3,1) {};
 \node[rfleaf] (a2) at (-.7,1) {};
 \node[rfvertex] (w) at (.5,1) {};
 \node[rflabel,right=3pt] at (w) {$w_1$};
 \draw (r)--(a1) (r)--(a2) (r)--(w);
 \foreach \j/\x in {1/0,2/1}{
  \node[rfvertex] (c\j) at (\x,2) {};
  \draw (w)--(c\j);
  \foreach \d in {-.23,.23}{
   \node[rfleaf] (l) at (\x+\d,3) {};
   \draw (c\j)--(l);
  }
 }
\end{tikzpicture},
&
\begin{tikzpicture}[x=.64cm,y=.64cm,line width=.45pt,
 baseline={([yshift=-.4ex]current bounding box.south)}]
 \node[rfvertex] (r) at (0,0) {};
 \foreach \j/\x in {1/-.55,2/.55}{
  \node[rfvertex] (c\j) at (\x,1) {};
  \draw (r)--(c\j);
  \foreach \d in {-.23,.23}{
   \node[rfleaf] (l) at (\x+\d,2) {};
   \draw (c\j)--(l);
  }
 }
\end{tikzpicture}\\[3pt]
$\tau$ & $\tau_{\mA}$ & $\tau_{\mB}$ & $\tau_\mC$
\end{tabular}
\end{center}
There are $3\binom42$ choices of one root-attached leaf and two corollas above $w_1$ for $L_1$, each determining $L_2$ and $L_3$. Here $\tau|_{L_2\cup L_3}$ is admissible, whereas $\tau|_{L_1\cup L_2}$ has only one internal root child but $\lambda(\{a,a,a\})=2$. Thus
\[
 18=3\binom42
 \overset{\eqref{eq:coproduct}}{=}
 [\tau_{\mA}\otimes\tau_{\mB}\otimes\tau_\mC]
 (\id\otimes\Delta_\lambda)\Delta_\lambda(\tau)
 \neq
 [\tau_{\mA}\otimes\tau_{\mB}\otimes\tau_\mC]
 (\Delta_\lambda\otimes\id)\Delta_\lambda(\tau)
 \overset{\eqref{eq:coproduct}}{=}0.
\]
\end{exam}

We can now state the main result of this subsection.

\begin{theorem}\mlabel{thm:bounds}
Let $\lambda$ be given in~(\ref{eq:lambda}) and assume \eqref{eq:bound-condition}. Then the quintuple $(\HH,{\cdot},\one,\Delta_\lambda,\varepsilon)$ is a connected graded commutative and cocommutative Hopf algebra, 
called the \textbf{leaf-restriction Hopf algebra} associated with $\lambda$.
\end{theorem}
\begin{proof}
Lemmas~\ref{lem:coproduct-algebra} and~\ref{lem:coassociativity}, together with \eqref{eq:counit-identities}, give a commutative and cocommutative bialgebra.
Counting leaves in products and using \eqref{eq:restriction-transitive} in \eqref{eq:coproduct} gives
\[
 \HH_i\HH_j\subseteq\HH_{i+j},\quad
 \Delta_\lambda(\HH_n)\subseteq\bigoplus_{i+j=n}\HH_i\otimes\HH_j,
 \quad\HH_0=\kk\one,\quad\forall\,i,j,n\geq0.
\]\nopagebreak[4]
The connected graded bialgebra is therefore a Hopf algebra \mcite{Sweedler1969,Takeuchi1971}.
\end{proof}

\subsection{Recursion formula for the coproduct}
In this subsection, we use the root grafting operator
$B_{\mA}^+$ in \eqref{eq:root-grafting} to derive
a recursive formula for $\Delta_\lambda$.
Define
\begin{equation}\mlabel{eq:multiset-binomial}
 \binom{\mA}{\mB}:=
 \prod_{\substack{c\in\Omega\\m_c(\mA)>0}}
 \binom{m_c(\mA)}{m_c(\mB)},
 \quad\forall\,\mA\in X_{\mathcal F},\ \mB\subseteq \mA,
\end{equation}
where $m_c(\mA)$ denotes the multiplicity of $c$ in $\mA$.
In $\tau=B_{\mA}^+(\tau_1\cdots\tau_k)\in\TT_\lambda$, the coefficient $\binom{\mA}{\mB}$ counts the subsets of root-attached leaf vertices with label multiset $\mB$.
For distinct labels $a,b\in\Omega$, the dashed box below marks one choice of an $a$-leaf and two $b$-leaves:
\[
 \begin{tikzpicture}[
  scale=.85,line width=.45pt,
  baseline={([yshift=-.4ex]current bounding box.center)}]
  \node[rfvertex] (r) at (0,0) {};
  \foreach \i/\x/\lab in {1/-1.6/a,2/-.8/a,3/0/b,4/.8/b,5/1.6/b}{
   \node[rfleaf] (l\i) at (\x,1.1) {};
   \draw (r)--(l\i);
   \node[rflabel,above=5pt] at (l\i) {$\lab$};
  }
  \draw[dashed,rounded corners=2pt]
   (-1.05,.93) rectangle (1.05,1.8);
  \node[rflabel,above=3pt] at (0,1.8) {$\mB$};
    \node[anchor=base west,inner sep=0pt,xshift=2pt]
   at (current bounding box.south east) {$,$};
 \end{tikzpicture}
\]
and we have
$$\binom{\{a,a,b,b,b\}}{\{a,b,b\}}
 =\underbrace{\binom21}_{\text{label }a}
  \cdot\underbrace{\binom32}_{\text{label }b}
 =6.$$
 
Using the root grafting operator $B_{\mA}^+$ in
\eqref{eq:root-grafting} and the coefficients in
\eqref{eq:multiset-binomial}, we obtain the following recursive
formula for $\Delta_\lambda$.

\begin{prop}\mlabel{prop:root-recursion}
Let $\tau=B_{\mA}^+(\tau_1\cdots\tau_k)\in\TT_\lambda$. Then
\begin{equation}\mlabel{eq:root-recursion}
 \Delta_\lambda(\tau)=
 \sum_{\substack{\mB,\mC\in X_{\mathcal F}\\\mB\sqcup \mC=\mA}}
 \binom{\mA}{\mB}
 (B_{\mB}^+\otimes B_{\mC}^+)
 \bigl(\Delta_\lambda(\tau_1)\cdots
 \Delta_\lambda(\tau_k)\bigr).
\end{equation}
\end{prop}
\begin{proof}
There are $\binom{\mA}{\mB}$ choices of root-attached leaf vertices with label multiset $\mB$. The choices of leaf subsets in different child subtrees are independent. By \eqref{eq:root-grafting}, the operators $B_\mB^+$ and
$B_\mC^+$ enforce \eqref{eq:admissible} at their respective
roots, while the empty restriction is represented by
$B_\varnothing^+(\one)=\one$. Thus
\begin{align*}
 \Delta_\lambda(\tau)
 &\overset{\eqref{eq:coproduct}}{=}
 \sum_{\substack{\mB,\mC\in X_{\mathcal F}\\\mB\sqcup \mC=\mA}}
 \binom{\mA}{\mB}
 (B_{\mB}^+\otimes B_{\mC}^+)
 \Biggl(
 \sum_{\substack{
   L(\tau_i)=L_{i,1}\sqcup L_{i,2}\\
   \tau_i|_{L_{i,1}},\,\tau_i|_{L_{i,2}}
   \text{ are $\lambda$-admissible}\\
   \forall\,1\leq i\leq k}}
 \prod_{i=1}^k
 \bigl(\tau_i|_{L_{i,1}}\otimes\tau_i|_{L_{i,2}}\bigr)
 \Biggr)\\
 &=
 \sum_{\substack{\mB,\mC\in X_{\mathcal F}\\\mB\sqcup \mC=\mA}}
 \binom{\mA}{\mB}
 (B_{\mB}^+\otimes B_{\mC}^+)
 \Biggl(
 \prod_{i=1}^k
 \Bigl(
 \sum_{\substack{
   L(\tau_i)=L_{i,1}\sqcup L_{i,2}\\
   \tau_i|_{L_{i,1}},\,\tau_i|_{L_{i,2}}
   \text{ are $\lambda$-admissible}}}
 \tau_i|_{L_{i,1}}\otimes\tau_i|_{L_{i,2}}
 \Bigr)
 \Biggr)\\
 &\overset{\eqref{eq:coproduct}}{=}
 \sum_{\substack{\mB,\mC\in X_{\mathcal F}\\\mB\sqcup \mC=\mA}}
 \binom{\mA}{\mB}
 (B_{\mB}^+\otimes B_{\mC}^+)
 \bigl(\Delta_\lambda(\tau_1)\cdots\Delta_\lambda(\tau_k)\bigr).
 \qedhere
\end{align*}
\end{proof}

\begin{exam}\mlabel{ex:root-recursion}
For $\lambda=\lambda_{\rm red}$ and the two trees in Example~\ref{ex:direct-leaf-coproduct}, we have
\begin{align*}
 \Delta_\lambda\left(\rftree[.7]{cor4}\right)
 &\overset{\eqref{eq:root-recursion}}{=}
 \bigl(
   B_{\{a,a,a,a\}}^+\otimes B_{\varnothing}^+
   +B_{\varnothing}^+\otimes B_{\{a,a,a,a\}}^+
   +6\,B_{\{a,a\}}^+\otimes B_{\{a,a\}}^+
 \bigr)(\one\otimes\one)\\*
 &=\rftree[.7]{cor4}\otimes\one
 +\one\otimes\rftree[.7]{cor4}
 +6\,\rftree[.7]{cor2}\otimes\rftree[.7]{cor2},\\[5pt]
 \Delta_\lambda\left(\rftree[.7]{source6}\right)
 &\overset{\eqref{eq:root-recursion}}{=}
 \bigl(
   B_{\{a,a\}}^+\otimes B_{\varnothing}^+
   +B_{\varnothing}^+\otimes B_{\{a,a\}}^+
   +2\,B_{\{a\}}^+\otimes B_{\{a\}}^+
 \bigr)
 \Delta_\lambda\left(\rftree[.7]{cor4}\right)
 \\*
 &=\rftree[.7]{source6}\otimes\one
 +\one\otimes\rftree[.7]{source6}
 +2\cdot6\,\rftree[.7]{u}\otimes\rftree[.7]{u}.
\end{align*}
\end{exam}

\section{Iterated coproducts, the antipode and primitive elements}
\mlabel{sec:partitions}

In this section, we use admissible leaf partitions to compute the
iterated reduced coproducts and the antipode, and to construct
primitive generators. From now on, we assume \eqref{eq:bound-condition} unless stated otherwise.

Recall that the reduced coproduct is
\begin{equation}\mlabel{eq:reduced-coproduct}
 \bd_\lambda:\ker\varepsilon\longrightarrow(\ker\varepsilon)^{\otimes2},\quad
 h\longmapsto\Delta_\lambda(h)-h\otimes\one-\one\otimes h,
\end{equation}
with primitive subspace $P(\HH):=\ker\bd_\lambda$.

\subsection{Iterated coproducts and maximum block numbers}
In this subsection, we compute the iterated reduced coproducts
and show that the maximum block number determines their last
nonzero iterate. We also compute this number for reduced and
mixing forests. Let us begin with the following concept.

\begin{defn}\mlabel{def:leaf-partitions}
Let $\mathcal F$ be a nonempty $\lambda$-admissible
reduced forest. We define the set of
\textbf{admissible ordered partitions} of $L(\mathcal F)$
into $r$ blocks by
\begin{equation}\mlabel{eq:admissible-partitions}
 \mathcal P_r^\lambda(\mathcal F):=
 \bigl\{(L_1,\ldots,L_r)\bigm|
 L(\mathcal F)=\bigsqcup_{i=1}^rL_i,\ 
 L_i\neq\varnothing,\ 
 \mathcal F|_{L_i}\in\FF_\lambda,\ \forall\,1\leq i\leq r\bigr\},
 \quad\forall\,r\geq1.
\end{equation}
\end{defn}

For $\tau\in\TT_\lambda$ and
$(L_1,\ldots,L_r)\in\mathcal P_r^\lambda(\tau)$, write
$\mathcal L_\tau:=\{L_1,\ldots,L_r\}$ for the corresponding
admissible unordered partition.
Using \eqref{eq:admissible-partitions}, we define the
\textbf{maximum block number} by
\begin{equation}\mlabel{eq:partition-length}
 \mathcal N_\lambda(\one):=0,\quad
 \mathcal N_\lambda(\mathcal F):=
 \max\{r\geq1\mid\mathcal P_r^\lambda(\mathcal F)\neq\varnothing\},
 \quad\forall\,\mathcal F\in\FF_\lambda\setminus\{\one\}.
\end{equation}
Notice that, when $\mathcal F\neq\one$, we have $\mathcal P_1^\lambda(\mathcal F)=\{(L(\mathcal F))\}$, and every block in \eqref{eq:admissible-partitions} has at least two leaves. Thus the maximum in \eqref{eq:partition-length} is well defined, with
\[
 1\leq\mathcal N_\lambda(\mathcal F)
 \leq\left\lfloor\frac{|L(\mathcal F)|}{2}\right\rfloor,
 \quad\forall\,\mathcal F\in\FF_\lambda\setminus\{\one\}.
\]

The following proposition expresses the iterated reduced coproducts.

\begin{prop}\mlabel{prop:iterates}
Let $\one\neq\mathcal F\in\FF_\lambda$. Then
\begin{equation}\mlabel{eq:iterate-formula}
 \bd_\lambda^{r-1}(\mathcal F)=
 \sum_{(L_1,\ldots,L_r)\in\mathcal P_r^\lambda(\mathcal F)}
 \mathcal F|_{L_1}\otimes\cdots\otimes\mathcal F|_{L_r},
 \quad\forall\,r\geq1.
\end{equation}
\end{prop}

\begin{proof}
We prove \eqref{eq:iterate-formula} by induction on $r\geq1$. For the initial step $r=1$,  
$$\mathcal P_1^\lambda(\mathcal F)=\{(L(\mathcal F))\}, \quad \bd_\lambda^0(\mathcal F)=\mathcal F.$$ 
For the inductive step $r\geq2$, assume that
\eqref{eq:iterate-formula} holds for $r-1$. Then 
\begin{align*}
 \bd_\lambda^{r-1}(\mathcal F)
 &=
 \bigl((\bd_\lambda\otimes\id^{\otimes(r-2)})
 \circ\bd_\lambda^{r-2}\bigr)(\mathcal F)\\
 &=
 \sum_{(K_1,\ldots,K_{r-1})\in
       \mathcal P_{r-1}^\lambda(\mathcal F)}
 \bd_\lambda(\mathcal F|_{K_1})
 \otimes\bigotimes_{i=2}^{r-1}\mathcal F|_{K_i}
 \quad\text{(by the inductive hypothesis)}\\
 &\overset{\eqref{eq:coproduct},\,\eqref{eq:reduced-coproduct}}{=}
 \sum_{\substack{
   (K_1,\ldots,K_{r-1})\in\mathcal P_{r-1}^\lambda(\mathcal F)\\
   (L_1,L_2)\in\mathcal P_2^\lambda(\mathcal F|_{K_1})}}
 (\mathcal F|_{K_1})|_{L_1}\otimes(\mathcal F|_{K_1})|_{L_2}
 \otimes\bigotimes_{i=2}^{r-1}\mathcal F|_{K_i}\\*
 &\overset{\eqref{eq:restriction-transitive}}{=}
 \sum_{(L_1,\ldots,L_r)\in\mathcal P_r^\lambda(\mathcal F)}
 \mathcal F|_{L_1}\otimes\cdots\otimes\mathcal F|_{L_r}.
\end{align*}
In the last step, $L_{i+1}=K_i$ for all $2\leq i\leq r-1$. Conversely, Lemma~\ref{lem:union} gives $\mathcal F|_{L_1\sqcup L_2}\in\FF_\lambda$, so $K_1=L_1\sqcup L_2$ recovers a unique term.
\end{proof}

\begin{remark}\mlabel{rem:exact-depth}
Let $\one\neq\mathcal F\in\FF_\lambda$. Since $\operatorname{char}\kk=0$, \eqref{eq:iterate-formula} gives
\[
 \bd_\lambda^{r-1}(\mathcal F)\neq0
 \quad\Longleftrightarrow\quad
 \mathcal P_r^\lambda(\mathcal F)\neq\varnothing,
 \quad\forall\,r\geq1.
\]
Hence, by \eqref{eq:partition-length},
\begin{equation}\mlabel{eq:exact-depth}
 \bd_\lambda^{\mathcal N_\lambda(\mathcal F)-1}(\mathcal F)\neq0,
 \quad
 \bd_\lambda^{\mathcal N_\lambda(\mathcal F)}(\mathcal F)=0.
\end{equation}
\end{remark}

To compute the maximum block number exactly, we first reduce
the problem from forests to trees.
Let $\one\neq\mathcal F=\tau_1\cdots\tau_k$, and choose
$(L_1,\ldots,L_r)\in\mathcal P_r^\lambda(\mathcal F)$ with
$r=\mathcal N_\lambda(\mathcal F)$. Then, 
\begin{align*}
 \mathcal N_\lambda(\mathcal F)
 &=r
 \leq\sum_{i=1}^k
 \bigl|\{j\in[r]\mid L_j\cap L(\tau_i)\neq\varnothing\}\bigr|
 \overset{\eqref{eq:admissible-partitions}}{\leq}
 \sum_{i=1}^k\mathcal N_\lambda(\tau_i)
 \leq\mathcal N_\lambda(\mathcal F).
\end{align*}
Thus it suffices to consider trees. The following example illustrates how pairing leaf sets from different child subtrees produces admissible blocks.

\begin{exam}\mlabel{ex:depth}
Let $\Omega=\{a\}$ and consider the following reduced trees $\tau$ and $\tau'$.
\leavevmode\par\nopagebreak[4]
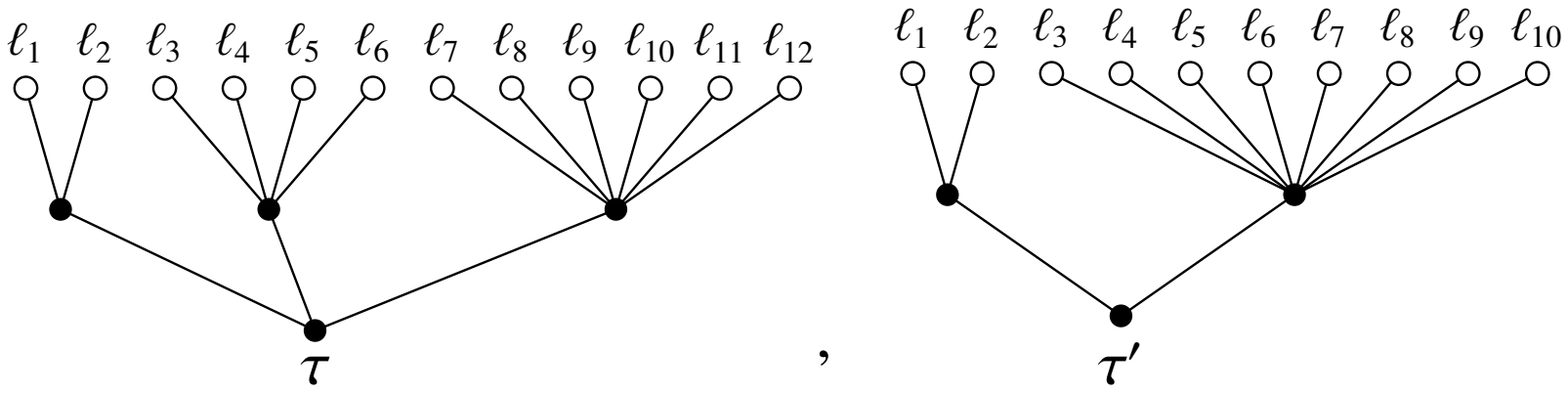
\begin{figure}[H]
\centering
\begin{tabular}{@{}c@{\quad}c@{}}
\rfcapacitylabels\raisebox{1ex}{,} & \rfbottlenecklabels
\end{tabular}
\end{figure}
\noindent
In $\tau$, each admissible block contains at least two leaves
from each of at least two child corollas. Hence
$\mathcal N_{\rm red}(\tau)\leq12/4=3$.
Partitioning the leaves of each child corolla into pairs gives
\begin{alignat*}{2}
 U_1&:=\bigl\{\{\ell_1,\ell_2\}\bigr\},
 &\quad |U_1|&=1,\\*
 U_2&:=\bigl\{\{\ell_3,\ell_4\},\{\ell_5,\ell_6\}\bigr\},
 &\quad |U_2|&=2,\\*
 U_3&:=\bigl\{\{\ell_7,\ell_8\},\{\ell_9,\ell_{10}\},
            \{\ell_{11},\ell_{12}\}\bigr\},
 &\quad |U_3|&=3.
\end{alignat*}
Pairing leaf sets from distinct classes gives the admissible blocks
\[
 L_1:=\{\ell_1,\ell_2\}\sqcup\{\ell_7,\ell_8\},\quad
 L_2:=\{\ell_3,\ell_4\}\sqcup\{\ell_9,\ell_{10}\},\quad
 L_3:=\{\ell_5,\ell_6\}\sqcup\{\ell_{11},\ell_{12}\}.
\]
Thus $(L_1,L_2,L_3)\in\mathcal P_3^{\lambda_{\rm red}}(\tau)$,
and $\mathcal N_{\rm red}(\tau)=3$.
In $\tau'$, every admissible block contains $\{\ell_1,\ell_2\}$,
so $\mathcal N_{\rm red}(\tau')=1$.
\end{exam}

The pairing construction in Example~\ref{ex:depth} leads to the following lemma on finite sets.

\begin{lemma}\mlabel{lem:pairing}
Let $U_1,\ldots,U_m$ be finite nonempty sets with $m\geq2$ and $U_i\cap U_j=\varnothing$ for all $1\leq i<j\leq m$. The maximum number of disjoint pairs with elements from different $U_i$ is
\begin{equation*}
 \min\left\{
  \left\lfloor\frac{\sum_{i=1}^m |U_i|}{2}\right\rfloor,
  \sum_{i=1}^m |U_i|-\max_{1\leq i\leq m}|U_i|
 \right\}.
\end{equation*}
\end{lemma}

\begin{proof}
Choose a maximum family of $r$ disjoint pairs. Then
\[
 2r\leq\sum_i|U_i|,\quad
 r\leq\sum_i|U_i|-\max_i|U_i|.
\]
If at most one element is unused, then $r=\lfloor\frac12\sum_i|U_i|\rfloor$. Otherwise, all unused elements lie in one class $U_j$, since two unused elements in different classes would form another pair. Choose unused elements $u,v\in U_j$. A chosen pair $\{x,y\}$ with $\{x,y\}\cap U_j=\varnothing$ could be replaced by $\{x,u\}$ and $\{y,v\}$, contradicting the choice of $r$. Hence
\[
 r=\sum_{i\neq j}|U_i|
 \geq\sum_i|U_i|-\max_i|U_i|
 \geq r.\qedhere
\]
\end{proof}

To apply Lemma~\ref{lem:pairing} to trees, we construct the following classes.
Let $\tau=B_{\mA}^+(\tau_1\cdots\tau_k)\in\TT_\lambda$, with $\lambda\in\{\lambda_{\rm red},\lambda_{\rm mix}\}$.
For $1\leq i\leq k$, choose an admissible partition $U_i$ of $L(\tau_i)$ with $|U_i|=\mathcal N_\lambda(\tau_i)$.
We use the root-attached leaves to define the remaining classes
according to the choice of $\lambda$.
\begin{enumerate}
\item\mlabel{item:reduced-classes} \textbf{The case of reduced trees.}
Let $\ell_1,\ldots,\ell_{|\mA|}$ be the external-leaf children of the root. Set $m:=k+|\mA|$ and
\[
 U_{k+j}:=\bigl\{\{\ell_j\}\bigr\},
 \quad\forall\,1\leq j\leq|\mA|.
\]

\item\mlabel{item:mixing-classes} \textbf{The case of mixing trees.}
Let $j_1,\ldots,j_s$ be the indices of the label classes represented in $\mA$. Set $m:=k+s$ and
\[
 U_{k+h}:=
 \bigl\{\{\ell\}\bigm|
 \ell\text{ is attached to the root and has a label in  }\Omega_{j_h}\bigr\},
 \quad\forall\,1\leq h\leq s.
\]
Root-attached leaves with the same superscript form one class, since they contribute only once to $n(\mA)$.
\end{enumerate}

For each class, $\bigcup U_i:=\bigcup_{J\in U_i}J$ is its set of leaf vertices; for $1\leq i\leq k$, it equals $L(\tau_i)$.
At the root $r$, we have
\[
 \bigl|\{i\in\{1,\ldots,m\}\mid L\cap\bigcup U_i\neq\varnothing\}\bigr|
 =
 \begin{cases}
 |I_{\tau|_L}(r)|+|\mM_{\tau|_L}(r)|,
   &\lambda=\lambda_{\rm red},\\
 |I_{\tau|_L}(r)|+n(\mM_{\tau|_L}(r)),
   &\lambda=\lambda_{\rm mix},
 \end{cases}
 \quad\forall\,\varnothing\neq L\subseteq L(\tau).
\]
For $\varnothing\neq L\subseteq L(\tau)$, equations~\eqref{eq:lower-red} and~\eqref{eq:mixing-bound} give
\begin{equation}\mlabel{eq:root-classes}
 \tau|_L\in\TT_\lambda
 \quad\Longleftrightarrow\quad
 \begin{cases}
 \bigl|\{i\in\{1,\ldots,m\}\mid
 L\cap\bigcup U_i\neq\varnothing\}\bigr|\geq2,\\
 \tau_i|_{L\cap L(\tau_i)}
 \in\TT_\lambda\cup\{\one\},
 \quad\forall\,1\leq i\leq k.
 \end{cases}
\end{equation}

By Lemma~\ref{lem:pairing} and \eqref{eq:root-classes}, we obtain
the following formula for $\mathcal N_\lambda(\tau)$.

\begin{theorem}\mlabel{thm:depth}
With the classes $U_1,\ldots,U_m$ defined in \textup{(\ref{item:reduced-classes})} or \textup{(\ref{item:mixing-classes})},
\begin{equation}\mlabel{eq:reduced-recursion}
 \mathcal N_\lambda(\tau)=
 \min\left\{
  \left\lfloor\frac{\sum_{i=1}^m|U_i|}{2}\right\rfloor,
  \sum_{i=1}^m|U_i|-\max_{1\leq i\leq m}|U_i|
 \right\}.
\end{equation}
\end{theorem}

\begin{proof}
Equations~\eqref{eq:root-classes} and~\eqref{eq:partition-length} give $m\geq2$ and $U_i\neq\varnothing$ for every $i\in[m]$. For the upper bound, let $(L_1,\ldots,L_r)\in\mathcal P_r^\lambda(\tau)$ and set $r_i:=|\{j\in[r]\mid L_j\cap\bigcup U_i\neq\varnothing\}|$. The nonempty intersections $L_j\cap L(\tau_i)$ give an admissible partition for $i\leq k$; for $i>k$, the elements of $U_i$ are singleton sets. Hence
\[
 r_i\leq
 \begin{cases}
 \mathcal N_\lambda(\tau_i)=|U_i|,&i\leq k,\\
 |\bigcup U_i|=|U_i|,&i>k.
 \end{cases}
\]
Choose $h$ with $|U_h|=\max_i|U_i|$. By \eqref{eq:root-classes},
\begin{align*}
 2r&\leq\sum_{j=1}^r|\{i\mid L_j\cap\bigcup U_i\neq\varnothing\}|
 =\sum_i r_i\leq\sum_i|U_i|,\\*
 r&\leq\sum_{i\neq h}r_i\leq\sum_i|U_i|-\max_i|U_i|.
\end{align*}
To attain the bound, choose a maximum family of disjoint pairs $\{J_j,K_j\}$ from distinct classes, $1\leq j\leq p$. Then $p\geq1$ and $\bigsqcup_{j=1}^p(J_j\sqcup K_j)\subseteq L(\tau)$. Set
\[
 L_1:=(J_1\cup K_1)\cup
 \left(L(\tau)\setminus\bigcup_{j=1}^p(J_j\cup K_j)\right),\quad
 L_j:=J_j\cup K_j,\quad\forall\,2\leq j\leq p.
\]
Then
\begin{align*}
 \bigsqcup_{j=1}^pL_j&=L(\tau),\quad
 |\{i\mid L_j\cap\bigcup U_i\neq\varnothing\}|\geq2,
 \quad\forall\,1\leq j\leq p,\\*
 L_j\cap L(\tau_i)&=\bigsqcup_{\substack{J\in U_i\\J\subseteq L_j}}J,
 \quad\forall\,1\leq i\leq k,\ 1\leq j\leq p.
\end{align*}
Lemma~\ref{lem:union} makes each nonempty child restriction admissible. By \eqref{eq:root-classes}, $(L_1,\ldots,L_p)\in\mathcal P_p^\lambda(\tau)$. Thus $\mathcal N_\lambda(\tau)\geq p$, and Lemma~\ref{lem:pairing} gives equality in \eqref{eq:reduced-recursion}.
\end{proof}

\begin{exam}\mlabel{ex:mix-depth}
For the tree below, the reduced and mixing maximum block numbers are
\begin{align*}
 \mathcal N_{\rm red}\left(\rftree[.85]{mixed31}\right)
 &\overset{\eqref{eq:reduced-recursion}}{=}
 \min\left\{\left\lfloor\frac42\right\rfloor,4-1\right\}
 =2,\\*
 \mathcal N_{\rm mix}\left(\rftree[.85]{mixed31}\right)
 &\overset{\eqref{eq:reduced-recursion}}{=}
 \min\left\{
 \left\lfloor\frac{3+1}{2}\right\rfloor,
 3+1-\max\{3,1\}
 \right\}
 =1.
\end{align*}
\end{exam}

As a direct consequence of Theorem~\ref{thm:depth}, we obtain the following
result.

\begin{corollary}\mlabel{cor:primitive-trees}
Let $\tau\in\TT_{\lambda_{\rm red}}$, and write $\HH_{\rm red}$
for the corresponding Hopf algebra. Then
\begin{enumerate}
\item\mlabel{item:primitive-root}
\[
 \tau\in P(\HH_{\rm red})
 \quad\Longleftrightarrow\quad
 \tau=
 \underbrace{\rfprimitivebinary}_{\min\{|U_1|,|U_2|\}=1}
 \quad\text{or}\quad
 \tau=
 \underbrace{\rfprimitiveternary}_{|U_1|=|U_2|=|U_3|=1}.
\]

\item\mlabel{item:primitive-binary-ternary}
If $|I(v)|+|\mM(v)|\in\{2,3\}$ for every $v\in V(\tau)$,
then $\tau\in P(\HH_{\rm red})$.
\end{enumerate}
\end{corollary}
\begin{proof}
\textup{(\ref{item:primitive-root})}
By Remark~\ref{rem:exact-depth}, it suffices to determine when
$\mathcal N_{\rm red}(\tau)=1$. Since $\tau$ is reduced, $m\geq2$.
For $m=2$, \eqref{eq:reduced-recursion} gives
$\mathcal N_{\rm red}(\tau)=\min\{|U_1|,|U_2|\}$.
For $m\geq3$, the inequalities $|U_i|\geq1$ give
\[
 \sum_{i=1}^m|U_i|-\max_{1\leq i\leq m}|U_i|
 \geq m-1\geq2.
\]
Hence
\[
 \mathcal N_{\rm red}(\tau)=1
 \overset{\eqref{eq:reduced-recursion}}{\Longleftrightarrow}
 \left\lfloor\frac{\sum_{i=1}^m|U_i|}{2}\right\rfloor=1
 \Longleftrightarrow
 \sum_{i=1}^m|U_i|=3.
\]
Since $m\geq3$ and $|U_i|\geq1$, this is equivalent to
\[
 m=3\quad\text{and}\quad |U_1|=|U_2|=|U_3|=1.
\]
These are precisely the two root configurations in the statement.

\textup{(\ref{item:primitive-binary-ternary})}
Assume that every internal vertex of $\tau$ has two or three children.
We prove $\mathcal N_{\rm red}(\tau)=1$ by induction on $|V(\tau)|$.
Since the root has $m$ children, $m\in\{2,3\}$.

For the initial step $|V(\tau)|=1$, all root children are
external leaves, so $|U_i|=1$ for every $i\in[m]$. Thus
\[
 \mathcal N_{\rm red}(\tau)
 \overset{\eqref{eq:reduced-recursion}}{=}
 \min\{\lfloor m/2\rfloor,m-1\}=1.
\]
For the inductive step $|V(\tau)|\geq2$, assume that the assertion
holds for every reduced tree satisfying the hypothesis and having
fewer internal vertices than $\tau$. 
Let $\tau_1,\ldots,\tau_k$ be the subtrees rooted at the
internal children of the root.
Each $\tau_i$ satisfies the same hypothesis, while each
remaining class corresponds to a single external leaf. Hence
\begin{align*}
 |U_i|
 &=\mathcal N_{\rm red}(\tau_i)=1,
 \quad\forall\,1\leq i\leq k
 \quad\text{(by the inductive hypothesis)},\\*
 |U_i|
 &=1,\quad\forall\,k<i\leq m,
\end{align*}
and therefore
\[
 \mathcal N_{\rm red}(\tau)
 \overset{\eqref{eq:reduced-recursion}}{=}
 \min\{\lfloor m/2\rfloor,m-1\}=1.
\]
Remark~\ref{rem:exact-depth} now gives
$\tau\in P(\HH_{\rm red})$.
\end{proof}

\subsection{A cancellation-free antipode formula}
In this subsection, we derive a cancellation-free formula for the antipode of the Hopf algebra $\HH$ in Theorem~\ref{thm:bounds}
by combining \eqref{eq:iterate-formula} with
Takeuchi's formula~\mcite{Sweedler1969,Takeuchi1971,BenedettiSagan2017}.
\footnote{For every nonempty forest $\mathcal F\in\FF_\lambda$,
\eqref{eq:iterate-formula} gives
$\bd_\lambda^{r-1}(\mathcal F)=0$ whenever
$2r>|L(\mathcal F)|$. Thus the sum in \eqref{eq:takeuchi}
is finite on each element.}

Define the \textbf{iterated multiplication maps} by
\begin{align*}
 \Lambda^{r-1}:\HH^{\otimes r}&\longrightarrow\HH,\quad
 x_1\otimes\cdots\otimes x_r\longmapsto x_1\cdots x_r,
 \quad\forall\,r\geq1,
\end{align*}
with $\Lambda^0:=\id_{\HH}$. The antipode is given by $S(\one):=\one$ and
\begin{equation}\mlabel{eq:takeuchi}
 S|_{\ker\varepsilon}:\ker\varepsilon\longrightarrow\HH,\quad
 x\longmapsto
 \sum_{r\geq1}(-1)^r
 \bigl(\Lambda^{r-1}\circ\bd_\lambda^{r-1}\bigr)(x).
\end{equation}

\begin{prop}\mlabel{prop:antipode}
The antipode $S$ of the Hopf algebra $\HH$ in Theorem~\ref{thm:bounds} has the cancellation-free formula
\begin{equation}\mlabel{eq:tree-antipode}
 S(\tau)=
 \sum_{r=1}^{\mathcal N_\lambda(\tau)}(-1)^r
 \sum_{(L_1,\ldots,L_r)\in\mathcal P_r^\lambda(\tau)}
 \tau|_{L_1}\cdots\tau|_{L_r},
 \quad\forall\,\tau\in\TT_\lambda.
\end{equation}
\end{prop}

\begin{proof}
Since $\HH$ is commutative by Theorem~\ref{thm:bounds},
$S$ is multiplicative. We have
\begin{align*}
 S(\tau)
 &\overset{\eqref{eq:takeuchi}}{=}
 \sum_{r\geq1}(-1)^r
 \bigl(\Lambda^{r-1}\circ\bd_\lambda^{r-1}\bigr)(\tau)\\*
 &\overset{\eqref{eq:iterate-formula}}{=}
 \sum_{r=1}^{\mathcal N_\lambda(\tau)}(-1)^r
 \sum_{(L_1,\ldots,L_r)\in\mathcal P_r^\lambda(\tau)}
 \tau|_{L_1}\cdots\tau|_{L_r}.
\end{align*}
Terms with $r$ components have sign $(-1)^r$, so equal
forest terms cannot cancel.
\end{proof}

\begin{exam}\mlabel{ex:antipode-corollas}
We compute the antipode on the two trees in Example~\ref{ex:direct-leaf-coproduct}:
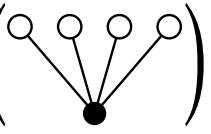


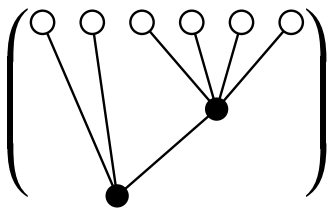
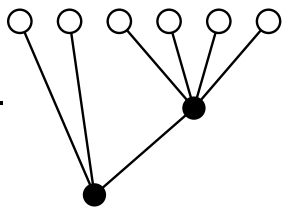
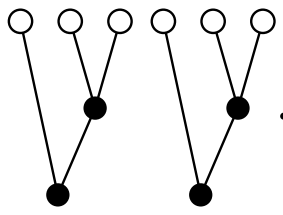
\[
 S_{\rm red}\left(\rftree[.7]{cor4}\right)
 \overset{\eqref{eq:tree-antipode}}{=}-\rftree[.7]{cor4}
   +6\,\rftree[.7]{cor2}\;\rftree[.7]{cor2},\quad
 S_{\rm red}\left(\rftree[.7]{source6}\right)
 \overset{\eqref{eq:tree-antipode}}{=}-\rftree[.7]{source6}
   +12\,\rftree[.7]{u}\;\rftree[.7]{u}.
\]
\end{exam}

\subsection{Primitive elements and inverse expansions}
In this final subsection, we use the convolution logarithm to construct a projection onto $P(\HH)$ and the convolution exponential to recover each tree from the projections of its admissible restrictions.

Let $\mathscr B$ be a unital associative $\kk$-algebra.
We recall its multiplication map $\Lambda_{\mathscr B}$ and unit map
$u_{\mathscr B}$, together with the \textbf{convolution product}
associated with \eqref{eq:coproduct},
\begin{gather}
\begin{aligned}
 \Lambda_{\mathscr B}&:\mathscr B\otimes\mathscr B\longrightarrow\mathscr B,
 \quad b\otimes b'\longmapsto bb',\\[2pt]
 u_{\mathscr B}&:\kk\longrightarrow\mathscr B,
 \quad c\longmapsto c1_{\mathscr B},
\end{aligned}
\mlabel{eq:target-algebra-maps}\\[2pt]
 *:\operatorname{Hom}(\HH,\mathscr B)^{\otimes2}
 \longrightarrow\operatorname{Hom}(\HH,\mathscr B),\quad
 f\otimes g\longmapsto
 \Lambda_{\mathscr B}\circ(f\otimes g)\circ\Delta_\lambda.
 \mlabel{eq:convolution-product}
\end{gather}
Convolution is associative with unit $u_{\mathscr B}\varepsilon$,
where $\varepsilon$ is the counit in \eqref{eq:counit}.
We set $f^{*0}:=u_{\mathscr B}\varepsilon$.
Suppose that $$f_1,\ldots,f_r:\HH\longrightarrow\mathscr B$$ are linear
and $f_i(\one)=0$ for every $i\in[r]$.
For a nonempty forest $\mathcal F$ with $r>|L(\mathcal F)|$,
we have $\mathcal P_r^\lambda(\mathcal F)=\varnothing$. Hence
\begin{align}
 (f_1*\cdots*f_r)(\mathcal F)
 &\overset{\eqref{eq:iterate-formula}}{=}
 \sum_{(L_1,\ldots,L_r)\in\mathcal P_r^\lambda(\mathcal F)}
 f_1(\mathcal F|_{L_1})\cdots f_r(\mathcal F|_{L_r})=0,
 \nonumber\\*
 (f_1*\cdots*f_r)|_{\HH_n}
 &=0,\quad\forall\,r>n\geq0.
 \mlabel{eq:convolution-finiteness}
\end{align}

 For $f,g\in\operatorname{Hom}(\HH,\mathscr B)$ with
$f(\one)=1_{\mathscr B}$ and $g(\one)=0$, the
\textbf{convolution logarithm} of $f$ and the
\textbf{convolution exponential} of $g$ are defined, respectively, by
\begin{align}
 \log_f^{*}&:\HH\longrightarrow\mathscr B,\quad
 h\longmapsto\sum_{r\geq1}\frac{(-1)^{r-1}}r
 (f-u_{\mathscr B}\varepsilon)^{*r}(h),
 \mlabel{eq:convolution-logarithm}\\*[2pt]
 \exp_g^{*}&:\HH\longrightarrow\mathscr B,\quad
 h\longmapsto\sum_{r\geq0}\frac1{r!}g^{*r}(h).
 \mlabel{eq:convolution-exponential}
\end{align}
Both sums stop at $r=n$ on $\HH_n$ by
\eqref{eq:convolution-finiteness}. The inverse relations between
the logarithmic and exponential series give
\begin{equation}\mlabel{eq:convolution-exp-log}
 \exp_{\log_f^{*}}^{*}=f,
 \quad
 \log_{\exp_g^{*}}^{*}=g.
\end{equation}
Taking $\mathscr B=\HH$ and $f=\id$, we define $\pi$ on
homogeneous elements $h\in\HH_n$ by
\begin{equation}\mlabel{eq:projection-logarithm}
 \pi:\HH\longrightarrow\HH,\quad
 h\longmapsto\log_{\id}^{*}(h)
 =\sum_{r=1}^{n}\frac{(-1)^{r-1}}r
 (\id-u_{\HH}\varepsilon)^{*r}(h).
\end{equation}
Evaluation at $\one$ and \eqref{eq:convolution-exp-log} give
\begin{equation}\mlabel{eq:projection-exponential}
 \pi(\one)\overset{\eqref{eq:projection-logarithm}}{=}0,
 \quad
 \exp_\pi^{*}
 \overset{\eqref{eq:projection-logarithm}}{=}
 \exp_{\log_{\id}^{*}}^{*}
 \overset{\eqref{eq:convolution-exp-log}}{=}\id.
\end{equation}

The following remark gives two formulas for the convolution logarithm.

\begin{remark}
\begin{enumerate}
\makeatletter\@beginparpenalty=10000\relax\makeatother
\renewcommand{\theenumi}{\roman{enumi}}
\renewcommand{\labelenumi}{\textup{(\theenumi)}}

\item  
Let $f_1,f_2\in\operatorname{Hom}(\HH,\mathscr B)$ satisfy
$f_1(\one)=f_2(\one)=1_{\mathscr B}$ and $f_1*f_2=f_2*f_1$.
Their convolution logarithms commute by
\eqref{eq:convolution-logarithm}. Thus
\begin{align*}
 \exp_{\log_{f_1}^{*}+\log_{f_2}^{*}}^{*}
 &\overset{\eqref{eq:convolution-exponential}}{=}
 \sum_{r\geq0}\frac1{r!}
 \bigl(\log_{f_1}^{*}+\log_{f_2}^{*}\bigr)^{*r}\\*
 &=\sum_{r\geq0}\sum_{p=0}^{r}
 \frac{\binom rp}{r!}
 \bigl(\log_{f_1}^{*}\bigr)^{*p}
 *\bigl(\log_{f_2}^{*}\bigr)^{*(r-p)}\\*
 &=\sum_{p,q\geq0}\frac1{p!\,q!}
 \bigl(\log_{f_1}^{*}\bigr)^{*p}
 *\bigl(\log_{f_2}^{*}\bigr)^{*q}\\*
 &\overset{\eqref{eq:convolution-exponential}}{=}
 \exp_{\log_{f_1}^{*}}^{*}*\exp_{\log_{f_2}^{*}}^{*}
 \overset{\eqref{eq:convolution-exp-log}}{=}f_1*f_2,
\end{align*}
where all sums are finite on each homogeneous component by
\eqref{eq:convolution-finiteness}. Consequently,
\begin{equation}\mlabel{eq:convolution-log-product}
 \log_{f_1*f_2}^{*}
 =\log_{\exp_{\log_{f_1}^{*}+\log_{f_2}^{*}}^{*}}^{*}
 \overset{\eqref{eq:convolution-exp-log}}{=}
 \log_{f_1}^{*}+\log_{f_2}^{*}.
\end{equation}

\item  
Let $\varphi:\mathscr B\longrightarrow\mathscr C$ be a unital $\kk$-algebra homomorphism. Then $\varphi\circ(u_{\mathscr B}\varepsilon)=u_{\mathscr C}\varepsilon$ and
\[
 \varphi\circ(f_1*f_2)
 \overset{\eqref{eq:convolution-product}}{=}
 (\varphi\circ f_1)*(\varphi\circ f_2),
 \quad\forall\,f_1,f_2\in\operatorname{Hom}(\HH,\mathscr B).
\]
Hence, for $f\in\operatorname{Hom}(\HH,\mathscr B)$ with $f(\one)=1_{\mathscr B}$,
\begin{align}
 \varphi\circ\log_f^{*}
 &\overset{\eqref{eq:convolution-logarithm}}{=}
 \sum_{r\geq1}\frac{(-1)^{r-1}}r\,
 \varphi\circ(f-u_{\mathscr B}\varepsilon)^{*r}
 \nonumber\\*
 &\overset{\eqref{eq:convolution-product}}{=}
 \sum_{r\geq1}\frac{(-1)^{r-1}}r
 (\varphi\circ f-u_{\mathscr C}\varepsilon)^{*r}
 \overset{\eqref{eq:convolution-logarithm}}{=}
 \log_{\varphi\circ f}^{*}.
 \mlabel{eq:convolution-log-composition}
\end{align}
\end{enumerate}
\end{remark}

We now show that $\pi$ is a projection onto $P(\HH)$ and obtain
primitive generators of $\HH$.

\begin{prop}\mlabel{prop:comm-projection}
The map $\pi$ in \eqref{eq:projection-logarithm} has the following properties.

\begin{enumerate}
\item\mlabel{item:primitive-projection}
$\pi:\HH\longrightarrow P(\HH)$ is a projection, and
\begin{equation}\mlabel{eq:comm-primitive}
 \pi(\tau)=
 \sum_{\mathcal L_\tau}
 (-1)^{|\mathcal L_\tau|-1}\,(|\mathcal L_\tau|-1)!\,
 \prod_{J\in\mathcal L_\tau}\tau|_J,
 \quad\forall\,\tau\in\TT_\lambda,
\end{equation}
where $\mathcal L_\tau$ runs over the admissible unordered
partitions of $L(\tau)$.

\item\mlabel{item:primitive-generators}
The elements $\pi(\tau)$, $\tau\in\TT_\lambda$,
form a linear basis of $P(\HH)$ and freely generate $\HH$ as a
commutative algebra.
\end{enumerate}
\end{prop}

\begin{proof}
\textup{(\ref{item:primitive-projection})}
By Lemma~\ref{lem:coproduct-algebra}, the coproduct
$\Delta_\lambda:\HH\longrightarrow\HH\otimes\HH$ in
\eqref{eq:coproduct} and the counit
$\varepsilon:\HH\longrightarrow\kk$ in \eqref{eq:counit}
are unital algebra homomorphisms.
Define the unital algebra homomorphisms
\begin{equation}\mlabel{eq:tensor-inclusions}
\begin{aligned}
 \iota_1&:\HH\longrightarrow\HH\otimes\HH,\quad
 h\longmapsto h\otimes\one,\\
 \iota_2&:\HH\longrightarrow\HH\otimes\HH,\quad
 h\longmapsto\one\otimes h.
\end{aligned}
\end{equation}
By the cocommutativity in Lemma~\ref{lem:coproduct-algebra},
\begin{equation}\mlabel{eq:tensor-convolution}
 \iota_1*\iota_2
 \overset{\eqref{eq:convolution-product}}{=}
 \Lambda_{\HH\otimes\HH}\circ(\iota_1\otimes\iota_2)
 \circ\Delta_\lambda
 \overset{\eqref{eq:tensor-inclusions}}{=}
 \Delta_\lambda
 =\iota_2*\iota_1.
\end{equation}
Thus
\begin{align*}
 \Delta_\lambda\circ\pi
 &\overset{\eqref{eq:projection-logarithm}}{=}
 \Delta_\lambda\circ\log_{\id}^{*}
 \overset{\eqref{eq:convolution-log-composition}}{=}
 \log_{\Delta_\lambda}^{*}\\
 &\overset{\eqref{eq:tensor-convolution}}{=}
 \log_{\iota_1*\iota_2}^{*}
 \overset{\eqref{eq:convolution-log-product}}{=}
 \log_{\iota_1}^{*}+\log_{\iota_2}^{*}\\
 &\overset{\eqref{eq:convolution-log-composition}}{=}
 \iota_1\circ\log_{\id}^{*}+\iota_2\circ\log_{\id}^{*}\\*
 &\overset{\eqref{eq:projection-logarithm}}{=}
 \iota_1\circ\pi+\iota_2\circ\pi.
\end{align*}
Also,
\[
 \varepsilon\circ\pi
 \overset{\eqref{eq:convolution-log-composition}}{=}
 \log_\varepsilon^{*}
 \overset{\eqref{eq:convolution-logarithm}}{=}0,
\]
since $\varepsilon$ is the convolution unit in
$\operatorname{Hom}(\HH,\kk)$.
Hence \eqref{eq:reduced-coproduct} gives
$\bd_\lambda\circ\pi=0$, so $\pi(\HH)\subseteq P(\HH)$.

For $p\in P(\HH)$, the identities $\varepsilon(p)=0$ and
$\bd_\lambda(p)=0$ give
\begin{align*}
 (\id-u_{\HH}\varepsilon)^{*r}(p)
 &\overset{\eqref{eq:convolution-product},\,\eqref{eq:reduced-coproduct}}{=}
 \bigl(\Lambda^{r-1}\circ\bd_\lambda^{r-1}\bigr)(p)
 =\begin{cases}
 p,&r=1,\\
 0,&r\geq2,
 \end{cases}
 \quad\forall\,r\geq1,\\*
 \pi(p)
 &\overset{\eqref{eq:convolution-logarithm}}{=}p,\quad
 \pi(\HH)=P(\HH),\quad \pi^2=\pi.
\end{align*}
Evaluating $\pi$ on $\tau\in\TT_\lambda$ gives
\begin{align*}
 \pi(\tau)
 &\overset{\eqref{eq:convolution-logarithm}}{=}
 \sum_{r\geq1}\frac{(-1)^{r-1}}r
 (\id-u_{\HH}\varepsilon)^{*r}(\tau)\\
 &\overset{\eqref{eq:convolution-product},\,\eqref{eq:reduced-coproduct}}{=}
 \sum_{r\geq1}\frac{(-1)^{r-1}}r
 \bigl(\Lambda^{r-1}\circ\bd_\lambda^{r-1}\bigr)(\tau)\\
 &\overset{\eqref{eq:iterate-formula}}{=}
 \sum_{r=1}^{\mathcal N_\lambda(\tau)}
 \frac{(-1)^{r-1}}r
 \sum_{(L_1,\ldots,L_r)\in\mathcal P_r^\lambda(\tau)}
 \prod_{i=1}^r\tau|_{L_i}\\
 &=\sum_{r=1}^{\mathcal N_\lambda(\tau)}
 \frac{(-1)^{r-1}}r\,r!
 \sum_{\substack{\mathcal L_\tau\text{ admissible}\\
                 |\mathcal L_\tau|=r}}
 \prod_{J\in\mathcal L_\tau}\tau|_J\\*
 &=\sum_{\mathcal L_\tau}
 (-1)^{|\mathcal L_\tau|-1}\,(|\mathcal L_\tau|-1)!\,
 \prod_{J\in\mathcal L_\tau}\tau|_J.
\end{align*}
The fourth equality groups the $r!$ orders of each unordered
$r$-block partition, which give equal products by commutativity.

We prove by induction on $n\geq2$ that the elements $\pi(\tau)$ with
$|L(\tau)|\leq n$ freely generate $\kk[\tau\mid |L(\tau)|\leq n]$.
For the initial step $n=2$,
\[
 \pi(\tau)\overset{\eqref{eq:comm-primitive}}{=}\tau,
 \quad\forall\,\tau\in\TT_\lambda,\ |L(\tau)|=2.
\]
For the inductive step, let $n\geq3$ and assume the assertion for $n-1$.
For $\tau\in\TT_\lambda$ with $|L(\tau)|=n$ and an admissible
partition $\mathcal L_\tau$ with $|\mathcal L_\tau|\geq2$,
Definition~\ref{def:leaf-partitions} gives $|K|\geq2$ for every
$K\in\mathcal L_\tau$. Hence
\[
 |L(\tau|_J)|
 \overset{\eqref{eq:restriction-transitive}}{=}|J|
 =n-\sum_{\substack{K\in\mathcal L_\tau\\K\neq J}}|K|
 \leq n-2,\quad\forall\,J\in\mathcal L_\tau,
\]
and therefore
\begin{align*}
 \pi(\tau)-\tau
 &\overset{\eqref{eq:comm-primitive}}{=}
 \sum_{\substack{\mathcal L_\tau\text{ admissible}\\
                  |\mathcal L_\tau|\geq2}}
 (-1)^{|\mathcal L_\tau|-1}(|\mathcal L_\tau|-1)!
 \prod_{J\in\mathcal L_\tau}\tau|_J\\*
 &\in\kk[\tau'\mid |L(\tau')|<n].
\end{align*}
Over $\kk[\tau'\mid |L(\tau')|<n]$, the algebra substitutions
\[
 \tau\longmapsto\pi(\tau),\quad
 \tau\longmapsto2\tau-\pi(\tau),
 \quad\forall\,\tau\in\TT_\lambda,\ |L(\tau)|=n,
\]
are mutually inverse. Thus, as polynomial algebras,
\begin{align*}
 \kk[\tau\mid |L(\tau)|\leq n]
 &=\kk[\tau'\mid |L(\tau')|<n][\tau\mid |L(\tau)|=n]\\
 &=\kk[\tau'\mid |L(\tau')|<n][\pi(\tau)\mid |L(\tau)|=n]\\
 &=\kk[\pi(\tau')\mid |L(\tau')|<n][\pi(\tau)\mid |L(\tau)|=n]
 \quad\text{(by the inductive hypothesis)}\\*
 &=\kk[\pi(\tau)\mid |L(\tau)|\leq n].
\end{align*}
Taking the union over $n\geq2$ proves free generation of $\HH$,
and hence the linear independence of the elements $\pi(\tau)$.

Let $p\in P(\HH)$ and write $p=\sum_{r\geq0}p_r$, with $p_r$ homogeneous
of polynomial degree $r$ in the generators $\pi(\tau)$.
By Lemma~\ref{lem:coproduct-algebra} and commutativity of $\HH$,
$\Lambda\circ\Delta_\lambda$ is an algebra homomorphism. Hence
\begin{align*}
 (\Lambda\circ\Delta_\lambda)(\pi(\tau))
 &\overset{\textup{(\ref{item:primitive-projection})}}{=}
 \Lambda\bigl(\pi(\tau)\otimes\one+\one\otimes\pi(\tau)\bigr)
 \overset{\eqref{eq:target-algebra-maps}}{=}2\pi(\tau),\\
 \sum_{r\geq0}2^rp_r
 &=(\Lambda\circ\Delta_\lambda)(p)
 =2p
 =\sum_{r\geq0}2p_r.
\end{align*}
Comparing homogeneous components gives
\[
 (2^r-2)p_r=0,\quad\forall\,r\geq0
 \quad\overset{\operatorname{char}\kk=0}{\Longrightarrow}\quad
 p_r=0,\quad\forall\,r\geq0,\ r\neq1.
\]
Thus $p=p_1\in\kk\{\pi(\tau)\mid\tau\in\TT_\lambda\}$.
Together with \textup{(\ref{item:primitive-projection})}, this gives
\[
 P(\HH)=\kk\{\pi(\tau)\mid\tau\in\TT_\lambda\}.\qedhere
\]
\end{proof}

\begin{exam}\mlabel{ex:primitive-corolla}
Let $\Omega=\{a\}$ and $\lambda=\lambda_{\rm red}$. Then
\[
 \pi\left(\rftree[.65]{cor4}\right)
 \overset{\eqref{eq:comm-primitive}}{=}
 \rftree[.65]{cor4}
 -3\,\rftree[.65]{cor2}\;\rftree[.65]{cor2},\quad
 \pi\left(\rftree[.65]{source6}\right)
 \overset{\eqref{eq:comm-primitive}}{=}
 \rftree[.65]{source6}
 -6\,\rftree[.65]{u}\;\rftree[.65]{u}.
\]
\end{exam}

\begin{remark}\mlabel{rem:partition-coefficients}
The coefficients in \eqref{eq:comm-primitive} are the M\"obius
coefficients occurring in moment--cumulant inversion~\mcite{Speed1983}.
For an admissible partition $\mathcal L_\tau$,
Lemma~\ref{lem:union} identifies the refinement interval
$[\mathcal L_\tau,\{L(\tau)\}]$ with the partition lattice on
its blocks, whose M\"obius value is
$(-1)^{|\mathcal L_\tau|-1}(|\mathcal L_\tau|-1)!$
~\mcite{Rota1964,Stanley2012}.
\end{remark}

As a consequence of the preceding proposition, we obtain the
following inversion formula.

\begin{corollary}\mlabel{cor:inverse-projection}
We have
\begin{equation}\mlabel{eq:tree-moment-inversion}
 \tau=\sum_{\mathcal L_\tau}
       \prod_{J\in\mathcal L_\tau}\pi(\tau|_J),
 \quad\forall\,\tau\in\TT_\lambda,
\end{equation}
where $\mathcal L_\tau$ runs over the admissible unordered
partitions of $L(\tau)$.
\end{corollary}

\begin{proof}
By \eqref{eq:counit} and \eqref{eq:projection-exponential},
$\varepsilon(\tau)=0$ and $\pi(\one)=0$. Hence
\begin{align*}
 \tau
 &\overset{\eqref{eq:projection-exponential}}{=}
 \exp_\pi^{*}(\tau)\\
 &\overset{\eqref{eq:convolution-exponential}}{=}
 (u_{\HH}\varepsilon)(\tau)
 +\sum_{r\geq1}\frac1{r!}\pi^{*r}(\tau)
 =\sum_{r\geq1}\frac1{r!}\pi^{*r}(\tau)\\
 &\overset{\eqref{eq:convolution-product},\,\eqref{eq:reduced-coproduct}}{=}
 \sum_{r\geq1}\frac1{r!}
 \bigl(\Lambda^{r-1}\circ\pi^{\otimes r}
       \circ\bd_\lambda^{r-1}\bigr)(\tau)\\
 &\overset{\eqref{eq:iterate-formula}}{=}
 \sum_{r=1}^{\mathcal N_\lambda(\tau)}\frac1{r!}
 \sum_{(L_1,\ldots,L_r)\in\mathcal P_r^\lambda(\tau)}
 \prod_{i=1}^r\pi(\tau|_{L_i})\\*
 &=\sum_{\mathcal L_\tau}
   \prod_{J\in\mathcal L_\tau}\pi(\tau|_J).
\end{align*}
Each unordered $r$-block partition has $r!$ orderings,
which give equal products by commutativity.
\end{proof}
 
\section{Nested cumulants and primitive elements}\mlabel{sec:cumulants}
In this section,  we recover nested cumulants~\mcite{Burchardt2020}
by using the primitive elements $p_\tau$ of the Hopf algebra
constructed in Theorem~\ref{thm:bounds}.
Under approximate factorization, we give an upper bound for the
degree of the image of each of these primitive elements and
characterize when the bound is attained.

Let $\mathcal A$ be a $\kk$-vector space equipped with two
commutative unital $\kk$-algebra structures
$(\mathcal A,\cdot,1)$ and $(\mathcal A,\star,1)$.
Recall that, for each $m\geq1$, the \textbf{conditional cumulant
of order $m$} associated with the identity map
\[
 \id:(\mathcal A,\star,1)\longrightarrow(\mathcal A,\cdot,1),
 \quad a\longmapsto a,
\]
is the symmetric $\kk$-multilinear map
\[
 \kappa_m:\mathcal A^m\longrightarrow\mathcal A,\quad
 (a_1,\ldots,a_m)\longmapsto\kappa_m(a_1,\ldots,a_m),
\]
determined by the following moment--cumulant relation~\mcite{Burchardt2020}:
\begin{equation}\mlabel{eq:two-products-cumulants}
 a_1\star\cdots\star a_m
 =\sum_{\mathcal L_{[m]}\in\mathcal P_m}
   \prod_{J\in\mathcal L_{[m]}}\kappa_{|J|}(a_j:j\in J),
 \quad\forall\,m\geq1.
\end{equation}
Here $a_1,\ldots,a_m\in\mathcal A$ and $\mathcal P_m$ is the set of partitions of $[m]$. Isolating $\mathcal L_{[m]}=\{[m]\}$ gives, for $m\geq2$,
\begin{align*}
 \kappa_m(a_1,\ldots,a_m)
 &\overset{\eqref{eq:two-products-cumulants}}{=}
 a_1\star\cdots\star a_m
 -\sum_{\substack{\mathcal L_{[m]}\in\mathcal P_m\\|\mathcal L_{[m]}|\geq2}}
   \prod_{J\in\mathcal L_{[m]}}\kappa_{|J|}(a_j:j\in J).
\end{align*}
Since $\kappa_1=\id$, \eqref{eq:two-products-cumulants} gives
\begin{align*}
 \kappa_2(a_1,a_2)&=a_1\star a_2-a_1\cdot a_2,\\*
 \kappa_3(a_1,a_2,a_3)
 &=a_1\star a_2\star a_3-a_1\cdot a_2\cdot a_3
 -\kappa_2(a_1,a_2)\cdot a_3-\kappa_2(a_1,a_3)\cdot a_2
 -\kappa_2(a_2,a_3)\cdot a_1.
\end{align*}

We recall from Burchardt~\mcite{Burchardt2020}
that the nested cumulant of a reduced tree is obtained by iterating
the conditional cumulants $\kappa_m$ at its internal vertices.
Let $\tau\in\TT_{\lambda_{\rm red}}$ have subtrees
$\tau_1,\ldots,\tau_k$ rooted at the internal children of its root
and root-attached leaves $\ell_1,\ldots,\ell_{|\mM(r)|}$
with label multiset $\mM(r)$. The \textbf{nested cumulant}
$\kappa_\tau$ associated with $\tau$ is the multilinear map
defined recursively on the number of internal vertices by
\begin{equation}\mlabel{eq:nested-tree}
 \kappa_\tau:\mathcal A^{L(\tau)}\longrightarrow\mathcal A,\quad
 (a_\ell)_{\ell\in L(\tau)}\longmapsto
\kappa_{k+|\mM(r)|}\Bigl(
   \bigl(\kappa_{\tau_i}(a_\ell:\ell\in L(\tau_i))\bigr)_{i=1}^k,
   a_{\ell_1},\ldots,a_{\ell_{|\mM(r)|}}\Bigr).
\end{equation}
Symmetry of the maps $\kappa_m$ makes \eqref{eq:nested-tree} independent of the ordering of the children. We illustrate \eqref{eq:nested-tree} with the following four reduced trees:
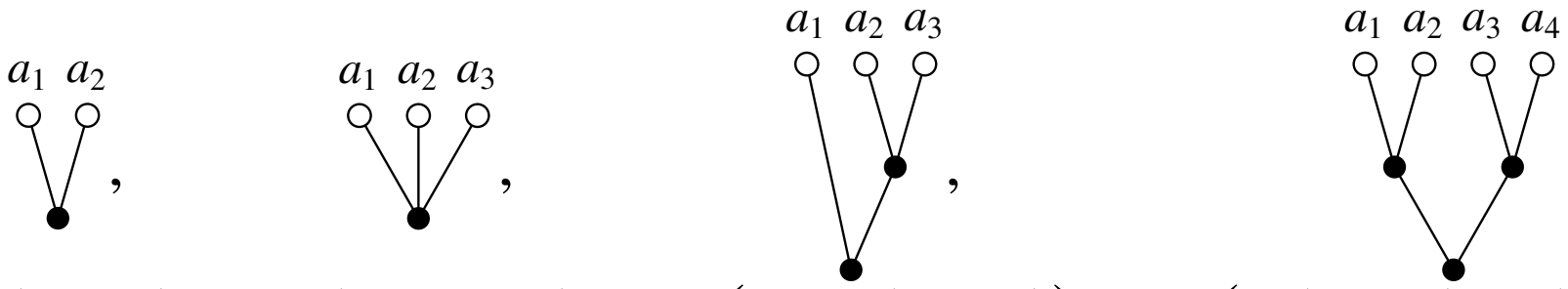
\begin{center}
\setlength{\tabcolsep}{9pt}
\begin{tabular}{@{}cccc@{}}
 $\rfcumulantcor{2}$\raisebox{-1ex}{,} & $\rfcumulantcor{3}$\raisebox{-1ex}{,}
 & $\rfcumulantnested$\raisebox{-1ex}{,} & $\rfcumulantbinary$\\[4pt]
 $\kappa_2(a_1,a_2)$ & $\kappa_3(a_1,a_2,a_3)$
 & $\kappa_2\bigl(a_1,\kappa_2(a_2,a_3)\bigr)$
 & $\kappa_2\bigl(\kappa_2(a_1,a_2),\kappa_2(a_3,a_4)\bigr)$
\end{tabular}
\end{center}

To evaluate primitive generators, we assign an element of $\mathcal A$ to each external-leaf label and write $a_\ell$ for its value at $\ell$. Since
$\HH=\kk[\TT_\lambda]$ is the free commutative $\kk$-algebra
generated by $\TT_\lambda$, the assignment
$\tau\mapsto\kappa_\tau(a_\ell:\ell\in L(\tau))$ extends uniquely
to the unital algebra homomorphism
\begin{equation}\mlabel{eq:nested-evaluation}
 \Phi_\kappa:\HH\longrightarrow(\mathcal A,\star),\quad
 \tau_1\cdots\tau_k\longmapsto
 \mathop{\star}_{i=1}^k\kappa_{\tau_i}(a_\ell:\ell\in L(\tau_i)).
\end{equation}
Here $k\geq0$, $\tau_i\in\TT_\lambda$, and the empty $\star$-product is $1$.
The block products in \eqref{eq:two-products-cumulants} use $\cdot$.

We now give an algebraic interpretation of nested cumulants in terms of the primitive generators of $\HH$.
\begin{theorem}\mlabel{thm:nested-projection}
Write $p_\tau:=\pi(\tau)$ for $\tau\in\TT_\lambda$. Then
\begin{enumerate}
\item\mlabel{item:nested-projection}
\begin{equation}\mlabel{eq:projected-nested}
 \Phi_\kappa(p_\tau)=
 \sum_{\mathcal L_\tau\text{ admissible}}
 (-1)^{|\mathcal L_\tau|-1}\,(|\mathcal L_\tau|-1)!\,
 \mathop{\star}_{J\in\mathcal L_\tau}\kappa_{\tau|_J}(a_\ell:\ell\in J).
\end{equation}
\item\mlabel{item:nested-inversion} Conversely,
\begin{equation}\mlabel{eq:nested-inversion}
 \kappa_\tau(a_\ell:\ell\in L(\tau))=
 \sum_{\mathcal L_\tau\text{ admissible}}
 \mathop{\star}_{J\in\mathcal L_\tau}\Phi_\kappa(p_{\tau|_J}).
\end{equation}
\end{enumerate}
Here $\mathcal L_\tau$ runs over admissible unordered partitions of
$L(\tau)$.
\end{theorem}

\begin{proof}
\textup{(\ref{item:nested-projection})} By linearity and multiplicativity of $\Phi_\kappa$, we have
\begin{align*}
 \Phi_\kappa(p_\tau)
 &\overset{\eqref{eq:comm-primitive}}{=}
 \Phi_\kappa\Bigl(
 \sum_{\mathcal L_\tau\text{ admissible}}
 (-1)^{|\mathcal L_\tau|-1}(|\mathcal L_\tau|-1)!
 \prod_{J\in\mathcal L_\tau}\tau|_J
 \Bigr)\\
 &=
 \sum_{\mathcal L_\tau\text{ admissible}}
 (-1)^{|\mathcal L_\tau|-1}(|\mathcal L_\tau|-1)!
 \Phi_\kappa\Bigl(\prod_{J\in\mathcal L_\tau}\tau|_J\Bigr)\\
 &\overset{\eqref{eq:nested-evaluation}}{=}
 \sum_{\mathcal L_\tau\text{ admissible}}
 (-1)^{|\mathcal L_\tau|-1}(|\mathcal L_\tau|-1)!
 \mathop{\star}_{J\in\mathcal L_\tau}
 \kappa_{\tau|_J}(a_\ell:\ell\in J).
\end{align*}

 For the inverse expansion, we obtain
\begin{align*}
 \kappa_\tau(a_\ell:\ell\in L(\tau))
 &\overset{\eqref{eq:nested-evaluation}}{=}
 \Phi_\kappa(\tau)\\
 &\overset{\eqref{eq:tree-moment-inversion}}{=}
 \Phi_\kappa\Bigl(
 \sum_{\mathcal L_\tau\text{ admissible}}
 \prod_{J\in\mathcal L_\tau}p_{\tau|_J}
 \Bigr)\\
 &=
 \sum_{\mathcal L_\tau\text{ admissible}}
 \Phi_\kappa\Bigl(\prod_{J\in\mathcal L_\tau}p_{\tau|_J}\Bigr)\\
 &\overset{\eqref{eq:nested-evaluation}}{=}
 \sum_{\mathcal L_\tau\text{ admissible}}
 \mathop{\star}_{J\in\mathcal L_\tau}
 \Phi_\kappa(p_{\tau|_J}).\qedhere
\end{align*}
\end{proof}

Isolating $\mathcal L_\tau=\{L(\tau)\}$ gives the recursion
\begin{align*}
 \Phi_\kappa(p_\tau)
 &\overset{\eqref{eq:nested-inversion}}{=}
 \kappa_\tau(a_\ell:\ell\in L(\tau))
 -\sum_{\substack{\mathcal L_\tau\text{ admissible}\\|\mathcal L_\tau|\geq2}}
   \mathop{\star}_{J\in\mathcal L_\tau}\Phi_\kappa(p_{\tau|_J}).
\end{align*}

To obtain degree estimates for $\Phi_\kappa(p_\tau)$, equip $\mathcal A$ with an increasing exhaustive filtration
$(F_d\mathcal A)_{d\geq0}$, with $F_d\mathcal A:=0$ for $d<0$ and
$1\in F_0\mathcal A$, such that
\begin{equation}\mlabel{eq:filtration-products}
 F_i\mathcal A\cdot F_j\mathcal A\subseteq F_{i+j}\mathcal A,
 \quad F_i\mathcal A\star F_j\mathcal A\subseteq F_{i+j}\mathcal A,
 \quad\forall\,i,j\geq0.
\end{equation}
The \textbf{filtered degree} is defined by
\begin{equation}\mlabel{eq:filtered-degree}
 \deg0:=-\infty,\quad
 \deg a:=\min\{d\geq0\mid a\in F_d\mathcal A\},
 \quad\forall\,a\in\mathcal A\setminus\{0\}.
\end{equation}
Since each $F_d\mathcal A$ is a vector subspace,
\begin{equation}\mlabel{eq:filtered-degree-sum}
 \deg\Bigl(\sum_{i=1}^m c_i a_i\Bigr)\leq\max_{1\leq i\leq m}\deg a_i,
 \quad\forall\,c_i\in\kk,\ a_i\in\mathcal A,\ m\geq1.
\end{equation}
Equation~\eqref{eq:filtered-degree} also gives
\begin{equation}\mlabel{eq:filtered-leading-degree}
 \deg(ca+b)=\deg a,
 \quad\forall\,c\in\kk\setminus\{0\},\ a,b\in\mathcal A,
 \ \deg b<\deg a.
\end{equation}

We recall Burchardt's approximate factorization property in the following definition.

\begin{defn}~\mcite{Burchardt2020}\mlabel{def:filtered-factorization}
The unital linear map $\id:(\mathcal A,\star,1)\to(\mathcal A,\cdot,1)$ has the
\textbf{approximate factorization property}\footnote{This hypothesis holds in the algebra of $\alpha$-polynomial functions on Young diagrams, with $\star$ the disjoint product on Jack characters and $\cdot$ pointwise multiplication, equipped with its standard filtration~\mcite[Theorem~2.3]{Sniady2019}. It is used to prove Gaussian fluctuations for Jack-deformed random Young diagrams~\mcite{DolegaSniady2019}. Earlier results on Gaussian fluctuations of Young diagrams concern
representations of symmetric groups~\mcite{Sniady2006} and
Jack--Plancherel measures~\mcite{DolegaFeray2016}.} with respect to the
common filtration if
\begin{equation}\mlabel{eq:filtered-factorization}
 \deg\kappa_m(a_1,\ldots,a_m)
 \leq\sum_{i=1}^m\deg a_i-2(m-1),
 \quad\forall\,a_1,\ldots,a_m\in\mathcal A,\ m\geq2.
\end{equation}
\end{defn}

For the degree estimates below, we also assume the approximate factorization property \eqref{eq:filtered-factorization}.
Let $\mathcal F=\tau_1\cdots\tau_m$ be a reduced forest with $m\geq1$. The component estimates of~\mcite[Observation~1.17]{Burchardt2020}, together with \eqref{eq:filtration-products} for $\cdot$, give
\begin{equation}\mlabel{eq:forest-degree}
 \deg\Bigl(\prod_{i=1}^m
 \kappa_{\tau_i}(a_\ell:\ell\in L(\tau_i))\Bigr)
 \leq\sum_{\ell\in L(\mathcal F)}\deg a_\ell
       -2\bigl(|L(\mathcal F)|-m\bigr).
\end{equation}
Taking $m=1$ in \eqref{eq:forest-degree}, we obtain the following single-tree bound.

\begin{lemma}~{\rm \mcite{Burchardt2020}} \mlabel{lem:nested-degree}
Condition \eqref{eq:filtered-factorization} gives the degree bound
\begin{equation}\mlabel{eq:nested-degree}
 \deg\kappa_\tau(a_\ell:\ell\in L(\tau))
 \leq\sum_{\ell\in L(\tau)}\deg a_\ell
       -2\bigl(|L(\tau)|-1\bigr),
 \quad\forall\,\tau\in\TT_{\lambda_{\rm red}}.
\end{equation}
\end{lemma}

We bound the degree of each primitive element $p_\tau$ after
evaluation by $\Phi_\kappa$ as follows.

\begin{prop}\mlabel{prop:projected-degree}
Under \eqref{eq:filtered-factorization}, we have
\begin{equation}\mlabel{eq:projected-degree}
 \deg\Phi_\kappa(p_\tau)
 \leq\sum_{\ell\in L(\tau)}\deg a_\ell
       -2\bigl(|L(\tau)|-\mathcal N_\lambda(\tau)\bigr),
 \quad\forall\,\tau\in\TT_\lambda.
\end{equation}
\end{prop}
\begin{proof}
When $a_\ell=0$ for some $\ell\in L(\tau)$, multilinearity and \eqref{eq:projected-nested} give $\Phi_\kappa(p_\tau)=0$, so \eqref{eq:projected-degree} follows from \eqref{eq:filtered-degree}. Assume $a_\ell\neq0$ for every $\ell\in L(\tau)$. All maxima below range over the finite nonempty set of admissible partitions of $L(\tau)$. Definition~\ref{def:leaf-partitions} and \eqref{eq:restriction-transitive} give $\tau|_J\in\TT_{\lambda_{\rm red}}$ and $L(\tau|_J)=J$ for every $J\in\mathcal L_\tau$. Since $L(\tau)=\bigsqcup_{J\in\mathcal L_\tau}J$, we have
\begin{equation}\mlabel{eq:partition-degree-sums}
 \sum_{J\in\mathcal L_\tau}\sum_{\ell\in J}\deg a_\ell
 =\sum_{\ell\in L(\tau)}\deg a_\ell,
 \quad
 \sum_{J\in\mathcal L_\tau}|J|=|L(\tau)|.
\end{equation}
Consequently,
\begin{align*}
 \deg\Phi_\kappa(p_\tau)
 &\overset{\eqref{eq:projected-nested}}{=}
 \deg\Biggl(
 \sum_{\mathcal L_\tau\text{ admissible}}
 (-1)^{|\mathcal L_\tau|-1}(|\mathcal L_\tau|-1)!
 \mathop{\star}_{J\in\mathcal L_\tau}
 \kappa_{\tau|_J}(a_\ell:\ell\in J)\Biggr)\\
 &\overset{\eqref{eq:filtered-degree-sum}}{\leq}\max_{\mathcal L_\tau}
 \deg\Bigl(\mathop{\star}_{J\in\mathcal L_\tau}
 \kappa_{\tau|_J}(a_\ell:\ell\in J)\Bigr)\\
 &\overset{\eqref{eq:filtration-products}}{\leq}
 \max_{\mathcal L_\tau}
 \sum_{J\in\mathcal L_\tau}
 \deg\kappa_{\tau|_J}(a_\ell:\ell\in J)\\
 &\overset{\eqref{eq:nested-degree}}{\leq}
 \max_{\mathcal L_\tau}
 \sum_{J\in\mathcal L_\tau}
 \Bigl(\sum_{\ell\in J}\deg a_\ell-2(|J|-1)\Bigr)\\
 &\overset{\eqref{eq:partition-degree-sums}}{=}\max_{\mathcal L_\tau}
 \Bigl\{\sum_{\ell\in L(\tau)}\deg a_\ell
 -2\bigl(|L(\tau)|-|\mathcal L_\tau|\bigr)\Bigr\}
 \\*
 &\overset{\eqref{eq:partition-length}}{=}
 \sum_{\ell\in L(\tau)}\deg a_\ell
 -2\bigl(|L(\tau)|-\mathcal N_\lambda(\tau)\bigr).
 \qedhere
\end{align*}
\end{proof}

We now use \eqref{eq:projected-nested} to characterize equality in \eqref{eq:projected-degree}.

\begin{corollary}\mlabel{cor:primitive-leading-degree}
Let $\tau\in\TT_\lambda$
with $a_\ell\neq0$ for every $\ell\in L(\tau)$. Equality holds in \eqref{eq:projected-degree} if and only if
\begin{equation}\mlabel{eq:projected-leading-degree}
\begin{aligned}
 \deg\Biggl(
 \sum_{\substack{\mathcal L_\tau\text{ admissible}\\
                  |\mathcal L_\tau|=\mathcal N_\lambda(\tau)}}
 \mathop{\star}_{J\in\mathcal L_\tau}
 \kappa_{\tau|_J}(a_\ell:\ell\in J)\Biggr)
 =\sum_{\ell\in L(\tau)}\deg a_\ell
       -2\bigl(|L(\tau)|-\mathcal N_\lambda(\tau)\bigr),
\end{aligned}
\end{equation}
that is,
\begin{equation}\mlabel{eq:leading-coproduct-criterion}
 \Phi_\kappa\Bigl(
 \bigl(\Lambda^{\mathcal N_\lambda(\tau)-1}
 \circ\bd_\lambda^{\mathcal N_\lambda(\tau)-1}\bigr)(\tau)\Bigr)
 \notin
 F_{\sum_{\ell\in L(\tau)}\deg a_\ell
       -2(|L(\tau)|-\mathcal N_\lambda(\tau))-1}\mathcal A.
\end{equation}
\end{corollary}

\begin{proof}
Let $\mathcal L_\tau$ be admissible with $|\mathcal L_\tau|=\mathcal N_\lambda(\tau)$, and fix $J\in\mathcal L_\tau$. Any admissible partition $\mathcal L_{\tau|_J}$ of $J$ satisfies
\[
 (\tau|_J)|_{J'}\overset{\eqref{eq:restriction-transitive}}{=}\tau|_{J'},
 \quad\forall\,J'\in\mathcal L_{\tau|_J}.
\]
Thus $(\mathcal L_\tau\setminus\{J\})\cup\mathcal L_{\tau|_J}$ is admissible, and
\begin{align*}
 \mathcal N_\lambda(\tau)
 \overset{\eqref{eq:partition-length}}{\geq}
 \bigl|(\mathcal L_\tau\setminus\{J\})\cup\mathcal L_{\tau|_J}\bigr|
 =\mathcal N_\lambda(\tau)-1+|\mathcal L_{\tau|_J}|.
\end{align*}
Hence $|\mathcal L_{\tau|_J}|=1$, and
\begin{equation}\mlabel{eq:maximum-block-primitive}
 \mathcal N_\lambda(\tau|_J)=1
 \overset{\eqref{eq:exact-depth}}{\Longrightarrow}
 \bd_\lambda(\tau|_J)=0,
 \quad
 p_{\tau|_J}\overset{\eqref{eq:comm-primitive}}{=}\tau|_J.
\end{equation}
We separate the terms according to the block number:
\begin{align*}
 \Phi_\kappa(p_\tau)
 &\overset{\eqref{eq:projected-nested}}{=}
 (-1)^{\mathcal N_\lambda(\tau)-1}(\mathcal N_\lambda(\tau)-1)!
 \sum_{\substack{\mathcal L_\tau\text{ admissible}\\
                  |\mathcal L_\tau|=\mathcal N_\lambda(\tau)}}
 \mathop{\star}_{J\in\mathcal L_\tau}
 \kappa_{\tau|_J}(a_\ell:\ell\in J)\\*
 &\quad{}+\sum_{\substack{\mathcal L_\tau\text{ admissible}\\
                  |\mathcal L_\tau|<\mathcal N_\lambda(\tau)}}
 (-1)^{|\mathcal L_\tau|-1}(|\mathcal L_\tau|-1)!
 \mathop{\star}_{J\in\mathcal L_\tau}
 \kappa_{\tau|_J}(a_\ell:\ell\in J).
\end{align*}
When $|\mathcal L_\tau|<\mathcal N_\lambda(\tau)$, we have
\begin{align*}
 \deg\Bigl(\mathop{\star}_{J\in\mathcal L_\tau}
       \kappa_{\tau|_J}(a_\ell:\ell\in J)\Bigr)
 &\overset{\eqref{eq:filtration-products}}{\leq}
 \sum_{J\in\mathcal L_\tau}
 \deg\kappa_{\tau|_J}(a_\ell:\ell\in J)\\*
 &\overset{\eqref{eq:nested-degree}}{\leq}
 \sum_{J\in\mathcal L_\tau}
 \Bigl(\sum_{\ell\in J}\deg a_\ell-2(|J|-1)\Bigr)\\
 &\overset{\eqref{eq:partition-degree-sums}}{=}\sum_{\ell\in L(\tau)}\deg a_\ell
       -2\bigl(|L(\tau)|-|\mathcal L_\tau|\bigr)
 \\*
 &\leq\sum_{\ell\in L(\tau)}\deg a_\ell
       -2\bigl(|L(\tau)|-\mathcal N_\lambda(\tau)+1\bigr)
 \quad\text{(since }|\mathcal L_\tau|\leq\mathcal N_\lambda(\tau)-1\text{)}.
\end{align*}
By \eqref{eq:filtration-products}, \eqref{eq:nested-degree} and \eqref{eq:filtered-degree-sum}, the sum over $|\mathcal L_\tau|=\mathcal N_\lambda(\tau)$ has degree at most the bound in \eqref{eq:projected-degree}. The sum over $|\mathcal L_\tau|<\mathcal N_\lambda(\tau)$ has degree at least two below that bound and is zero when $\mathcal N_\lambda(\tau)=1$. Since $(-1)^{\mathcal N_\lambda(\tau)-1}(\mathcal N_\lambda(\tau)-1)!\neq0$, equations~\eqref{eq:filtered-degree-sum} and \eqref{eq:filtered-leading-degree} give the equivalence with \eqref{eq:projected-leading-degree}.

We relate the maximum-block sum to the iterated reduced coproduct:
\begin{align*}
 \Phi_\kappa\bigl((\Lambda^{r-1}\circ\bd_\lambda^{r-1})(\tau)\bigr)
 &\overset{\eqref{eq:iterate-formula}}{=}
 \Phi_\kappa\Bigl(
 \sum_{(L_1,\ldots,L_r)\in\mathcal P_r^\lambda(\tau)}
 \prod_{i=1}^r\tau|_{L_i}\Bigr)\\
 &\overset{\eqref{eq:nested-evaluation}}{=}
 \sum_{(L_1,\ldots,L_r)\in\mathcal P_r^\lambda(\tau)}
 \mathop{\star}_{i=1}^r
 \kappa_{\tau|_{L_i}}(a_\ell:\ell\in L_i)\\*
 &=r!
 \sum_{\substack{\mathcal L_\tau\text{ admissible}\\
                  |\mathcal L_\tau|=r}}
 \mathop{\star}_{J\in\mathcal L_\tau}
 \kappa_{\tau|_J}(a_\ell:\ell\in J),
 \quad\forall\,1\leq r\leq\mathcal N_\lambda(\tau).
\end{align*}
Each unordered $r$-block partition has $r!$ orders. Taking $r=\mathcal N_\lambda(\tau)$ and using $\mathcal N_\lambda(\tau)!\neq0$, \eqref{eq:filtered-degree} gives the equivalence between \eqref{eq:projected-leading-degree} and \eqref{eq:leading-coproduct-criterion}.
\end{proof}

To illustrate Corollary~\ref{cor:primitive-leading-degree}, we consider the six-leaf tree in Example~\ref{ex:direct-leaf-coproduct}.

\begin{exam}\mlabel{ex:projected-degree-comparison}
Let $\Omega=\{a\}$ and $\lambda=\lambda_{\rm red}$, where $a\in\mathcal A$ has degree $2$. Assign the value $a$ to every leaf, and let
\[
 \tau_3:=\rftree[.75]{u},\quad
 \tau_6:=\rftree[.75]{source6}.
\]
By \eqref{eq:lower-red}, each admissible block of $\tau_6$ contains a root-attached leaf, since the root has only one internal child, so there are at most two blocks. Example~\ref{ex:direct-leaf-coproduct} gives six unordered two-block partitions, each with both restrictions isomorphic to $\tau_3$. Hence
\[
 \mathcal N_{\rm red}(\tau_6)=2,\quad
 p_{\tau_6}\overset{\eqref{eq:comm-primitive}}{=}\tau_6-6\tau_3^2,
 \quad p_{\tau_3}\overset{\eqref{eq:comm-primitive}}{=}\tau_3.
\]
Thus
\begin{align*}
 \deg\kappa_{\tau_3}(a,a,a)
 &\overset{\eqref{eq:nested-degree}}{\leq}3\cdot2-2(3-1)=2,\\*
 \deg\kappa_{\tau_6}(a,\ldots,a)
 &\overset{\eqref{eq:nested-degree}}{\leq}6\cdot2-2(6-1)=2,\\*
 \deg\Phi_\kappa(p_{\tau_6})
 &\overset{\eqref{eq:projected-degree}}{\leq}6\cdot2-2(6-2)=4.
\end{align*}
To determine when $\deg\Phi_\kappa(p_{\tau_6})=4$, we compare the $\star$- and $\cdot$-products:
\begin{align}
 &\deg\Bigl(\kappa_{\tau_3}(a,a,a)\star\kappa_{\tau_3}(a,a,a)
            -\kappa_{\tau_3}(a,a,a)\cdot\kappa_{\tau_3}(a,a,a)\Bigr)
 \nonumber\\*
 &\quad\overset{\eqref{eq:two-products-cumulants}}{=}
 \deg\kappa_2\bigl(\kappa_{\tau_3}(a,a,a),\kappa_{\tau_3}(a,a,a)\bigr)
 \nonumber\\*
 &\quad\overset{\eqref{eq:filtered-factorization}}{\leq}
 2\deg\kappa_{\tau_3}(a,a,a)-2
 \overset{\eqref{eq:nested-degree}}{\leq}2.
 \mlabel{eq:example-product-difference}
\end{align}
Since $6\neq0$ in $\kk$ and the difference in \eqref{eq:example-product-difference} belongs to $F_2\mathcal A\subseteq F_3\mathcal A$, Corollary~\ref{cor:primitive-leading-degree} gives
\begin{align*}
 \deg\Phi_\kappa(p_{\tau_6})=4
 &\overset{\eqref{eq:projected-leading-degree}}{\Longleftrightarrow}
 \deg\bigl(\kappa_{\tau_3}(a,a,a)\star\kappa_{\tau_3}(a,a,a)\bigr)=4\\*
 &\overset{\eqref{eq:filtered-leading-degree}}{\Longleftrightarrow}
 \deg\bigl(\kappa_{\tau_3}(a,a,a)\cdot\kappa_{\tau_3}(a,a,a)\bigr)=4.
\end{align*}
\end{exam}

\smallskip
\noindent\textbf{Acknowledgments.}\phantomsection
\addcontentsline{toc}{section}{Acknowledgments}
This work is supported by the National Natural Science Foundation of China (12571019), the Natural Science Foundation of Gansu Province (25JRRA644), and the Innovative Fundamental Research Group Project of Gansu Province (23JRRA684).

\noindent
{\bf Declaration of interests. } The authors have no conflicts of interest to disclose.

\noindent
{\bf Data availability. } Data sharing is not applicable as no new data were created or analyzed.



\begin{thebibliography}{99} 
 \bibitem{AguiarBergeronSottile2006}
M. Aguiar, N. Bergeron and F. Sottile,
Combinatorial Hopf algebras and generalized Dehn--Sommerville relations,
Compos. Math., {\bf 142(1)} (2006), 1--30.

\bibitem{AguiarMahajan2010}
M. Aguiar and S. Mahajan,
Monoidal functors, species and Hopf algebras,
CRM Monogr. Ser., {\bf 29}, Amer. Math. Soc.,
Providence, RI, 2010.

\bibitem{BenedettiSagan2017}
C. Benedetti and B. E. Sagan,
Antipodes and involutions,
J. Combin. Theory Ser. A, {\bf 148} (2017), 275--315.

\bibitem{Brillinger1969}
D. R. Brillinger,
The calculation of cumulants via conditioning,
Ann. Inst. Statist. Math., {\bf 21} (1969), 215--218.


\bibitem{BrunedCurryEbrahimiFard2020}
Y. Bruned, C. Curry and K. Ebrahimi-Fard,
Quasi-shuffle algebras and renormalisation of rough differential equations,
Bull. Lond. Math. Soc., {\bf 52(1)} (2020), 43--63.


\bibitem{Burchardt2020}
A. Burchardt,
Algebras with two multiplications and their cumulants,
J. Algebraic Combin., {\bf 52(2)} (2020), 157--186.

\bibitem{CalaqueEbrahimiManchon2011}
D. Calaque, K. Ebrahimi-Fard and D. Manchon,
Two interacting Hopf algebras of trees: a Hopf-algebraic
approach to composition and substitution of B-series,
Adv. in Appl. Math., {\bf 47(2)} (2011), 282--308.

\bibitem{ConnesKreimer1998}
A. Connes and D. Kreimer,
Hopf algebras, renormalization and noncommutative geometry,
Comm. Math. Phys., {\bf 199(1)} (1998), 203--242.

\bibitem{DolegaFeray2016}
M. Do{\l}\k{e}ga and V. F\'eray,
Gaussian fluctuations of Young diagrams and structure
constants of Jack characters,
Duke Math. J., {\bf 165(7)} (2016), 1193--1282.

\bibitem{DolegaSniady2019}
M. Do{\l}\k{e}ga and P. \'Sniady,
Gaussian fluctuations of Jack-deformed random Young diagrams,
Probab. Theory Related Fields, {\bf 174(1--2)} (2019), 133--176.

\bibitem{EbrahimiGraciaBondiaPatras2007}
K. Ebrahimi-Fard, J. M. Gracia-Bond\'ia and F. Patras,
A Lie theoretic approach to renormalization,
Comm. Math. Phys., {\bf 276(2)} (2007), 519--549.

\bibitem{EbrahimiPatras2015}
K. Ebrahimi-Fard and F. Patras,
Cumulants, free cumulants and half-shuffles,
Proc. Roy. Soc. A, {\bf 471(2176)} (2015),
Paper No. 20140843, 18 pp.

\bibitem{EbrahimiPatras2018}
K. Ebrahimi-Fard and F. Patras,
Monotone, free, and boolean cumulants: a shuffle algebra approach,
Adv. Math., {\bf 328} (2018), 112--132.

\bibitem{EbrahimiPatras2019}
K. Ebrahimi-Fard and F. Patras,
Shuffle group laws: applications in free probability,
Proc. Lond. Math. Soc., {\bf 119(3)} (2019), 814--840.

\bibitem{EbrahimiPatrasTapiaZambotti2020}
K. Ebrahimi-Fard, F. Patras, N. Tapia and L. Zambotti,
Hopf-algebraic deformations of products and Wick polynomials,
Int. Math. Res. Not. IMRN, {\bf 2020(24)} (2020), 10064--10099.

\bibitem{Lehner2013}
F. Lehner,
Free nested cumulants and an analogue of a formula of Brillinger,
Probab. Math. Statist., {\bf 33(2)} (2013), 327--339.

\bibitem{LeonovShiryaev1959}
V. P. Leonov and A. N. Shiryaev,
On a method of calculation of semi-invariants,
Theory Probab. Appl., {\bf 4(3)} (1959), 319--329.

\bibitem{McCullagh1987}
P. McCullagh,
Tensor methods in statistics,
Chapman and Hall, London, 1987.

\bibitem{MilnorMoore1965}
J. W. Milnor and J. C. Moore,
On the structure of Hopf algebras,
Ann. of Math., {\bf 81(2)} (1965), 211--264.

\bibitem{NS2006}
A. Nica and R. Speicher,
Lectures on the combinatorics of free probability,
London Math. Soc. Lecture Note Ser., {\bf 335},
Cambridge Univ. Press, Cambridge, 2006.

\bibitem{Patras1993}
F. Patras,
La d\'ecomposition en poids des alg\`ebres de Hopf,
Ann. Inst. Fourier (Grenoble), {\bf 43(4)} (1993), 1067--1087.

\bibitem{Patras1994}
F. Patras,
L'alg\`ebre des descentes d'une big\`ebre gradu\'ee,
J. Algebra, {\bf 170(2)} (1994), 547--566.

\bibitem{Reutenauer1993}
C. Reutenauer,
Free Lie algebras,
London Math. Soc. Monogr. (N.S.), {\bf 7},
Clarendon Press, Oxford, 1993.

\bibitem{Rota1964}
G.-C. Rota,
On the foundations of combinatorial theory. I.
Theory of M\"obius functions,
Z. Wahrscheinlichkeitstheorie Verw. Gebiete,
{\bf 2} (1964), 340--368.

\bibitem{Schmitt1994}
W. R. Schmitt,
Incidence Hopf algebras,
J. Pure Appl. Algebra, {\bf 96(3)} (1994), 299--330.

\bibitem{Sniady2006}
P. \'Sniady,
Gaussian fluctuations of characters of symmetric groups
and of Young diagrams,
Probab. Theory Related Fields, {\bf 136(2)} (2006), 263--297.

\bibitem{Sniady2019}
P. \'Sniady,
Asymptotics of Jack characters,
J. Combin. Theory Ser. A, {\bf 166} (2019), 91--143.

\bibitem{Speed1983}
T. P. Speed,
Cumulants and partition lattices,
Austral. J. Statist., {\bf 25(2)} (1983), 378--388.

\bibitem{Speicher1994}
R. Speicher,
Multiplicative functions on the lattice of non-crossing
partitions and free convolution,
Math. Ann., {\bf 298} (1994), 611--628.

\bibitem{Speicher1997}
R. Speicher,
Free probability theory and non-crossing partitions,
S\'em. Lothar. Combin., {\bf 39} (1997),
Art. B39c, 38 pp.

\bibitem{Stanley2012}
R. P. Stanley,
Enumerative combinatorics, Vol. 1, second edition,
Cambridge Stud. Adv. Math., {\bf 49},
Cambridge Univ. Press, Cambridge, 2012.

\bibitem{Sweedler1969}
M. E. Sweedler,
Hopf algebras,
W. A. Benjamin, New York, 1969.



\bibitem{Takeuchi1971}
M. Takeuchi,
Free Hopf algebras generated by coalgebras,
J. Math. Soc. Japan, {\bf 23(4)} (1971), 561--582.

\end{thebibliography}
\end{document}